\documentclass{amsart}

\usepackage[T1]{fontenc}

\usepackage[utf8]{inputenc}

\usepackage[margin=1in]{geometry}
\usepackage{amsthm,amsmath,amssymb}

\usepackage{tikz,xcolor,graphicx}
\usepackage{tikz-cd}

\usepackage{extarrows}

\usepackage{fancyhdr}

\usepackage{mathtools}
\usepackage{thmtools}
\usepackage{thm-restate}

\usepackage{booktabs}

\usepackage[noadjust]{cite}

\usepackage{listings}
\usepackage[shortlabels]{enumitem}

\usepackage{comment}

\usepackage{nicefrac}

\usepackage{url}

\usepackage[color, final]{showkeys} %add in 'final' into parameter to remove showkeys

\colorlet{refkey}{orange!20}
\colorlet{labelkey}{blue!80}

\usepackage{float}
\usepackage{pgfplots}
\usepgfplotslibrary{fillbetween}
\pgfplotsset{compat=1.15}
\graphicspath{ {images/} }

\usepackage[unicode]{hyperref}
\hypersetup{colorlinks=true,urlcolor=blue,citecolor=blue,linkcolor=blue}
\usepackage[noabbrev,capitalize]{cleveref}

\makeatletter
\newcommand{\customlabel}[2]{%
   \protected@write \@auxout {}{\string \newlabel {#1}{{#2}{\thepage}{#2}{#1}{}} }%
   \hypertarget{#1}{}
}
\makeatother

\newcommand{\restatablethm}[4]{
    \begin{#2}
        \label{#3}
        #4
    \end{#2}
    \theoremstyle{plain}
    \newtheorem*{{restatedtheorem}#3}{\cref*{#3}}
    \newcommand{#1}{
        \begin{{restatedtheorem}#3}
            \customlabel{#3:restated}{\labelcref*{#3}}
            #4
        \end{{restatedtheorem}#3}
    }
}

\theoremstyle{plain}
\newtheorem{theorem}{Theorem}
\numberwithin{theorem}{section}

\newtheorem{proposition}[theorem]{Proposition}
\newtheorem{lemma}[theorem]{Lemma}

\newtheorem{corollary}[theorem]{Corollary}

\theoremstyle{definition}
\newtheorem{definition}[theorem]{Definition}

\newtheorem{example}[theorem]{Example}

\theoremstyle{remark}
\newtheorem*{remark}{Remark}

\usepackage{titletoc}
\newif\ifnotes
\notestrue

\usepackage{etoolbox}
\usepackage[all]{xy}
\SelectTips{cm}{}
\usepackage{xr-hyper}

\newcommand{\ra}{%
   \ifbool{@display}{\longrightarrow}{\rightarrow}%
   }

\newcommand{\la}{%
   \ifbool{@display}{\longleftarrow}{\leftarrow}%
   }

\let\shortmapsto\mapsto
\renewcommand{\mapsto}{%
   \ifbool{@display}{\longmapsto}{\shortmapsto}%
   }
\newlength{\olen}
\newlength{\ulen}
\newlength{\xlen}
\newcommand{\xra}[2][]{%
   \ifbool{@display}%
      {\settowidth{\olen}{$\overset{#2}{\longrightarrow}$}%
       \settowidth{\ulen}{$\underset{#1}{\longrightarrow}$}%
       \settowidth{\xlen}{$\xrightarrow[#1]{#2}$}%
       \ifdimgreater{\olen}{\xlen}%
          {\underset{#1}{\overset{#2}{\longrightarrow}}}%
          {\ifdimgreater{\ulen}{\xlen}%
             {\underset{#1}{\overset{#2}{\longrightarrow}}}
             {\xrightarrow[#1]{#2}}}}%
      {\xrightarrow[#1]{#2}}
   }
\makeatother
\newcommand{\xyra}[2][]{%
   \settowidth{\xlen}{$\xrightarrow[#1]{#2}$}%
   \ifbool{@display}%
      {\settowidth{\olen}{$\overset{#2}{\longrightarrow}$}%
       \settowidth{\ulen}{$\underset{#1}{\longrightarrow}$}%
       \ifdimgreater{\olen}{\xlen}%
          {\mathrel{\xymatrix@m=.12ex@c=3.2ex{\ar[r]^-{#2}_-{#1} &}}}%
          {\ifdimgreater{\ulen}{\xlen}%
             {\mathrel{\xymatrix@m=.12ex@c=3.2ex{\ar[r]^-{#2}_-{#1} &}}}
             {\mathrel{\xymatrix@m=.12ex@c=\the\xlen{\ar[r]^-{#2}_-{#1} &}}}}}%
      {\mathrel{\xymatrix@m=.12ex@c=\the\xlen{\ar[r]^-{#2}_-{#1} &}}}%
   }
\makeatletter
\newcommand{\xla}[2][]{%
   \ifbool{@display}%
      {\settowidth{\olen}{$\overset{#2}{\longleftarrow}$}%
       \settowidth{\ulen}{$\underset{#1}{\longleftarrow}$}%
       \settowidth{\xlen}{$\xleftarrow[#1]{#2}$}%
       \ifdimgreater{\olen}{\xlen}%
          {\underset{#1}{\overset{#2}{\longleftarrow}}}%
          {\ifdimgreater{\ulen}{\xlen}%
             {\underset{#1}{\overset{#2}{\longleftarrow}}}
             {\xleftarrow[#1]{#2}}}}%
      {\xleftarrow[#1]{#2}}
   }

\makeatother
\newcommand{\mapdef}[5]{%
   \begin{gathered}%
     #1 \colon%
  \xymatrix@R=0ex{%
    #2 \ar[r] & #3 \\%
    #4 \ar@{|->}[r] & #5 \\%
  }%
  \end{gathered}%
  }

\newcommand{\dra}{\twoheadrightarrow}

\newcommand{\hra}{\hookrightarrow}

\newcommand{\isoarrow}{%
   \ifbool{@display}{\overset{\sim}{\longrightarrow}}{\xrightarrow\sim}%
   }

\renewcommand{\AA}{\mathbb{A}}

\newcommand{\C}{\mathbb{C}}

\newcommand{\FF}{\mathbb{F}}
\newcommand{\GG}{\mathbb{G}}

\newcommand{\QQ}{\mathbb{Q}}

\newcommand{\ZZ}{\mathbb{Z}}

\newcommand{\kbar}{\bar{k}}
\newcommand{\Fp}{\mathbb{F}_p}

\newcommand{\Fq}{\mathbb{F}_q}
\newcommand{\Zp}{\mathbb{Z}_p}
\newcommand{\Qp}{\mathbb{Q}_p}
\newcommand{\Fqbar}{\overline{\mathbb{F}}_q}

\newcommand{\F}{\mathbb{F}}
\newcommand{\Q}{\mathbb{Q}}
\newcommand{\Qbar}{\overline{\Q}}
\newcommand{\Qpbar}{\overline{\Qp}}
\newcommand{\R}{\mathbb{R}}
\newcommand{\Z}{\mathbb{Z}}

\newcommand{\Aut}{{\rm Aut}}
\newcommand{\Gal}{{\rm Gal}}
\newcommand{\GL}{{\rm GL}}

\newcommand{\PGL}{{\rm PGL}}

\newcommand{\GSp}{{\rm GSp}}
\newcommand{\Sp}{{\rm Sp}}

\renewcommand{\O}{\mathcal{O}}

\newcommand{\im}{\operatorname{im}}
\newcommand{\ord}{{\rm ord}}

\newcommand{\disc}{{\rm disc}}

\newcommand{\Frob}{{\rm Frob}}

\DeclareMathOperator{\Spec}{Spec}

\newcommand{\cA}{\mathcal{A}}

\newcommand{\cC}{\mathcal{C}}

\newcommand{\cM}{\mathcal{M}}

\newcommand{\cO}{\mathcal{O}}

\newcommand{\cR}{\mathcal{R}}

\newcommand{\cT}{\mathcal{T}}
\newcommand{\cU}{\mathcal{U}}
\newcommand{\cV}{\mathcal{V}}
\newcommand{\cW}{\mathcal{W}}

\newcommand{\cY}{\mathcal{Y}}

\newcommand{\paren}[1]{\left( #1 \right)}

\newcommand{\angs}[1]{\langle #1 \rangle}

\newcommand{\interior}[1]{%
  {\kern0pt#1}^{\mathrm{o}}%
}

\newcommand\restr[2]{{% we make the whole thing an ordinary symbol
  \left.\kern-\nulldelimiterspace % automatically resize the bar with \right
  #1 % the function
  \vphantom{\big|} % pretend it's a little taller at normal size
  \right|_{#2} % this is the delimiter
}}

\DeclareMathOperator{\Hom}{Hom}

\DeclareMathOperator{\tr}{tr}

\DeclareMathOperator{\Nm}{Nm}

\DeclareMathOperator{\coker}{coker}
\DeclareMathOperator{\End}{End}
\renewcommand{\t}{\text}
\newcommand{\f}{\frac}

\renewcommand{\mod}[1]{\ (\mathrm{mod}\ #1)}
\newcommand{\leg}[2]{\paren{\tfrac{#1}{#2}}}
\newcommand{\nf}[2]{\nicefrac{#1}{#2}}
\newcommand{\tf}[2]{\tfrac{#1}{#2}}

\newcommand{\mf}[1]{\mathfrak{#1}}

\newcommand{\Fl}{\FF_\ell}
\newcommand{\Flbar}{\overline{\FF_\ell}}

\newcommand{\rhobar}{\overline{\rho}}

\newcommand{\Ql}{\QQ_\ell}
\newcommand{\Qlbar}{\overline{\Ql}}
\newcommand{\Zl}{\ZZ_\ell}
\newcommand{\Cl}{\mathrm{Cl}}

\newcommand{\et}{\t{\'et}}

\DeclareMathOperator{\Ind}{Ind}

\DeclareMathOperator{\Res}{Res}

\usepackage{marvosym}
\usepackage[english]{babel}
\usepackage{caption}
\usepackage{multirow}
\usepackage{mathdots}
\usepackage{array}
\newcolumntype{C}[1]{>{\centering\arraybackslash}m{#1}}

\usetikzlibrary{calc,babel}

\DeclareMathOperator{\Proj}{Proj}
\newcommand{\hg}{\mf{hg}}
\newcommand{\ab}{\mathrm{ab}}
\newcommand{\Fbar}{\overline{F}}

\newcommand{\Ver}{\mathrm{Ver}}
\newcommand{\gal}{\mathrm{gal}}
\newcommand{\Sh}{\mathrm{Sh}}
\newcommand{\vareps}{\varepsilon}
\renewcommand{\ss}{\mathrm{ss}}

\newcommand{\cris}{\mathrm{cris}}

\DeclareMathOperator{\Sym}{Sym}
\DeclareMathOperator{\Lie}{Lie}
\DeclareMathOperator{\CRes}{CRes}
\DeclareMathOperator{\Des}{Des}
\newcommand{\fin}{\mathrm{fin}}
\newcommand{\Sch}{\mathbf{Sch}}
\newcommand{\Set}{\mathbf{Set}}
\newcommand{\CSp}{\mathrm{CSp}}
\newcommand{\der}{\mathrm{der}}
\newcommand{\diag}{\mathrm{diag}}
\newcommand{\can}{\mathrm{can}}

\newcommand{\univ}{\diamond}

\newcommand{\sbar}{\overline{s}}
\newcommand{\art}{\mathrm{art}}

\newcommand{\tildiota}{\tilde{\iota}}
\newcommand{\inductor}{\textsuperscript{\includegraphics[height=1ex]{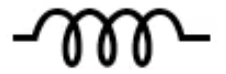}}}
\DeclareMathOperator{\discrd}{discrd}

\tikzset{
  curve/.style={
    settings={#1},
    to path={
      (\tikztostart)
      .. controls ($(\tikztostart)!\pv{pos}!(\tikztotarget)!\pv{height}!270:(\tikztotarget)$)
      and ($(\tikztostart)!1-\pv{pos}!(\tikztotarget)!\pv{height}!270:(\tikztotarget)$)
      .. (\tikztotarget)\tikztonodes
    },
  },
  settings/.code={%
    \tikzset{quiver/.cd,#1}%
    \def\pv##1{\pgfkeysvalueof{/tikz/quiver/##1}}%
  },
  quiver/.cd,
  pos/.initial=0.35,
  height/.initial=0,
}

\title{Potential automorphy of some atypical abelian fourfolds}
\author{Abhijit S. Mudigonda}

\begin{document}

\begin{abstract}
  We prove the potential automorphy of some 
  abelian fourfolds with geometric endomorphism algebra strictly containing $\Q$.
  We use two main technical ingredients: a structure theorem for the compatible system
  of Galois representations attached to an abelian variety, and
  a construction of 
  twists of PEL Shimura varieties parameterizing abelian varieties with prescribed
  Galois actions on the geometric endomorphism algebra and level structure.
  We also give a construction of $4$-dimensional 
  symplectic $\ell$-adic Galois representations over a totally real field 
  which are geometric,
  have big image in $\GSp_4(\Qlbar)$, but have totally even similitude character.
  These $4$-dimensional even representations arise as tensor factors in the cohomology of
  certain abelian fourfolds with geometric quaternionic multiplication and a particular
  Galois action on the geometric endomorphism algebra. 
\end{abstract}

\maketitle

\section{Introduction}
\label{sec:intro}

The automorphy of elliptic curves over $\Q$ was proved by Breuil--Conrad--Diamond--Taylor~\cite{bcdt},
building on the 
seminal works of Wiles~\cite{wiles-flt} and Taylor--Wiles~\cite{taylor-wiles} on Fermat's last theorem.
There are two natural directions in which this work has been generalized: by replacing
elliptic curves with $g$-dimensional abelian varieties for $g > 1$, and by replacing $\Q$
with more general number fields.
For the most part, approaches to such results ultimately rely upon an automorphy lifting theorem,
which reduces proving the automorphy of an $\ell$-adic Galois representation to proving the automorphy of 
its mod-$\ell$ reduction (residual automorphy).
In these more general settings, residual automorphy is often hard to come by, even when
we do have an automorphy lifting theorem.
To ameliorate this, Taylor~\cite{taylor-pot} developed a method for proving potential automorphy --
a weaker version of automorphy that is still sufficient for many applications -- without the need for
residual automorphy hypotheses.
This idea, coupled with improvements in automorphy lifting theorems due to Kisin~\cite{kisin}, was then used 
to deduce the potential automorphy of elliptic curves over totally real fields (see e.g. \cite{snowden}).

In the past decade, a substantial expansion of the Taylor--Wiles method due to
Calegari and Geraghty~\cite{calegari-geraghty}
has been employed alongside several other major results
(for example, \cite{scholze}, \cite{caraiani-scholze}, and \cite{pilloni-hht})
in order to
deduce the potential automorphy of elliptic curves over CM fields~\cite{ten-author} and
of abelian surfaces ($g = 2$) over totally real fields~\cite{bcgp}. 
Despite these advances, when $g \geq 3$, automorphy lifting theorems (at least, 
for representations whose Hodge--Tate weights are not all distinct) appear to be 
beyond the reach of current technology~\cite[1.4.2]{bcgp}.
As such, the potential automorphy of generic $g$-dimensional abelian varieties,
even over totally real fields, is wide open when $g \geq 3$.
Nonetheless, we can hope to make progress if we restrict to 
abelian varieties whose Galois representations are constrained in some way.
For example, the automorphy of CM elliptic curves -- whose Galois representations are 
inductions of characters -- follows from the classical work of Hecke and Deuring and was known
long before the general methods of Wiles and Taylor--Wiles were introduced.

Assume going forward that $A/F$ is a geometrically simple $g$-dimensional abelian variety,
and write $D := \End^0_{\Fbar}(A)$ for its geometric endomorphism algebra.
We say that $A$ is ``atypical'' if the Mumford--Tate group of $A$ is 
strictly contained in $\GSp_{2g,\Q}$.
A major class of atypical abelian varieties consists of those for which $D \supsetneq \Q$.
In this article, we prove potential automorphy theorems for some atypical abelian fourfolds 
(\cref{thm:atyp-fourfold}) with nontrivial geometric endomorphisms.
We also describe a class of atypical abelian fourfolds which
can be associated to $4$-dimensional symplectic geometric 
Galois representations with big image that are totally even (\cref{thm:even-gsp4}).
Such Galois representations should be associated to Siegel Maass forms, and are completely out of 
reach of existing potential automorphy theorems.
This issue does not arise for $2$-dimensional Galois representations, 
as -- subject to some mild local conditions -- 
$2$-dimensional Galois representations over totally real fields with big image are always totally odd 
by work of Calegari~\cite{calegari-even-i, calegari-even-ii}.

We use two main technical ingredients.
The first is a structure theorem (\cref{thm:structure}) for the compatible
systems associated to atypical abelian varieties -- we use this to reduce
the potential automorphy of $A$ to the potential automorphy of a lower-dimensional 
representation.
The second is the construction (\cref{thm:twisted-moduli})
of twists of PEL Shimura varieties parameterizing abelian 
varieties with prescribed Galois actions on the endomorphism algebra 
and the level structure -- we use these varieties as substrates for our applications
of the Moret--Bailly theorem.

Throughout this paper, we write $V_\ell(A) := H^1_\et(A, \Ql)^\vee$,
$\rho_{A,\ell}$ for the Galois representation on
$V_\ell(A)$, and $\cV(A)$ for the compatible system of
$\ell$-adic representations $\{\rho_{A,\ell}\}_\ell$.

\subsection{A special case -- abelian surfaces with geometric quaternionic multiplication}
\label{subsec:intro-surf}

In this subsection, we illustrate our methods by 
proving an automorphy result for abelian surfaces with geometric quaternionic multiplication.
Our starting point is the following structure theorem, 
which results from applying~\cref{thm:structure} to abelian surfaces with geometric
quaternionic multiplication.

\begin{theorem}
  \label{thm:structure-intro-ex}
  Let $A/\Q$ be an abelian surface with $D := \End^0_{\Qbar}(A)$ a quaternion
  algebra.
  For any $\ell$, there exist a
  strongly irreducible $2$-dimensional $G_\Q$ representation
  $\xi_\ell$ and a $2$-dimensional Artin representation $\varrho_\ell$ such that
  $\rho_{A,\ell} \otimes \Qlbar \cong \xi_\ell \otimes \varrho_\ell$.
\end{theorem}

To our knowledge,~\cref{thm:structure-intro-ex} 
first appeared in work of N. Taylor~\cite[\S 3.3]{noah-taylor-st}.
In what follows, we define $\rho_A := \rho_{A,\ell}$, $\xi := \xi_\ell$, and
$\varrho := \varrho_\ell$.
For abelian surfaces with geometric quaternionic multiplication by $D$,
$H^1(A_\C, \Q)$ must be a free module over $D$, and so
the center $E$ of $D$ must be $\Q$.
If $M/\Q$ is the field extension fixed by $\ker \varrho$,
$\Res_{G_M} \rho_A \otimes \Qlbar \cong (\Res_{G_M} \xi)^{\oplus 2}$.
It follows that $\xi$ is unramified at all but finitely many primes
and is potentially de Rham (and hence de Rham) at $\ell$.
In particular, $\xi$ is a $2$-dimensional geometric representation of $G_\Q$
with Hodge--Tate weights $(0,1)$ and suitably big image (otherwise, by Faltings' theorem,
$A$ would have more geometric endomorphisms).
By choosing $\ell$ appropriately, 
it follows that $\xi$ is modular by~\cite[Theorem 1.1]{calegari-even-ii} --
an important point here is that $2$-dimensional geometric Galois representations with
distinct Hodge--Tate weights and big image (and satisfying some mild local conditions) are odd.

One can show (\cref{lem:xi-self-dual})
that the (symplectic) Weil pairing on $\rho_{A}$ is the product of pairings on $\xi$ and $\varrho$.
Because $\xi$ is strongly irreducible, Schur's lemma implies that
$\xi$ preserves a unique pairing up to scaling.
Because $\xi$ is $2$-dimensional, the pairing on $\xi$ is symplectic, so the
pairing on $\varrho$ needs to be orthogonal.
Therefore, $\varrho$ is either a direct sum of characters of $G_\Q$
or the induction of a character of $G_K$ for some quadratic extension $K/\Q$.

In the first case, $\rho_{A}$ is reducible and $\End^0_\Q(A)$ contains a quadratic field.
Because $\Lie(A)$ is a $2$-dimensional $\Q$-vector space that is a
free module over $\End^0_\Q(A)$, we must have $\End^0_\Q(A) \subsetneq \End^0_{\Qbar}(A) = D$.
In particular, $\varrho$ is not a character (by which we mean that it is not of the form $\eta \otimes \begin{pmatrix} 1 & \\ & 1\end{pmatrix}$).
Therefore, $\End^0_\Q(A)$ is a quadratic field, 
meaning that $A$ is of $\GL_2$-type. In this case, modularity already follows from~\cite[Theorem 4.4]{ribet-gl2}.
In the second case, there is a character $\eta$ of $G_K$ such that
\[\rho_{A,\ell} \cong \xi \otimes \Ind_{G_K}^{G_\Q} \eta \cong \Ind_{G_K}^{G_\Q} (\Res_{G_K} \xi \otimes \eta).\]
Then, $\rho_{A,\ell}$ has the same $L$-function as the automorphic induction of a twisted base change of $\pi$,
where $\pi$ is the automorphic representation associated to $\xi$.
In particular, $A$ is automorphic in this case as well.
To our knowledge, automorphy in the second case was first proved by~\cite[Theorem 5.3]{florit-pacetti},
who associate a Siegel modular form to $A$.
Using modern potential automorphy theorems for $2$-dimensional Galois representations
(see~\cref{thm:pot-aut}), we can work with abelian surfaces
over more general fields, and deduce the following.

\begin{theorem}
  \label{thm:ab-surf-struc}
  Let $F$ be a totally real or CM number field and
  $A / F$ be an abelian surface with $\End^0_{\Qbar}(A) = D$, where $D$
  is a quaternion algebra. Then, $A$ is potentially automorphic,
  and is automorphic if $\xi_\ell$ is automorphic for any $\ell$.
\end{theorem}

When $F$ is totally real,~\cref{thm:ab-surf-struc} is vastly superseded 
by~\cite[Theorem 10.2.1]{bcgp}, who show potential automorphy of all abelian surfaces
over $F$. Even otherwise, it is not an especially exciting potential automorphy result.
Nevertheless, it is a useful example to keep in mind for what will follow.

\subsection{A structure theorem for atypical abelian varieties}

In stating~\cref{thm:structure},
we use the notations $\CRes$ and $\Des$ to denote certain
operations on compatible systems of Galois representations.
These will be defined properly in~\cref{subsec:compatible},
but for now, here is a high level explanation.
Let $E'$ be a subfield of $\Qbar$ and $E''$ a subfield of $E'$.
For a compatible system $\cR'$ with coefficients in $E'$,
the ``coefficient restriction''
$\CRes_{E'/E''}(\cR')$ is a compatible system that,
when $E'/E''$ is Galois, can be thought of as the
direct sum of the coefficient-wise $\Gal(E'/E'')$-conjugates of $\cR'$.
In particular, if $\cR'$ is an $n$-dimensional compatible system with
coefficients in $E'$, $\CRes_{E'/E''}(\cR')$ is an $([E':E'']n)$-dimensional compatible
system with coefficients in $E''$. For example, if $\cR'$ is the $1$-dimensional
compatible system associated to an order-$3$ character $\chi$ of $G_\Q$ 
(with coefficients in $\Q(\zeta_3)$),
then $\CRes_{\Q(\zeta_3)/\Q} \cR'$ is a compatible system of $2$-dimensional representations
with coefficients in $\Q$, associated to the $2$-dimensional realization of $\chi$ over $\Q$.
We say that $\cR'$ coefficient-wise descends to $E''$ if
the Frobenius characteristic polynomials associated to $\cR'$ are actually valued in $E''[X]$,
in which case we write $\Des_{E''} \cR'$ for the compatible system $\cR'$ 
viewed as having coefficients in $E''$.
Let $E$ be the center of $D := \End^0_{\Fbar}(A)$ and $E_0 := \End^0_F(A) \cap E$.
Let $r$ be the index of $D$ and $e := [E:\Q]$.

\restatablethm{\structure}{theorem}{thm:structure}{
  Let $A/F$ be a geometrically simple abelian variety of dimension $g$,
  let $L/F$ be the unique minimal
  extension over which all the geometric endomorphisms of $A$ are defined,
  and let $K/F$ be the minimal extension over which $E \hra \End^0_K(A)$.
  Then, there exist
  a compatible system $\cR$ of strongly irreducible $\f{2g}{er}$-dimensional $G_K$-representations
  and a compatible system $\cA$ of $r$-dimensional Artin $G_K$-representations, both well-defined up
  to twist by a finite-order character, such that
  \begin{enumerate}
    \item The projective kernel of $\cA$ is $G_L$;
    \item $\cR \otimes \cA$ is a well-defined, Schur unobstructed (see~\cref{subsec:compatible})
      compatible system that coefficient-wise descends to $E$;
    \item $\Ind_K^F \Des_E (\cR \otimes \cA)$ is a Schur unobstructed compatible system
      that coefficient-wise descends to $E_0$; 
    \item The compatible system $\cV(A)$ associated to $A$ decomposes as
      \[\cV(A) \cong \CRes_{E_0/\Q} \paren{\Des_{E_0} \paren{\Ind_K^F \Des_E (\cR \otimes \cA)}}.\]
  \end{enumerate}

  Furthermore, $\cR$ is of symplectic type if $A$ is geometrically (Albert) type I or II,
  orthogonal type if $A$ is geometrically type III,
  and unitary type if $A$ is geometrically type IV.
}

Specializing~\cref{thm:structure} to the case of a single $\ell$,
we obtain the following corollary. Let $\Sigma_{E_0} := \Hom_\Q(E_0, \Qbar)$.

\begin{corollary}
  \label{cor:structure}
  With the notation of~\cref{thm:structure}, for any rational prime $\ell$,
  there are representations $\{\xi_{\iota_0}\}_{\iota_0 \in \Sigma_{E_0}}$
  and $\{\varrho_{\iota_0}\}_{\iota_0 \in \Sigma_{E_0}}$ such that
  \[\rho_{A,\ell} \otimes \Qlbar \cong \bigoplus_{\iota_0 \in \Sigma_{E_0}} \Ind_{G_K}^{G_F}(\xi_{\iota_0} \otimes \varrho_{\iota_0}).\]
  %Furthermore, when $\ell$ is inert, the representations appearing in the direct sum are
  %all coefficient-wise Galois conjugate.
\end{corollary}

As we were circulating a draft of this paper, we learned that~\cref{cor:structure} was previously obtained
by Fit\'e--Guitart~\cite[Theorem 1.1]{fite-guitart}, and proved in essentially the same way.
When $A$ is of geometric type I, II, or III and $\f{2g}{r e} = 2$, they also prove the decomposition into
compatible systems given by~\cref{thm:structure}.
(Their version is also stated for $A$ which are not geometrically simple,
though this is not the hard part of this story.)
The fact that $\cR$ is symplectic (resp. orthogonal, unitary) type when $A$ is geometrically type
I or II (resp. III, IV) is well known.
While our language is different, it essentially follows from Schur's lemma combined with
the work of Chi, Banaszak, Gajda, and Kras\'on (see~\cite{Chi90, BGK06, BGK10}, and also~\cite[Theorem 7.5]{genuinely})
when $A$ is geometrically type I, II, or III and work of Chi, Banaszak, and Kaim-Garnek~\cite{Chi91, BKG21}
when $A$ is geometrically type IV.
Because we do need the decomposition in terms of compatible systems for our potential automorphy
applications, we have left our proofs in their original form, but refer
the reader to~\cite{fite-guitart} for the original appearance of these ideas in the literature.

We also show that, for all but finitely many primes $\ell$, the decomposition
of~\cref{cor:structure} holds integrally. This is used in our potential automorphy applications
to study the residual representation $\overline{\rho_{A,\ell}}$.

\cref{thm:structure} is not especially exciting when $D$ is a field.
When $D$ is a noncommutative division ring however, being able to pull out the dependence on $r$
into the Artin compatible system $\cA$ enables us to understand $\cV$ in terms of
the lower-dimensional system $\cR$. Furthermore, $\cA$
captures the Galois action on $\End^0_{\Fbar}(A)$ in a precise way (\cref{cor:varrho-conj}).
Because $D \otimes \Qlbar \cong M_r(\Qlbar)^e$, it is not hard to see how 
one can decompose $\rho_{A,\ell}$ into $\f{2g}{re}$-dimensional direct summands
after restricting to the absolute Galois group of a field $L/F$ over which
all the geometric endomorphisms of $A$ are defined.
The noteworthy point here is that $\cR$ is defined over a field $K/F$ which 
can be much smaller than $L$.
This $K/F$ is the minimal subextension of $L/F$
over which $A$ has endomorphisms by $E$. In many cases treated in this paper, we have
$K = F$ even when we have little control over $L/F$.

\subsection{Twisted PEL Shimura varieties}
\label{subsec:intro-twisted-moduli}

Let $D$ be a semisimple $\Q$-algebra with positive involution, and let $n$ be a positive integer.
After specifying some additional data, one can define a PEL Shimura variety $Y$ 
associated to $D$ and $n$~\cite[Chapter 8]{milne-shimura}.
An $F'$-point on $Y$ corresponds to a quadruple $(A,\lambda, \iota, \eta)$ up to isomorphism,
where $A$ is an abelian variety over $F'$, $\lambda$ is a polarization on $A$,
$\iota$ is an embedding of $\O$ into $\End^0_{F'}(A)$, and $\eta$ defines a full level $n$-structure on $A[n]$
over $F'$.
In particular, the endomorphisms in $\iota(D)$ and the points in $A[n]$ must all be defined
over $F'$ in order for $(A,\lambda, \iota, \eta)$ to correspond to an $F'$-point on $Y$ --
the $G_{F'}$-action on the endomorphisms and level structure must be trivial.

An important tool in this paper is the construction -- via Galois descent from PEL Shimura varieties -- 
of moduli spaces parameterizing polarized abelian varieties with prescribed Galois actions
on the endomorphism algebra and level structure. 
The idea of constructing twists of Shimura varieties parameterizing abelian varieties
with a Galois action on the level structure is not a new one -- a particularly notable
application is in Wiles' proof of Fermat's last theorem~\cite[proof of Theorem 5.2]{wiles},
and it also plays a key role in most applications of potential automorphy~\cite{taylor-pot}.
However, twists with a Galois action on both the endomorphism algebra and 
the level structure have been less well explored.

These twists allow us to refine our understanding of the moduli spaces of abelian
varieties. For example, consider a Shimura curve $Y_D$ parameterizing abelian surfaces
with endomorphism algebra containing an (indefinite) quaternion algebra $D/\Q$ along with some neat level structure.
In~\cref{subsec:intro-surf}, we saw that there are two classes of abelian surfaces over 
$\Q$ -- those of $\GL_2$-type, where $\varrho$ is cyclic and $\End_\Q^0(A)$ is a real quadratic field 
$E' \subsetneq D$ (the coefficient field of the associated modular form),
and those not of $\GL_2$-type, where $\varrho$ is dihedral and $\End_\Q^0(A) = \Q$.
Motivated by the discussion of~\cref{subsec:intro-surf}, we might wonder what the 
moduli of these two classes of abelian surfaces looks like within $Y_D$. 
The $F$-points of $Y_D$ correspond to abelian surfaces over $F$ with
quaternionic endomorphisms defined over $F$.
One can show that $Y_D$ has no real points,
so we cannot hope to study abelian surfaces over $\Q$ with geometric quaternionic multiplication
by looking at $\Q$-points on $Y_D$. 
However, using~\cref{thm:twisted-moduli}, one can show that, for any given real quadratic field $E'$,
the abelian surfaces over $\Q$ of $\GL_2$-type with $\End^0_\Q(A) = E' \subsetneq D$ 
correspond to $\Q$-points on an appropriate twist of $Y_D$ associated to $E'$.
Similarly, abelian surfaces over $\Q$ not of $\GL_2$-type correspond to $\Q$-points
on appropriate twists of $Y_D$ depending on the prescribed Galois action on $D$.
Empirically (e.g.\ on the alpha version of the LMFDB~\cite{lmfdb}) 
non-$\GL_2$-type examples seem much more plentiful than $\GL_2$-type examples.
It seems interesting to use these moduli spaces to investigate 
the relative density (ordered by conductor, say) of abelian surfaces over $\Q$ of $\GL_2$-type
among those with geometric quaternionic multiplication.

In this paper, we use these moduli schemes in conjunction
with the Moret--Bailly theorem to construct abelian varieties over number fields
with interesting Galois actions on their endomorphism algebras.
However, we expect these objects to be of independent interest.

\subsection{Abelian fourfolds and potential automorphy}

Our main application of~\cref{thm:structure} and~\cref{thm:twisted-moduli}
is to the potential automorphy of abelian fourfolds with 
nontrivial geometric endomorphisms.
Abelian fourfolds are interesting because they
can exhibit all four Albert types, and more generally
because the simplest examples of many different algebraic cycle
phenomena appear amidst abelian fourfolds.
In this paper, we prove potential automorphy for many different families of atypical abelian fourfolds.
Following the classification of Moonen--Zarhin~\cite[Table 1]{moonen-zarhin},
we describe our results in~\cref{tab:results}.

We say that an abelian variety $A/F$ is geometrically
type $\mathrm{X}(e)$, for
$X \in \{\mathrm{I}, \mathrm{II}, \mathrm{III}\}$
and $e \in \Z_{> 0}$,
if $A_{\Fbar}$ is Albert type X and
the center of $\End^0_{\Fbar}(A)$ has degree $e$.
We say that $A/F$ is geometrically type $\mathrm{IV}(r,e_+)$
if $A_{\Fbar}$ is Albert type IV
and $\End^0_{\Fbar}(A)$ is a division algebra with index $r$
whose center is a CM field whose totally real subfield has degree $e_+$.

Suppose that $F$ is totally real.
We say that $A/F$ is ``odd type''
if every member $r_\lambda$ of the compatible system $\cR$ associated to
$A$ by~\cref{thm:structure} is totally odd -- this means that
the similitude character of $r_\lambda$ is $-1$ on every
complex conjugation of $F$.
Let $K/F$ be the field associated to $A$ by~\cref{thm:structure}.
We ultimately will apply a potential automorphy theorem to a representation of
$G_K$. Known potential automorphy theorems in this setting
require either that $K$ is totally real or (if the representation is $2$-dimensional)
$K$ is CM.
Inspired by~\cite[p. 254]{bcgp},
we say that an abelian fourfold $A/F$ is ``challenging'' if 
$A$ has geometric type I(2) and $\cV(A) \cong \Des_\Q(\Ind_K^F \cR)$ for $K$ a number field
which is not totally real, 
$A$ has geometric type I(4) and $\cV(A) \cong \CRes_{E_0/\Q}(\Des_{E_0}(\Ind_K^F \cR))$ for $K$ a number
field which is neither totally real nor CM, or if
$A$ has geometric type II(2) and $\cV(A) \cong \Des_\Q (\Ind_K^F (\cR \otimes \cA))$
for $K$ a number field which is neither totally real nor CM.
When $F = \Q$, all abelian fourfolds of geometric
type I(4) or II(2) are non-challenging (\cref{cor:atyp-fourfold-easy}).

\restatablethm{\atypfourfold}{maintheorem}{thm:atyp-fourfold}{
  Let $F/\Q$ be a number field and $A/F$ an abelian fourfold such that either:
  \begin{enumerate}
    \item $F$ is totally real and $A/F$ is odd type of geometric
      type II(1); 
    \item $F$ is totally real, $A/F$ is non-challenging of geometric type I(2),
      and $K^\gal \not \supseteq \End^0_{\Fbar}(A)$, where $K$ is as in~\cref{thm:structure}; 
    \item $A$ is non-challenging of geometric type I(4) or II(2);
    \item $A$ is of geometric type IV(1,4).
  \end{enumerate}
  Then, $A$ is potentially automorphic
  and is automorphic if any representation in the compatible system $\cR$
  associated to $A$ by~\cref{thm:structure} is automorphic.
  These results are summarized in~\cref{tab:results}.
}

\begin{table}[!htbp]
  \centering
  \renewcommand{\arraystretch}{1.2} % <--- Adjust this value to change row height

  \resizebox{\textwidth}{!}{%
  \begin{tabular}{|c|c|c|c|c|}
    \hline
    Type
      & \begin{tabular}{@{}c@{}}
          Rep'n of $\mf{hg}_\C$ \\
          on $H^1(A(\C),\C)$
        \end{tabular}
      & \multicolumn{2}{c|}{%
          \begin{tabular}{@{}c@{}}
            Potentially automorphic \\
            over totally real fields
          \end{tabular}%
        }
      & Notes \\
    \hline
    \hline

    \multirow{2}{*}{I(1)}
      & $\mf{sp}_8$
      & \multicolumn{2}{c|}{Open}
      & Generic abelian fourfolds \\
    \cline{2-5}
      & $\mf{sl}_2^{\boxtimes 3}$
      & \multicolumn{2}{c|}{Open}
      & Mumford type fourfolds \\
    \hline

    \multirow{2}{*}{I(2)}
      & \multirow{2}{*}{$\mf{sp}_4^{\boxplus 2}$}
      & \makebox[2.9cm]{%
        \begin{tabular}{@{}c@{}}
          Non-challenging and \\
          $K^\gal \supsetneq \End_{\Fbar}^0(A)$
        \end{tabular}%
      }
      & \makebox[3.5cm]{Yes (\cref{thm:I-2-pot-mod})}
      & \\
    \cline{3-5}
      & &
      \makebox[2.9cm]{%
        \begin{tabular}{@{}c@{}}
          Challenging or \\
          $K^\gal \supseteq \End_{\Fbar}^0(A)$
        \end{tabular}%
      }
      & \makebox[3.5cm]{Open}
      & \begin{tabular}{@{}c@{}}
          Induced from a $4$-dim'l symplectic rep'n \\
          over a CM field, or $K^\gal \supseteq \End^0_{\Fbar}(A)$
        \end{tabular} \\
    \hline

    \multirow{2}{*}{I(4)}
      & \multirow{2}{*}{$\mf{sl}_2^{\boxplus 4}$}
      & \makebox[2.9cm]{Non-challenging}
      & \makebox[3.5cm]{Yes $\ddagger$ (\cref{lem:atyp-fourfold-easy})}
      & \\
    \cline{3-5}
      & &
      \makebox[2.9cm]{Challenging}
      & \makebox[3.5cm]{Open}
      & \begin{tabular}{@{}c@{}}
          Induced from a $2$-dim'l symplectic rep'n \\
          over a non-CM non-totally real field
        \end{tabular} \\
    \hline
    \hline

    \multirow{2}{*}{II(1)}
      & \multirow{2}{*}{$\mf{sp}_4$}
      & \makebox[2.9cm]{Odd type}
      & \makebox[3.5cm]{Yes (\cref{thm:II-1-pot-mod})}
      & \begin{tabular}{@{}c@{}}
          $\rho_{A,\ell} \cong \xi_{\ell} \otimes \varrho_{\ell}$, \\
          $\xi$ odd symplectic $4$-dim'l
        \end{tabular} \\
    \cline{3-5}
      & &
      \makebox[2.9cm]{Not odd type}
      & \makebox[3.5cm]{Open}
      & \begin{tabular}{@{}c@{}}
          $\rho_{A,\ell} \cong \xi_{\ell} \otimes \varrho_{\ell}$, \\
          $\xi$ symplectic $4$-dim'l, not odd
        \end{tabular} \\
    \hline

    \multirow{2}{*}{II(2)}
      & \multirow{2}{*}{$\mf{sl}_2^{\boxplus 2}$}
      & \makebox[2.9cm]{Non-challenging}
      & \makebox[3.5cm]{Yes $\ddagger$ (\cref{lem:atyp-fourfold-easy})}
      & \\
    \cline{3-5}
      & &
      \makebox[2.9cm]{Challenging}
      & \makebox[3.5cm]{Open}
      & \begin{tabular}{@{}c@{}}
          Induced from a $2$-dim'l symplectic rep'n \\
          over a non-CM non-totally real field
        \end{tabular} \\
    \hline
    \hline

    III
      & $\mf{so}_4$
      & \multicolumn{2}{c|}{Open}
      & \begin{tabular}{@{}c@{}}
          $\rho_{A,\ell} \cong \xi_{\ell} \otimes \varrho_{\ell}$, \\
          $\xi$ orthogonal $4$-dim'l
        \end{tabular} \\
    \hline
    \hline

    \multirow{2}{*}{IV(1,1)}
      & $\mf{gl}_4$
      & \multicolumn{2}{c|}{Open}
      & \\
    \cline{2-5}
      & $\mf{sl}_4$
      & \multicolumn{2}{c|}{Open}
      & Weil type abelian fourfolds \\
    \hline

    IV(1,2)
      & $\mf{gl}_2$
      & \multicolumn{2}{c|}{Open}
      & \begin{tabular}{@{}c@{}}
          Involves $2$-dim'l rep'n with \\
          irregular Hodge--Tate weights 
        \end{tabular} \\
    \hline

    \multirow{2}{*}{IV(1,4)}
      & $\C^{\boxplus 4}$
      & \multicolumn{2}{c|}{Yes $\ddagger$ (\cref{cor:one-two-pot-aut})}
      & \\
    \cline{2-5}
      & $\C^{\boxplus 3}$
      & \multicolumn{2}{c|}{Yes $\ddagger$ (\cref{cor:one-two-pot-aut})}
      & \\
    \hline
  \end{tabular}%
  }

  \caption{%
    A summary of the potential automorphy results in this paper for
    abelian fourfolds over totally real fields. The icon $\ddagger$
    indicates that for those fourfolds, potential automorphy also
    holds over CM fields. Over $\Q$, fourfolds of geometric type I(4) or II(2)
    are always non-challenging.
  }
  \label{tab:results}
\end{table}

The most conceptually interesting case of~\cref{thm:atyp-fourfold} is that of
odd type geometrically type II(1) abelian fourfolds, and this is what
we now discuss. Let $F/\Q$ be a totally real field and $A/F$ be an abelian fourfold 
with $D := \End^0_{\Fbar}(A)$
an indefinite quaternion algebra with center $E = \Q$.
\cref{cor:structure} implies that for any rational prime $\ell$,
there exist a $4$-dimensional strongly irreducible symplectic representation $\xi$
and a $2$-dimensional Artin representation $\varrho$ such that

\begin{equation}
  \label{eq:fourfold-decomp-intro}
  \rho_{A,\ell} \otimes \Qlbar \cong \xi \otimes \varrho.
\end{equation}

Assume additionally that $A$ is odd type, so $\xi$ is totally odd.
Note that, even though $\xi$ is only well-defined up to twist,
being odd does not depend on the choice of twist.
Boxer--Calegari--Gee--Pilloni~\cite[Theorem 8.4.1]{bcgp} prove an automorphy lifting theorem applying to
totally odd geometric Galois representations
$\xi \colon G_F \ra \GSp_4(\Qlbar)$ with ``big'' residual image
and Hodge--Tate weights $(0,0,1,1)$ at every $v | \ell$.
They then apply their automorphy lifting theorem to 
prove potential automorphy for abelian surfaces using a Moret--Bailly argument.
Concretely, they apply the Moret--Bailly theorem to a variety $Y/\Q$ 
whose $F'$-points parameterize polarized abelian surfaces $B'/F'$ along
with $G_{F'}$-module isomorphisms $B'[p] \xra{\sim} A[p]$ and $B'[q] \xra{\sim} \rhobar_q$ for
some $\rhobar_q$ known to be automorphic.
Because appropriate subsets of $Y(\R)$, $Y(\Qp)$, and $Y(\Q_q)$ are nonempty --
in particular, $A_\R$ itself can be used to define a point in $Y(\R)$, showing that
it is nonempty --
the Moret--Bailly theorem implies that $Y$ has a point over a totally real field $F'$,
corresponding to an abelian variety $B/F'$ with the prescribed Galois module structure
on its $pq$-torsion.
Because $\rhobar_q$ is automorphic, the automorphy lifting theorem can be used to show that
$\rho_{B,q}$ is automorphic. Then, $B$ is automorphic, so $\rho_{B,p}$ and $\rhobar_{B,p}$,
are automorphic.
Lastly, because $\Res_{G_{F'}} \rhobar_{A,p} \cong \rhobar_{B,p}$, a second application of the automorphy
lifting theorem implies that $\Res_{G_{F'}} \rho_{A,p} \cong \rho_{A_{F'}, p}$ is automorphic.
Therefore, $A_{F'}$ is automorphic, as desired.

When $A/F$ is an odd type abelian fourfold with geometric endomorphisms by an indefinite quaternion algebra $D$,
we might hope to proceed in the same way, with $Y$ replaced with
the moduli of abelian fourfolds with endomorphism algebra containing $D$ and again
the appropriate Galois module structure on the $pq$-torsion.
However, there is a problem -- even though $F$ is totally real,
the abelian variety $A$ does not define a real point
on $Y$ unless the geometric endomorphisms of $A$ are also defined over a totally real field,
and this will not typically be the case.
To remedy this, we instead work with a variety $Y'$ representing a moduli functor which, in addition to prescribing
a Galois module structure on the $pq$-torsion, also prescribes a Galois action
on the geometric endomorphism algebra. These are exactly the varieties which we discussed earlier
in~\cref{subsec:intro-twisted-moduli}.
Once we have $Y'$, the rest of the Moret--Bailly argument goes through 
with only minor modifications, and we deduce the following.

\restatablethm{\abfourone}{theorem}{thm:II-1-pot-mod}{
  Let $F$ be a totally real field and
  $A / F$ be an odd type abelian fourfold with $\End^0_{\Fbar}(A) = D$, where $D$
  is an indefinite quaternion algebra with center $\Q$.
  Then, there exists a compatible system $\cR$ of $4$-dimensional strongly irreducible symplectic
  (odd) representations and a compatible system $\cA$ of $2$-dimensional Artin representations
  with cyclic or dihedral projective image such that
  \begin{enumerate}
    \item $\cR \otimes \cA$ descends to $\Q$;
    \item $\cV(A) \cong \Des_\Q(\cR \otimes \cA)$;
    \item $A$ is potentially automorphic, and is automorphic whenever any $r_\lambda$ in $\cR$
      is automorphic.
  \end{enumerate}
}

The case of geometric type I(2) ($\End^0_{\Fbar}(A) = E$, $E$ real quadratic field)
is similar. In this case, $\cR$ is again a $4$-dimensional compatible system of symplectic
type, but in this case it is guaranteed to be odd.
The issue of finding sufficiently many ordinary primes is slightly more subtle in this setting
-- it is analogous to showing that a weight $2$ modular form with coefficients in a quadratic
field has infinitely many ordinary primes -- but once this is resolved we again apply Moret--Bailly
to an appropriately twisted moduli space.

Separately from the potential automorphy results,
we also resolve a question posed in~\cite[10.4.1]{bcgp}: we prove that an abelian fourfold
(a so-called ``fake abelian surface'') associated to a cuspidal automorphic representation
of $\GL_4$ of symplectic type will necessarily be type II, i.e.\ have endomorphism algebra
an indefinite quaternion division algebra.

\subsection{Even type geometric Galois representations}

Because~\cref{thm:II-1-pot-mod} only applies to odd type abelian fourfolds,
we may ask if geometrically type II abelian fourfolds which are \textit{not}
of odd type even exist. We call a fourfold ``even type'' if the associated 
compatible system $\cR$ has totally even similitude character, i.e.\ if
$\cR$ is a $4$-dimensional even symplectic
compatible system of geometric Galois representations with big image.
Under the usual conjectures, an automorphic form on $\GSp_4$ associated to $\cR$
for such an abelian fourfold would not be a Siegel modular form but rather an algebraic Siegel Maass form.
Unfortunately, we do not even know how to associate Galois representations to algebraic $\GL_2$ Maass forms,
and certainly do not have automorphy theorems in the more general setting.

However, Calegari~\cite{calegari-even-ii} showed that any $2$-dimensional geometric
Galois representation with big image in $\GL_2$ and big residual image is odd.
Because an even type geometrically type II abelian fourfold would imply the existence
of a compatible system $\cR$ of even geometric Galois representations with big image in $\GSp_4$ and
(for a density $1$ subset of primes) big residual image, one might conjecture\footnote{As I myself did for several months!}
that -- like in the $2$-dimensional case -- this is impossible.
More generally, one might conjecture that $\cR$ is symplectic (resp. orthogonal)
if and only if it is odd (resp. even).
Such a conjecture would also be concordant with the results of~\cite[Theorem A]{blggt},
who prove potential automorphy theorems (for geometric Galois representations
with regular Hodge--Tate weights) exactly in the
odd symplectic and even orthogonal cases.

However, this conjecture is not true!
Applying~\cref{thm:structure}, \cref{thm:twisted-moduli}, \cref{lem:odd}, 
and \cref{lem:even-gsp4}, we are able to show that such ``even type''
abelian fourfolds exist. 

\restatablethm{\evengsp}{maintheorem}{thm:even-gsp4}{
  There exists a type II abelian fourfold $A$ defined over a totally real field $F$
  for which the $4$-dimensional
  compatible system $\cR$ given by~\cref{thm:structure} is even type and symplectic type.
  In particular, there exists a representation
  $\xi_\ell \colon G_F \ra \GSp_4(\Qlbar)$ such that
  $\xi_\ell$ is geometric, has Zariski dense image,
  and is totally even.
}

The $A$ appearing in~\cref{thm:even-gsp4} has as its geometric endomorphism algebra 
an indefinite quaternion algebra $D/\Q$.
As in~\cref{eq:fourfold-decomp-intro}, \cref{thm:structure} implies that 
$\rho_{A,\ell} \cong \xi_{\ell} \otimes \varrho_{\ell}$.
The main idea here is to translate evenness of $\xi_{\ell}$ into a condition on
the Galois action on $\End^0_{\Fbar}(A)$ (\cref{lem:odd}).
An abelian variety over $\R$ satisfying this condition can then be
produced by explicitly constructing a weight-$1$ $\O$-Hodge structure -- where
$\O$ is an order in $D$ -- along with a descent
datum that interacts with $\O$ in an appropriate way.
The Moret--Bailly theorem may then be used in conjuction with~\cref{thm:twisted-moduli}
to produce an abelian variety over a totally real field with the same properties. 

\subsection{Disclosure of AI use}

Most of this paper was completed before the recent advances in capabilities of LLMs,
and all of the ideas are human-generated.
GPT 6 was used to audit this paper, playing a role analogous to that of a 
(rather persnickety) reviewer.
We are grateful that it helped identify several mistakes in earlier drafts.

\subsection{Acknowledgements}

I am indebted to my Ph.D. advisor, Frank Calegari, for numerous illuminating conversations
about this material over the years. 
In particular, I thank him for proving a result in the setting of
geometrically type III abelian fourfolds that motivated~\cref{thm:structure},
and for suggesting to me that something like~\cref{lem:even-gsp4} should be true.
I am also grateful to Chengyang Bao for helpful discussions about the material
surrounding~\cref{lem:conj-res} and~\cref{ex:bao-1}, to Mateo Attanasio for helpful
discussions on~\cref{sec:twisted-moduli}, and to Ray Li for helpful discussions on~\cite{maulik-poonen}.
Part of this work was completed while I was supported by an NSF Graduate Research Fellowship.

\subsection{Outline}

In~\cref{sec:prelim}, we describe the operations on compatible systems that we will use, 
review some representation-theoretic preliminaries, and discuss the 
$\GL_2$ and $\GSp_4$ automorphy theorems we will apply later.
In~\cref{sec:structure}, we prove our structure theorem for the compatible systems
associated to abelian varieties, give an integral version of the theorem,
and use our theorem to reprove some results about the fields of definition of 
endomorphisms of abelian varieties.
In~\cref{sec:type-ii}, we apply the results of~\cref{sec:structure} to the case of 
geometrically type II abelian varieties,
with the aim of translating the condition of a geometrically type II variety $A$ being
odd type into a statement about the Galois action on the geometric endomorphism algebra.
In~\cref{sec:twisted-moduli}, we describe the twisted PEL Shimura varieties which we
use in our Moret--Bailly arguments later. 
In~\cref{sec:fourfolds}, we apply the results of the previous sections 
to prove~\cref{thm:atyp-fourfold}, following the high-level strategy of 
the potential automorphy arguments of~\cite{bcgp}. 
In~\cref{sec:even}, we apply the results of the previous sections
to prove~\cref{thm:even-gsp4}.

\section{Preliminaries}
\label{sec:prelim}

\subsection{Notation and nomenclature}
\label{subsec:notation}

Given $n \in \ZZ_{\geq 1}$, we write $[n] := \{1, \dots, n\}$.
We write $G_F$ for the absolute Galois group of a field $F$
and $|F|$ for the set of places in $F$.
Let $G$ be a group and $V$ a vector space over a field $k$.
Given a representation $\xi \colon G \ra \GL(V)$
and a subgroup $H \subseteq G$, we write $\Res_H \xi$ for the
restriction of $\xi$ to $H$.
We say that $\xi$ is strongly irreducible
if $\Res_H \xi$ is irreducible for every finite-index subgroup $H \subseteq G$.
Given finite-dimensional semisimple representations $\xi$ and $\xi'$ 
of a group $G$,
we write $\angs{\xi, \xi'} := \dim \Hom_{k[G]}(\xi, \xi') = \dim \Hom_{k[G]}(\xi', \xi)$.
Given an automorphism $\tau \in \Aut(k)$, we write $^\tau \! \xi := \tau \circ \xi$.
We call $^\tau \! \xi$ a coefficient-wise or ``external'' Galois conjugate of $\xi$.
We write $\Proj \xi$ for the projective representation $G \xra{\xi} \GL(V) \ra \PGL(V)$
associated to $\xi$.
Let $H$ be a normal subgroup of $G$, $\rho$ be a representation of $H$, and $\sigma$ be an element of $G$.
We write $\rho_\sigma$ for the representation of $H$ defined by
$\rho_\sigma(h) := \rho(\sigma h \sigma^{-1})$ for all $h \in H$.
We call $\rho_\sigma$ an ``internal'' Galois conjugate of $\rho$.
Observe that $(^\tau \! \rho)_\sigma = {\prescript{\tau}{}{\! (\rho_\sigma)}}$ for $\sigma \in G$ and $\tau \in \Aut(k)$.

We say that $\xi$ is an extension of $\rho$ (to $G$) if $\Res_H \xi \cong \rho$.
We say that a projective representation $\xi' \colon G \ra \PGL(V)$ is a
projective extension of $\rho$ (to $G$) if $\Res_H \xi' \cong \Proj \rho$.
Given a projective representation $\xi'$, we will sometimes abuse notation
and also write $\xi'$ for an arbitrary lift (as a function) $\xi' \colon G \ra \GL(V)$
-- in general, this $\xi'$ need not be a homomorphism.

%Given a representation $\xi$ of $G_F$ and an extension $F'/F$,
%we abbreviate $\Res_{F'} \xi := \Res_{G_{F'}} \xi$.
%Similarly, we abbreviate $\Ind_{F'}^F \xi := \Ind_{G_{F'}}^{G_F} \xi$.
When $F$ is totally real, we say that a representation $\xi$ of $G_F$ that is
self-dual up to similitude character $\nu$ is odd (resp. even)
if $\nu$ is odd (resp. even), i.e.\ if $\nu(c) = -1$ (resp. $\nu(c) = +1$)
for every complex conjugation $c \in G_F$.
We write $\vareps$ for the cyclotomic character.

Given an abelian variety $A/F$, we write $\End^0_F(A) := \End_F(A) \otimes_\Z \Q$.
We call $\End^0_{\overline{F}}(A)$ the geometric endomorphism algebra of $A$.
Throughout this article, we reserve $F$ for the field over which an abelian variety $A$ is defined
and $D := \End^0_{\overline{F}}(A)$.
We always write $r$ and $e$ for the index of $D$ and the degree of its center, respectively.
Given an order $\O \subset D$, we write $\discrd(\O)$ for the reduced discriminant of $\O$
(an ideal in $\Z_E$) and $\disc(\O)$ for the discriminant of $\O$ over $\Z$.

%write $D := \End^0_{\Fbar}(A)$, reserve $E$ for the center of $D$,
%and $r$ and $e$ for the index of $D$ and the degree $[E:\Q]$, respectively.
%We reserve $E_0, K$, and $L$ for the fields appearing in~\cref{thm:structure}.
%We reserve $M$ for the kernel of the Artin compatible system $\cA$ appearing in~\cref{thm:structure}.
%The symbols $E', F', K', L'$, and $M'$ always refer to fields, but they may denote
%different fields in different statements.

\subsection{Embeddings}
\label{subsec:embeddings}

Throughout this paper, we fix embeddings $\jmath_\ell \colon \Qbar \hra \Qlbar$
for all rational primes $\ell$.
This gives rise to an embedding $G_{\Ql} \hra G_\Q$ for every $\ell$.
For a number field $E$, we write $\Sigma_E := \Hom_\Q(E, \Qbar)$.
There is a transitive action of $G_\Q$ on $\Sigma_E$ by postcomposition.
For each rational prime $\ell$,
the orbits of $\Sigma_E$ under the resulting $G_{\Ql}$-action correspond to primes $\lambda$
of $E$ dividing $\ell$.
An embedded number field is a tuple $(E, \iota_0)$ consisting of a number field $E$
and an embedding $\iota_0 \in \Sigma_E$.
In the context of an embedded number field, for each $\iota \in \Sigma_E$, we write
$\tildiota \colon \Qbar \ra \Qbar$ for
an element of $G_\Q$ such that $\tildiota \circ \iota_0 = \iota \in \Sigma_E$.
For any $\tau \in G_\Q$, $^\tau \! \iota := \tau \circ \iota \in \Sigma_E$.
We say that the embedded number field $(E^\diamond, \iota^\diamond_0)$ is an extension of $(E, \iota_0)$
if there exists a map $\alpha_{\iota_0, \iota^\diamond_0}$ making the following diagram commute.

% https://q.uiver.app/#q=WzAsMyxbMCwxLCJFIl0sWzIsMSwiXFxRYmFyIl0sWzEsMCwiRSciXSxbMCwxLCJcXGlvdGFfMCIsMix7InN0eWxlIjp7InRhaWwiOnsibmFtZSI6Imhvb2siLCJzaWRlIjoidG9wIn19fV0sWzIsMSwiXFxpb3RhJ18wIiwwLHsic3R5bGUiOnsidGFpbCI6eyJuYW1lIjoiaG9vayIsInNpZGUiOiJ0b3AifX19XSxbMCwyLCJcXGFscGhhX3tcXGlvdGFfMCwgXFxpb3RhJ18wfSIsMCx7InN0eWxlIjp7ImJvZHkiOnsibmFtZSI6ImRvdHRlZCJ9fX1dXQ==
\begin{equation}
  \label{eq:extends}
  \begin{tikzcd}
	& {E^\diamond} & \\
	E && \Qbar
	\arrow["{\iota^\diamond_0}", hook, from=1-2, to=2-3]
	\arrow["{\alpha_{\iota_0, \iota^\diamond_0}}", dotted, from=2-1, to=1-2]
	\arrow["{\iota_0}"', hook, from=2-1, to=2-3]
\end{tikzcd}
\end{equation}

If such a map $\alpha_{\iota_0, \iota^\diamond_0}$ exists, it is unique.
Given an embedding $\iota^\diamond \in \Sigma_{E^\diamond}$, we write 
$\iota^\diamond|_{(E,\iota_0)} := \iota^\diamond \circ \alpha_{\iota_0, \iota^\diamond_0} \in \Sigma_E$.
If $(E^\diamond, \iota^\diamond_0)$ extends $(E, \iota_0)$, we call
$(E^\diamond, \iota^\diamond_0) / (E, \iota_0)$ an extension of embedded number fields.

\subsection{Automorphy}
\label{subsec:aut}

Recall that an $\ell$-adic representation $\xi$ of $G_K$ is said to be an
automorphic Galois representation if
there is an automorphic form over $K$ whose $L$-function is the same as that of $\xi$.
We say that $\xi$ is a potentially automorphic Galois representation
if there exists a finite extension $K'/K$ such
that $\Res_{G_{K'}} \xi$ is automorphic.

An abelian variety is (potentially) automorphic if any of its $\ell$-adic representations
are (potentially) automorphic.
Given a (potentially) automorphic Galois representation, it is useful to understand
operations which preserve (potential) automorphy.

\begin{lemma}
  \label{lem:aut-props}
  Let $\xi \colon G_K \ra \GL_n(\Qlbar)$ be a (potentially) automorphic Galois representation.
  \begin{enumerate}
    \item For any $r \in \Z_{\geq 1}$, $\xi^{\oplus r}$ is (potentially) automorphic;
    \item Any twist of $\xi$ by a character is (potentially) automorphic;
    \item If $K/K''$ is a Galois extension, then for any $\sigma \in \Gal(K/K'')$,
      any conjugate $\xi_\sigma$ of $\xi$ is (potentially) automorphic;
  \end{enumerate}
\end{lemma}

\begin{proof}
  Let $L$ be an extension of $K$ such that $\Res_{G_L} \xi$ is automorphic.
  \begin{enumerate}
    \item The direct sum of automorphic Galois representations is automorphic (via the isobaric sum).
      The analogue for potential automorphy then follows because
      $\Res_{G_L} (\xi^{\oplus r}) \cong (\Res_{G_L} \xi)^{\oplus r}$;
    \item This follows from class field theory;
    \item Let $\pi$ be the automorphic representation associated to $\Res_{G_L} \xi$.
      Then, $\pi \circ \sigma$ is an automorphic representation of $\GL_n(\AA_{\sigma^{-1}(L)})$
      whose Satake parameters at unramified primes are exactly the Frobenius characteristic polynomials
      of $\Res_{G_{\sigma^{-1}(L)}} \xi_\sigma$.
%      Consider the representation $\Res_{G_{\sigma^{-1}(L)}} \xi_\sigma$ -- for any prime
%      $\p$, the Frobenius element at the prime $\sigma^{-1}(\p)$ is
%      $\sigma^{-1} \Frob_\p \sigma$, and so the characteristic polynomial of
%      $\xi_\sigma|_{G_{\sigma^{-1}(L)}}$ at $\sigma^{-1}(\p)$ is the same as the Frobenius
%      characteristic polynomial of $\xi$ on $\p$.
%      The automorphism $\sigma$ sends $\GL_n(\AA_{\sigma^{-1}(L)})$ to $\GL_n(\AA_L)$,
%      and $\pi \circ \sigma$ is an automorphic representation of $\GL_n(\AA_{\sigma^{-1}(L)})$.
%      Putting everything together, the Satake parameters at the unramified primes of
%      of $\pi \circ \sigma$ are exactly the Frobenius characteristic polynomials of
%      of $\Res_{G_{\sigma^{-1}(L)}} \xi_\sigma$.
%      the characteristic polynomials of $(\Res_{\sigma^{-1}(L)} \xi)(\Frob_{\sigma(\p)})$
  \end{enumerate}
\end{proof}

It does not follow from~\cref{lem:aut-props} that the direct sum of two different
potentially automorphic Galois representations is itself potentially automorphic.
Let $\xi_1$ and $\xi_2$ be representations of $G_{K_1}$ and $G_{K_2}$ such that
$\Res_{L_1} \xi_1$ and $\Res_{L_2} \xi_2$ are automorphic.
Unless $L_1L_2/K_1$ and $L_1L_2/K_2$ both happen to be solvable,
we cannot apply base change to deduce that
$\Res_{L_1L_2} \xi_1$ and $\Res_{L_1L_2} \xi_2$ are automorphic.

In practice, however, potential automorphy of a $G_K$-representation $\xi$ does not arise in a vacuum.
We typically have two ingredients.
The first is an automorphy lifting theorem which -- for any finite extension $K'/K$
satisfying some conditions which are preserved under compositum and
Galois closure -- given a $G_{K'}$-representation $\rho'$ with big image satisfying
some $p$-adic Hodge theory conditions whose residual representation is automorphic and also has big image,
implies that $\rho'$ itself is automorphic.
The second is a residual representation
$\rhobar \colon G_K \ra \GL_m(\Flbar)$ that
is strongly automorphic (i.e.\ $\Res_{G_{K'}} \rhobar$ is automorphic for every $K'/K$),
and satisfies the aforementioned big image conditions for $K'/K$ linearly disjoint
from some fixed extension $K^{\t{avoid}}/K$.
Then, an argument due to Taylor~\cite{taylor-pot} is used to show that the existence of an $L$-point
on an appropriate moduli space -- for any $L$ satisfying all the above conditions --
implies that $\Res_{G_L} \xi$ is automorphic.

The Moret--Bailly theorem is then used to find such an extension $L$ and an $L$-point 
on an appropriate moduli space $Y$.
Throughout this article,
we use the formulation of the Moret--Bailly theorem given in~\cite[Proposition 3.1.1]{blggt}.
As noted, any such
point implies the automorphy of $\Res_{G_L} \xi$.
If $Y$ has an $L$-point, it certainly has a $\tilde{L}$-point for any $\tilde{L} \supset L$.
However, such a $\tilde{L}$ need not satisfy the hypotheses of our automorphy lifting
theorem and our strongly automorphic residual representation with big image.

If potential automorphy of $\xi_i$ ($i \in \{1,2\}$) is proved by finding a point on
$Y_i$ with associated data $S_i$, $K^{\t{avoid}}_i/K$, and $\Omega_{v,i}$ as above,
then we can prove
potential automorphy of $\xi_1$ and $\xi_2$ over a common extension $L/K$ by applying
the Moret--Bailly theorem to $Y_1 \times Y_2$,
taking $S := S_1 \cup S_2$, $K^{\t{avoid}} := K_1^{\t{avoid}} K_2^{\t{avoid}}$,
and $\Omega_v := \Omega_{v,1} \times \Omega_{v,2}$ for $v \in S$ 
(where we set $\Omega_{v,i} := Y_i$ $v \not in S_i$).

We say that $\xi$ and $\xi'$ are MB-potentially automorphic if their potential automorphy
follows from~\cref{thm:pot-aut} (which is proved using a Moret--Bailly argument) 
or from a Moret--Bailly argument involving~\cref{thm:gsp4-mod-lift}.

\begin{lemma}
  \label{lem:strong-pot-aut-props}
  Let $\xi, \xi' \colon G_K \ra \GL_n(\Qlbar)$ be Galois representations 
  which are MB-potentially automorphic.
  Then,
  \begin{enumerate}
    \item The direct sum $\xi \oplus \xi'$ is potentially automorphic;
    \item If $K/K''$ is a Galois extension, $\Ind_{G_K}^{G_{K''}} \xi$ is potentially automorphic;
    \item If $K'/K$ is a solvable Galois extension, $\Res_{G_{K'}} \xi$ is potentially automorphic.
  \end{enumerate}

  Furthermore, any sequence of these operations is also potentially automorphic.
  If $\xi$ and $\xi'$ are automorphic and any inductions are over solvable Galois extensions,
  we may replace potential automorphy with automorphy in the conclusions.
\end{lemma}

\begin{proof}[Sketch]
  \begin{enumerate}
    \item This follows from applying the Moret--Bailly theorem to $Y := Y_1 \times Y_2$,
      as discussed above the lemma statement.
    \item By the Moret--Bailly theorem, we may assume that there is an
      extension $L/K$ such that $L/K''$ is Galois and $\Res_{G_L} \xi$ is automorphic.
      Therefore, for any $\sigma \in \Gal(L/K)$, $(\Res_{G_L} \xi)_\sigma$ is still a
      representation of $G_L$. We have
      \[\Res_{G_{L}} \paren{\Res_{G_K} \Ind_{G_K}^{G_{K''}} \xi} = \Res_{G_{L}} \paren{\bigoplus_{\sigma \in \Gal(K/K'')} \xi_\sigma} = \bigoplus_{\sigma \in \Gal(K/K'')} (\Res_{G_{L}} \xi)_\sigma,\]
      so the result follows from~\cref{lem:aut-props}.
      If $\xi$ is automorphic and $K/K''$ is solvable, the result follows from solvable
      automorphic induction~\cite{arthur-clozel}.
    \item By the Moret--Bailly theorem, we may assume that there is an extension
      $L/K$ linearly disjoint from $K'/K$ such that $\Res_{G_L} \xi$ is automorphic.
      Then, $LK'/L$ is a solvable Galois extension, and
      by solvable base change~\cite{arthur-clozel},
      $\Res_{G_{LK'}} \Res_{G_L} \xi = \Res_{G_{LK'}} \Res_{G_{K'}} \xi$ is
      automorphic.
  \end{enumerate}

  If we have a sequence of such operations, we impose all the relevant conditions
  when applying the Moret--Bailly theorem at the start, so that the field $L$ over which
  we have automorphy has all the properties we want.
  If $\xi$ and $\xi'$ are automorphic, we run the same proofs with $L = K$.
\end{proof}

The following two theorems are our main inputs for proving potential automorphy results.

\begin{theorem}[{\cite[Corollary 7.1.12]{ten-author}}]
  \label{thm:pot-aut}
  Let $K/\Q$ be a totally real or CM extension,
  and $\cR$ a weakly compatible system of strongly irreducible $2$-dimensional $G_K$-representations 
  with Hodge--Tate weights $(0,1)$.
  Then, $\cR$ (and in particular, any of its constituent Galois representations)
  is potentially automorphic.
\end{theorem}

The second is an automorphy lifting theorem
for representations valued in $\GSp_4(\Qpbar)$.

\begin{theorem}[{\cite[Theorem 8.4.1]{bcgp}}]
  \label{thm:gsp4-mod-lift}
  Let $K$ be a totally real number field, $p \geq 3$ a rational prime totally split in $K/\Q$,
  and $\xi \colon G_{K} \ra \GSp_4(\Qpbar)$ a continuous
  Galois representation such that
  \begin{itemize}
    \item $\xi$ has cyclotomic similitude character;
    \item For all $v | p$, $\xi|_{G_{K_v}}$ is $p$-distinguished weight $2$ ordinary;
    \item $\overline{\xi}$ is vast and tidy in the sense of~\cite[Definitions 7.5.6 and 7.5.11]{bcgp};
    \item $\overline{\xi}$ is automorphic, associated to an automorphic 
      representation $\pi$ of $\GSp_4(\AA_K)$ that 
      is parallel weight $2$, ordinary at $v | p$, has central character $|\cdot|^2$,
      and has an associated (characteristic $0$) Galois representation $\rho_\pi$;
    \item $\xi$ and $\rho_\pi$ are pure at all finite places of $K$;
    \item The restriction $\xi|_{G_{K_v}}$ is potentially crystalline and has Hodge--Tate weights $(0, 0, 1, 1)$
      for every $v | p$
  \end{itemize}
  Then, $\xi$ is automorphic.
\end{theorem}

\cite{bcgp} use the convention of abelian varieties having inverse cyclotomic similitude
character, and thus state their automorphy lifting theorems for representations with inverse
cyclotomic similitude. In this paper, we use the opposite convention. 
As such, in this paper, a representation is $p$-distinguished weight $2$-ordinary
if it satisfies~\cite[Definition 7.3.1]{bcgp} but with $\vareps$ replacing $\vareps^{-1}$
everywhere. 

Also, note that $\overline{\xi}$ is vast and tidy if its image contains $\Sp_4(k)$ for some
finite extension $k/\Fp$.

\subsection{Compatible systems of Galois representations}
\label{subsec:compatible}

In this subsection, we give a slightly nonstandard definition of a weakly compatible system
of Galois representations, and then define several operations on compatible systems.
Throughout,
we refer to~\cref{subsec:embeddings} for notation pertaining to embeddings of number fields.
Our primary aim is to define the ``coefficient restriction'' of a compatible system,
motivated by the following example. 

\begin{example}
  Let $A$ be the $\GL_2$-type abelian variety $A_f$ associated to a weight $2$ modular newform $f$
  with coefficient field $E/\Q$. 
  For simplicity, assume that $E/\Q$ is Galois.
  For any $\ell$, we have
  \begin{equation}
    \label{eq:gl2-decomp}
    \rho_{A,\ell} \otimes \Qlbar \cong \bigoplus_{\tau \in \Gal(E/\Q)} \rho_{\prescript{\tau}{}{\! f}},
  \end{equation}
  where each $\rho_{\prescript{\tau}{}{\!f}} \colon G_\Q \ra \GL_2(\Qlbar)$
  is the $2$-dimensional Galois representation
  associated to the newform (\cite[Theorem 6.5.4]{diamond-shurman}) $^\tau \! f$.
  We would like to think of $\rho_{A,\ell}$ as the direct sum of the ``Galois conjugates''
  of $\rho_f$.
  If $\ell$ is totally inert in $E$, this is literally correct, as $\Gal(E/\Q) \cong \Gal(E_\lambda/\Ql)$
  and we have $\rho_{\prescript{\tau}{}{\!f}} \cong \prescript{\tau}{}{\!\rho_f}$ and $\rho_{A,\ell}$ is the direct sum of
  external Galois conjugates of $\rho_f$.
  However, if $\ell$ splits completely in $E$, the representation $\rho_f$ is valued in $\Ql$
  and has no nontrivial Galois conjugates.
  In this case, the Galois representations associated to $^\tau \!f$
  cannot be obtained from $\rho_f$, and must be logged separately. In order to
  reconstruct~\cref{eq:gl2-decomp}, we need the full data of the compatible system.

  Let $\cR_f$ be the $2$-dimensional compatible system of $G_\Q$-representations
  with coefficients in $E$ attached to $f$. Then, the operator $\CRes_{E/\Q}$ will be
  defined so that
  \[\cV(A) \cong \CRes_{E/\Q}(\cR_f).\]
\end{example}

Intuitively, for a compatible system $\cR$ with coefficients in $E$,
we want to define \[\CRes_{E/\Q}(\cR_f) := \bigoplus_{\tau \in \Gal(E/\Q)} \prescript{\tau}{}{\!\cR_f},\]
where $^\tau \! \cR_f$ is the ``external Galois conjugate'' of $\cR_f$. 
In the usual definition of weakly compatible system, for each rational prime $\ell$,
there is one representation $r_\lambda$ in $\cR$ for each prime $\lambda | \ell$ of $E$.
To more easily define $^\tau \! \cR_f$, 
we will work with a definition of weakly compatible system 
(equivalent to the usual one) which for each rational prime $\ell$ 
tracks one representation $r_{\ell, \iota}$ for each $\iota \in \Sigma_E$.
When $E/\Q$ is not Galois, it no longer makes sense to sum over $\tau \in \Gal(E/\Q)$.
Instead, we think of our coefficient field $E$ as being embedded into $\Qbar$ 
(via some $\iota_0 \in \Sigma_E$) 
and let $\tau$ range over automorphisms of $\Qbar$ which take elements of $E$
to their Galois conjugates.
With these considerations in mind, we now define weakly compatible systems.
\begin{definition}
  \label{def:compat-system}
  Let $K$ be a number field, $(E, \iota_0)$ an embedded number field, and
  $S$ a finite set of primes of $K$.
  A weakly compatible system of $m$-dimensional semisimple continuous Galois representations over a field $K$
  unramified away from $S$ with
  coefficients in $(E,\iota_0)$ consists of, for each rational prime $\ell$ and
  each $\iota \in \Sigma_E$,
  a representation $r_{\ell, \iota} \colon G_K \ra \GL_m(\Qlbar)$
  such that:
  \begin{enumerate}
    \item Away from $S$ and the primes of $K$ dividing $\ell$, $r_{\ell, \iota}$ is unramified;
    \item If $\iota$ and $\iota'$ are in the same $G_{\Ql}$-orbit,
      then $r_{\ell, \iota}$ and $r_{\ell, \iota'}$ are externally Galois conjugate by an
      element of $G_{\Ql}$;
    \item For all $v \notin S$, there is a polynomial $Q_v(X) \in \im(\iota_0)[X] \subset \Qbar[X]$ (independent of $\ell$)
      such that for all $\ell$ not dividing the residue characteristic of $v$,
      $r_{\ell, \iota}$ is unramified at $v$ and
      the characteristic polynomial of $r_{\ell, \iota}(\Frob_v)$ is
      $(\jmath_\ell \circ \tildiota)(Q_v)$; 
    \item Each $r_{\ell, \iota}$ is de Rham at places $v | \ell$ of $K$,
      and crystalline when $v \notin S$.
  \end{enumerate}

  We denote these data by the $5$-tuple $\cR = (K ; (E, \iota_0), S, \{Q_v(X)\}_{v}, \{r_{\ell, \iota}\}_{\ell, \iota})$.
\end{definition}

By the second property in~\cref{def:compat-system}, we can specify $\cR$ by specifying,
for each $\ell$, one $r_{\ell, \iota}$ in each $G_{\Ql}$-orbit.
Because the $G_{\Ql}$-orbits in $\Sigma_E$ correspond to prime ideals of $E$ above $\ell$,
this is equivalent to specifying representations $\{r_\lambda\}_\lambda$ for each $\lambda | \ell$.
Typical treatments of compatible systems (e.g.~\cite[5.1]{blggt}) implicitly fix once and for all,
for each $\ell$, a collection of orbit representatives $\{\iota_\lambda\}_{\lambda | \ell}$,
and define compatible systems by specifying representations $\{r_\lambda\}_\lambda$ where
$\lambda$ ranges over the primes of $E$.
In this subsection, explicitly tracking all $[E:\Q]$ representations for each $\ell$
will ameliorate the definition of
operations involving Galois conjugation, but does not actually
change the underlying objects which we are working with.
Later in the paper, we also fall back to the more standard $\{r_\lambda\}_\lambda$ notation
and suppress the marked embedding $\iota_0$
when the added granularity is not necessary.

\begin{remark}
  We deviate from the usual notation for compatible systems
  (e.g.~\cite[5.1]{blggt}),
  by specifying the base field $K$
  and by not specifying the Hodge--Tate weights $\{H_\tau\}_{\tau \colon K \hra \overline{E}}$.
  We specify $K$ because we work with operations on compatible systems
  that change $K$ (e.g.\ induction).
  While the Hodge--Tate weights are important, the majority of the compatible systems
  appearing in this article are self-dual up to similitude and are associated to abelian varieties,
  and the Hodge--Tate weights are always half zeroes and half ones in these cases.
  If $\cR$ is unitary type, then this need not hold,
  but in this article we do not work substantially with unitary type compatible systems.
\end{remark}

We now define several operations on weakly compatible systems.

\begin{definition}
  Let $\cR := \paren{K ; (E, \iota_0), S, \{Q_v(X)\}_v, \{r_{\ell, \iota}\}_{\ell, \iota}}$
  be a weakly compatible system.
  \begin{enumerate}
    \item For any extension of embedded fields $(E^\diamond, \iota^\diamond_0)/ (E, \iota_0)$,
      we can define the ``coefficient-wise extension''
      \[\cR_{(E^\diamond, \iota^\diamond_0)} := \paren{K ; (E^\diamond, \iota^\diamond_0), S, \{Q_v(X)\}_v, \
        \{r_{\ell, \iota^\diamond} := r_{\ell, \iota^\diamond|_{(E, \iota_0)}}\}_{\ell, \iota^\diamond}},\]
        where $\iota^\diamond|_{(E, \iota_0)}$ is as defined in~\cref{subsec:embeddings}.
    \item Given another compatible system 
      $\cR' = (K; (E', \iota'_0), S', \{Q'_v(X)\}_v, \{r'_{\ell, \iota'}\}_{\ell, \iota'})$
      and an embedded number field $(E^\diamond, \iota_0^\diamond)$ extending both $(E, \iota_0)$ and 
      $(E', \iota'_0)$, we can define
      \[\cR \oplus \cR' := \paren{K ; (E^\diamond, \iota^\diamond_0), S \cup S', \{Q_vQ'_v\}_v, \{r_{\ell, \iota^\diamond|_{(E, \iota_0)}} \oplus r'_{\ell, \iota^\diamond|_{(E', \iota'_0)}}\}_{\ell, \iota^\diamond}}.\]
    \item The tensor product of compatible systems $\cR$ and $\cR'$ is defined analogously
      to the direct sum, with $\otimes$ replacing $\oplus$ everywhere and with an appropriate 
      definition of Frobenius characteristic polynomials.
    \item For any $\sigma \in G_\Q$, the ``internal'' Galois conjugate
      (in the sense of~\cref{subsec:notation}) of $\cR$ by $\sigma$ is
      \[\cR_\sigma := \paren{\sigma^{-1}(K) ; (E,\iota_0), \sigma^{-1}(S), \{Q_{\sigma(v)}(X)\}_v, \{(r_{\ell, \iota})_\sigma\}_{\ell, \iota}}.\]
    \item For any $\tau \in G_\Q$, the ``external'' or ``coefficient-wise'' Galois conjugate is
      \[^\tau \cR := \paren{K ; (E, \tau \circ \iota_0), S, \{^\tau Q_v(X)\}_v, \{r_{\ell, \iota}\}_{\ell, \iota}}.\]
      It may seem surprising that $r_{\ell, \iota}$ do not change here.
      When $E/\Q$ is Galois, one can indeed define external Galois conjugation by leaving $E$ fixed
      and permuting the sets $\{r_{\ell, \iota}\}_{\iota \in \Sigma_E}$. 
      To allow $E/\Q$ to be non-Galois, we leave the $\{r_{\ell, \iota}\}$ unchanged
      and instead change the embedding of our coefficient field.
    \item For any $(E'', \iota''_0)$ contained in $(E, \iota_0)$,
      suppose that $Q_v(X) \in \im(\iota''_0)[X]$ for every prime $v \notin S$ of $K$. We define
      \[\Des_{E''}(\cR) := (K ; (E'', \iota''_0), S, \{Q_v(X)\}_v, \{r_{\ell, \iota''} := r_{\ell, \iota} \t{ for any $\iota \in \Sigma_E$ extending $\iota''$}\}_{\ell, \iota''}),\]
      where ``extending'' is in the sense of~\cref{eq:extends}.
      Because we are working with characteristic $0$ representations over an algebraically closed field 
      of a compact group,
      the Brauer--Nesbitt theorem and Chebotarev density ensure that this operation is well-defined
      (independent of the choice of $\iota$ extending each $\iota''$).
      If the hypothesis for applying $\Des_{E''}$ holds, we say that $\cR$ coefficient-wise
      descends to $E''$.
    \item For any $(E'', \iota''_0) \subset (E, \iota_0)$,
      \[\CRes_{E/E''}(\cR) := \Des_{E''} \paren{\bigoplus_{\tau \in \cT} \prescript{\tau}{}{\!\cR}},\]
      where $\cT$ is any collection of $[E:E'']$ elements of $G_\Q$ for which 
      $\{\tau \circ \iota_0\}_{\tau \in \cT} \subset \Sigma_E$ is the set of embeddings
      of $E$ extending $\iota''_0$, and where the direct sum is taken in the Galois closure
      $(E^\gal, \iota^\gal_0)$ with an arbitrarily chosen embedding $\iota^\gal_0$.  
      In particular, if $E'' = \Q$, then in the notation of~\cref{subsec:embeddings}, we can take
      $\cT := \{\tildiota \colon \iota \in \Sigma_E\}$.
    \item For any subfield $F \subset K$,
      \[\Ind_{K}^F(\cR) := \paren{F ; E, S' := \{v|_F \colon v \in S\} \cup \{v | \mathrm{disc}(K/F)\}, \{Q'_{v'}(X)\}_{v' \in |F| \setminus S'}, \{\Ind_{G_K}^{G_F} r_\lambda\}_\lambda}\]
      where each $Q'_v(X)$ is an appropriate polynomial which one can check has coefficients in $E[X]$ (or see e.g.\ \cite[VII \S 10]{neukirch}).
    \item For any extension $K'/K$, we define
      \[\Res_{K'}(\cR) := \paren{K' ; E, S' := \{w \colon w | v \t{ for some $v \in S$}\}, \{Q_w(X)\}_{w \in |K'| \setminus S'}, \{\Res_{G_{K'}} r_\lambda\}_\lambda},\]
      where, writing $f_w$ for the residue field degree at $w$,
      each $Q_w(X) \in E[X]$ is the polynomial whose roots are the
      $f^{\t{th}}_w$ powers of the roots of $Q_v(X)$.
  \end{enumerate}
\end{definition}

Because the hypothesis for applying $\Des_{E''}$ is a condition on
Frobenius characteristic polynomials,
and the Frobenius characteristic polynomials in a compatible system are
``independent of $\iota$ and $\ell$'' in an appropriate sense
(the third condition of~\cref{def:compat-system}),
we can verify this hypothesis on a single $r_{\ell, \iota}$.
We record this as a lemma for future use.

\begin{lemma}
  \label{lem:descent-cond}
  To prove coefficient-wise descent of $\cR$ to $(E'', \iota''_0)$,
  it suffices to fix a rational prime $\ell$ and an $\iota \in \Sigma_E$
  and show that for every $v \notin S$ for which $\ell$ does not divide the residue characteristic of $v$,
  $r_{\ell, \iota}(\Frob_v)$ has characteristic polynomial in
  $(\jmath_\ell \circ \tildiota \circ \iota''_0)(E'') = (\jmath_\ell \circ \iota'')(E'')$,
  where $\iota'' := \tildiota \circ \iota''_0 \in \Sigma_{E''}$.
\end{lemma}
Note that this is a substantially stronger condition than simply showing
that the characteristic polynomial of every $r_{\ell, \iota}$ lies in $E''_{\lambda''}$ for some $\lambda'' | \lambda$
(e.g.\ the latter is automatic when $\lambda''$ splits completely in $E/E''$).

The main motivation to define compatible systems using embedded coefficient fields and,
for each $\ell$, to track $\{r_{\ell, \iota}\}_{\iota \in \Sigma_E}$ instead of simply
the $G_{\Ql}$-orbit representatives $\{r_\lambda\}_{\lambda | \ell}$, is in order to define
the operation $\CRes_{E/E''}$ above. 

If $\cR$ and $\cR'$ are absolutely irreducible,
then $\CRes_{E/E''} \cR \cong \CRes_{E/E''} \cR'$
if and only if $\cR' \cong \prescript{\tau}{}{\cR}$ (after passing to some common embedded field) 
for some $\tau \in G_\Q$ fixing $(E'', \iota_0'')$.
We say that an $m$-dimensional compatible system $\cR$ is Schur unobstructed if for all $\ell$ and $\iota$, $r_{\ell, \iota}$
stabilizes an $m$-dimensional $E_\lambda$-vector space -- where $\lambda | \ell$ is the prime ideal
of $E$ associated to $\iota$ -- and hence can be defined over $E_\lambda$
(and not just over $\overline{E_\lambda} = \Qlbar$).

\begin{remark}
Note that $\cR$ coefficient-wise descending to $E''$ is only a statement about the field of definition
of the Frobenius characteristic polynomials.
Each representation $r_{\ell, \iota''}$ will still typically only
be defined over $\Qlbar$. In particular, $\cR$ coefficient-wise descending
to $E''$ does not necessarily mean that $\Des_{E''} \cR$ is Schur unobstructed.
\end{remark}

We say that $\cR$ is of symplectic (resp. orthogonal) type
if every $r_{\ell, \iota}$ is essentially self-dual and preserves a
symplectic (resp. orthogonal) pairing up to similitude.
If the base field of $\cR$ is totally real and $\cR$ is symplectic or orthogonal type,
we write that $\cR$ is odd type if its similitude character is
totally odd.
Suppose that $E$ is CM, with totally real subfield $E^+$ and complex conjugation
automorphism $c$.
We say that $r_{\ell, \iota}$ is essentially conjugate self-dual if
$r^\vee_{\ell, \iota} \cong r_{\ell, \iota \circ c} \otimes \chi$
for some character $\chi$.
We say that $\cR$ is of unitary type if every $r_{\ell, \iota}$ is essentially
conjugate self-dual.

\subsection{Representation theoretic lemmas}

For $\xi$ a representation of $G$, $\Res_H \xi \cong (\Res_H \xi)_\sigma$ for all $\sigma \in G$.
The following lemma captures the extent to which the converse (or at least, some projective
version thereof) holds.

\begin{lemma}
  \label{lem:conj-res}
  Let $G$ be a group, $H \subseteq G$ be a finite-index normal subgroup,
  and $V$ a finite-dimensional vector space over an algebraically closed field $\kbar$.
  Let $\rho \colon H \ra \GL(V)$ be an irreducible representation
  such that $\rho_\sigma \cong \rho$ for all $\sigma \in G$.

  We can associate a cocycle $[c] \in H^2(G/H, \kbar^\times)$ to $(G,\rho)$,
  and there exists a representation $\tilde{\rho} \colon G \ra \GL(V)$
  such that $\Res_H \tilde{\rho} \cong \rho$ (an extension of $\rho$ to $G$)
  if and only if $[c]$ vanishes.
\end{lemma}

\begin{example}
  \label{ex:bao-1}
  The nontrivial character of $\{\pm 1\} \subset Q_8$ is stable under conjugation, but
  is not the restriction of any character of $Q_8$. I learned this example from
  Chengyang Bao. Indeed, $Q_8 / \{\pm 1\} \cong (\Z/2\Z)^2$ and one can check
  that $H^2((\Z/2\Z)^2, \C^\times) \cong \Z/2\Z$.
\end{example}

\begin{proof}
  This is a standard result in Clifford theory, and a proof can also be found in e.g.~\cite{isaacs}.
  Choose representatives $\tilde{\sigma} \in G$ for each $\sigma \in G/H$.
  To specify an extension $\tilde{\rho}$ to $G$, it is sufficient to specify the values of
  $T_{\tilde{\sigma}} := \tilde{\rho}(\tilde{\sigma})$ for all $\sigma \in G/H$.
  We can then define $\tilde{\rho}(\tilde{\sigma} h) := T_{\tilde{\sigma}} \rho(h)$.
  %This map is well-defined.
  Let $h_{\sigma, \sigma'} := \widetilde{\sigma \sigma'}^{-1} \tilde{\sigma} \tilde{\sigma}'$.
  The map $\tilde{\rho}$ is a group homomorphism if and only if
  \[T_{\tilde{\sigma}} \rho(h) T_{\tilde{\sigma}'} \rho(h') \
  = T_{\widetilde{\sigma \sigma'}} \rho(h_{\sigma, \sigma'}) \rho(\tilde{\sigma}'^{-1} h \tilde{\sigma}' h')\]
  for all $\sigma, \sigma' \in G/H$ and $h, h' \in H$.
  Equivalently, we require that
  \begin{equation}
    \label{eq:clifford-1}
    T_{\tilde{\sigma}} T_{\tilde{\sigma}'} \
    = T_{\widetilde{\sigma \sigma'}} \rho(h_{\sigma, \sigma'}) \qquad \t{ and } \
    \qquad \rho(\tilde{\sigma}'^{-1} h \tilde{\sigma}') = T_{\tilde{\sigma}'}^{-1} \rho(h) T_{\tilde{\sigma}'}
  \end{equation}
  for all $\sigma, \sigma' \in G/H$ and $h, h' \in H$.
  The second condition in~\cref{eq:clifford-1} means that each $T_{\tilde{\sigma}}$ must intertwine $\rho$ and $\rho_{\tilde{\sigma}}$ --
  such intertwiners exist by our assumption that $\rho \cong \rho_{\tilde{\sigma}}$, and are well-defined up to scaling by Schur's lemma.
  By definition of $h_{\sigma, \sigma'}$,
  \[\rho(x) \
    = \rho((h_{\sigma, \sigma'}^{-1} \widetilde{\sigma \sigma'}^{-1} \
          \tilde{\sigma} \tilde{\sigma}') x (h_{\sigma, \sigma'}^{-1} \
          \widetilde{\sigma \sigma'}^{-1} \tilde{\sigma} \tilde{\sigma}')^{-1}) \
    = (\rho(h_{\sigma, \sigma'}^{-1}) T_{\widetilde{\sigma \sigma'}}^{-1} T_{\tilde{\sigma}} \
          T_{\tilde{\sigma}'}) \rho(x) (\rho(h_{\sigma, \sigma'}^{-1}) \
          T_{\widetilde{\sigma \sigma'}}^{-1} T_{\tilde{\sigma}} T_{\tilde{\sigma}'})^{-1}.\]
  Again by Schur's lemma, $\rho(h_{\sigma, \sigma'}^{-1}) T_{\widetilde{\sigma \sigma'}}^{-1} T_{\tilde{\sigma}} T_{\tilde{\sigma}'}$ is a scalar, so
  the first condition in~\cref{eq:clifford-1} always holds up to scaling.
  Let
  $c(\sigma, \sigma') := \rho(h_{\sigma, \sigma'})^{-1} T_{\widetilde{\sigma \sigma'}}^{-1} \
    T_{\tilde{\sigma}} T_{\tilde{\sigma}'}$.
  %This quantity is independent of the choices of lifts $\tilde{\sigma}$ and $\tilde{\sigma}'$.
  Furthermore, one can check that $c$ is a $2$-cocycle for $G/H$,
  and that the associated class $[c] \in H^2(G/H, \kbar^\times)$
  is well-defined independent of the choices of lifts $\{\tilde{\sigma}\}$ and 
  intertwiners $\{T_{\tilde{\sigma}}\}$.
  In particular, $[c]$ vanishes if and only if there exist intertwiners $\{T_{\tilde{\sigma}}\}$
  satisfying the conditions of~\cref{eq:clifford-1}.
\end{proof}

\begin{remark}
  Suppose we want to work with projective representations instead of genuine representations.
  Suppose that $\Proj \rho_\sigma \cong \Proj \rho$ for all $\sigma \in G$.
  If we are only interested in finding projective extensions of $\rho$,
  then we only need~\cref{eq:clifford-1} to hold up to scaling,
  and setting $\tilde{\rho}(\tilde{\sigma}) := T_{\tilde{\sigma}}$ (for any choice of intertwiner)
  for all $\sigma$ is good enough for this.
  Therefore, there always exists a projective representation $\tilde{\rho}$ such that
  $\Res_H \tilde{\rho} \cong \Proj \rho$ (with no cocycle condition).
\end{remark}

In general, we will not be able to assume that $H^2(G/H, \kbar^\times) = 0$ (see~\cref{ex:bao-1}),
although this is true when $G/H$ is cyclic.
In our application however, $G$ is the absolute Galois group of a number field,
and we can use Tate's theorem to say something stronger.

\begin{corollary}
  \label{cor:gal-conj-res}
  Let $F'/F$ be a finite Galois extension of number fields, $V/\kbar$ be a finite-dimensional
  vector space over an algebraically closed characteristic $0$ field,
  and $\rho \colon G_{F'} \ra \GL(V)$ be a strongly irreducible continuous representation
  such that $\rho_\sigma \cong \rho$ for all $\sigma \in \Gal(F'/F)$.
  Then, there exists a representation $\xi \colon G_F \ra \GL(V)$ and a
  finite-order character $\psi \colon G_{F'} \ra \kbar^\times$ such that
  $\Res_{G_{F'}} \xi \cong \rho \otimes \psi$ 
  (and hence $\Res_{\ker \psi} \xi \cong \Res_{\ker \psi} \rho$).
\end{corollary}

\begin{proof}
  Tate proved (see~\cite[Theorem 2.11]{pat-tate}) that
  $H^2(G_F, \mu_{\infty}(\kbar)) = 0$, where we take continuous cohomology and impose
  the discrete topology and trivial Galois action on $\mu_{\infty}(\kbar)$.
  Since $\coker(\mu_\infty(\kbar) \hra \kbar^\times)$ is uniquely
  divisible, $H^2(G_F, \coker(\mu_\infty(\kbar) \hra \kbar^\times)) = 0$.
  Thus, $H^2(G_F, \kbar^\times) = 0$.
  Because
  \[H^2(G_F, \kbar^\times) = \
    H^2(\varprojlim \Gal(\tilde{F}/F), \kbar^\times) = \
    \varinjlim_{\tilde{F}/F} H^2(\Gal(\tilde{F}/F), \kbar^\times),\]
  for any nonzero class $[c] \in H^2(\Gal(F'/F), \kbar^\times)$ there exists a finite Galois
  extension $\tilde{F}/F$ such that the image of $[c]$ in $H^2(\Gal(\tilde{F}/F), \kbar^\times)$ is $0$.
  By~\cref{lem:conj-res}, it follows that
  $\Res_{G_{\tilde{F}}} \rho$ admits an extension $\xi$ to $G_F$.
  By the irreducibility of $\rho$ and Frobenius reciprocity, there is
  a finite-order character $\psi$ of
  $\Gal(\tilde{F}/F')$ such that $\Res_{G_{F'}} \xi \cong \rho \otimes \psi$.
\end{proof}

%We can apply~\cref{cor:gal-conj-res} to lift not only individual representations
%but compatible systems of representations.

\begin{lemma}
  \label{lem:artin-tensor}
  Let $H$ be a finite-index normal subgroup of $G$.
  Suppose that $\rho$ is an absolutely irreducible representation of $H$ 
  over a characteristic $0$ algebraically closed field and 
  $\tilde{\rho}$ is a semisimple representation of $G$
  extending $\rho$. If $\xi$ is a semisimple representation of $G$ such that $\angs{\Res_H \xi, \rho} = r$,
  then there exists an $r$-dimensional representation $\varrho$ of $G/H$ such that
  $\tilde{\rho} \otimes \varrho$ is a subrepresentation of $\xi$.
\end{lemma}

\begin{proof}
  Because $\rho$ has an extension to $G$,
  \[\Ind_H^G \rho = \bigoplus_{\varrho'} (\tilde{\rho} \otimes \varrho')^{\oplus \dim \varrho'},\]
  where $\varrho'$ ranges over the irreducible representations of $G/H$.
  By Frobenius reciprocity,
  \[r = \angs{\Res_H \xi, \rho} = \angs{\xi, \bigoplus (\tilde{\rho} \otimes \varrho')^{\oplus \dim \varrho'}}.\]
  As such, $\tilde{\rho} \otimes \paren{\bigoplus_{\varrho' \in S} \varrho'}$
  is a subrepresentation of $\xi$
  for some multiset $S$ of $\varrho'$ such that $\sum_{\varrho' \in S} \dim \varrho' = r$,
  and we define $\varrho := \bigoplus_{\varrho' \in S} \varrho'$.
\end{proof}

\section{A structure theorem for Galois representations of abelian varieties}
\label{sec:structure}

In this section, we prove~\cref{thm:structure}.
We note again that, while we were unaware of it when writing this paper,
\cref{cor:structure}, the same structural result on the level of $\ell$-adic Galois representations,
first appears in~\cite[Theorem 1.1]{fite-guitart}.

\subsection{Proving the structure theorem}
\label{subsec:structure-proof}

Let $A/F$ be a $g$-dimensional geometrically simple abelian variety over a number field $F$.
Let $D := \End^0_{\Fbar}(A)$ (the geometric endomorphism algebra of $A$),
and let $E$ be the center of $D$. $E$ is a number field,
and we define $e := [E:\Q]$ and $r := \sqrt{\dim_E D}$.
By~\cite[Proposition 2.2]{silverberg}, there exists a
unique minimal extension $L/F$ such that all the endomorphisms in $D$ are defined over $L$,
and this $L/F$ is Galois.
Because any automorphism of $D$ preserves its center $E$, the
Galois action of $\Gal(L/F)$ on $D$ restricts to an action on $E$.
We define $K/F$ as the field fixed by the kernel of this action --
it is the minimal extension over which $A$ has endomorphism algebra 
containing $E$, and it is automatically Galois.

Let $\cV := \cV(A) = (F ; \Q, S, \{Q_v(X)\}_v, \{\rho_{A,\ell}\}_\ell)$ be the compatible system
of Galois representations associated to $A$, where $V_\ell(A) := H^1_\et(A, \Ql)^\vee$,
$\rho_{A,\ell}$ is the Galois representation on $V_\ell(A)$, and $S$
is the set of primes of bad reduction for $A$.

By Faltings' theorem~\cite{faltings}, $\End_{G_{F'}}(V_\ell(A)) \cong \End_{F'}(A) \otimes \Ql$
for any finite extension $F'/F$.
In particular, taking $F' = L$,
$\End^0_L(A) \otimes \Qlbar = D \otimes \Qlbar \cong M_r(\Qlbar)^e$, and so
\begin{equation}
  \label{eq:0}
  \Res_{G_L} V_\ell(A) \otimes \Qlbar \cong \bigoplus_{i \in [e]} \rho_i^{\oplus r}
\end{equation}
for irreducible $\f{2g}{er}$-dimensional representations $\{\rho_i\}_{i \in [e]}$.

By the Albert classification, $\End^0_{F'}(A)$ for any $F'/F$ is either
a totally real field ($A_{F'}$ is type I), a totally indefinite quaternion algebra over a totally real field
($A_{F'}$ is type II), a totally definite quaternion algebra over a totally real field ($A_{F'}$ is type III),
or a division ring whose center is a CM field ($A_{F'}$ is type IV).
We say that $A$ is geometrically type X if $A_{\Fbar}$
has Albert type X.
Note that the geometric Albert type and the Albert type often differ,
so the distinction is important.

\structure

Suppose that $E' \hra \End_{F'}^0(A)$. Then, setting $e' := [E':\Q]$, we can write
\begin{equation}
  \label{eq:structure-2}
  \Res_{G_{F'}} \rho_A \colon G_{F'} \ra \GL_{\f{2g}{e'}}(E' \otimes \Ql) \cong \prod_{\lambda' | \ell} \GL_{\f{2g}{e'}}(E'_{\lambda'}),
\end{equation}
and we define $\rho'_{\lambda'} \colon G_{F'} \ra \GL_{\f{2g}{e'}}(E'_{\lambda'})$
to be the projection of $\Res_{G_{F'}} \rho_A$ onto the factor corresponding to $\lambda'$.
Let $V := V_\ell(A)$.
Because $E'$ is commutative, the action of $E'$ on $V \otimes \Qlbar$ decomposes
as a sum of characters $E' \ra \Qlbar$. The possible characters are indexed by
$\{\jmath_\ell \circ \iota' \colon \iota' \in \Sigma_{E'}\}$, and we call the subspace 
where $E'$ acts by $\jmath_\ell \circ \iota'$ the $\iota'$-eigenspace of $V \otimes \Qlbar$
and denote it by $V_{\iota'}$.
Since the $E'$-action commutes with the $G_{F'}$-action, $V_{\iota'}$ is
a $G_{F'}$-subrepresentation for all $\iota' \in \Sigma_{E'}$.
Viewed in this light, the subrepresentation $\rho'_{\lambda'}$ acts on the subspace where the action of
$E'$ factors through the map $E' \hra E'_{\lambda'}$, and, over $\Qlbar$,
this subspace is the direct sum of the eigenspaces $V_{\iota'}$ associated to the embeddings
$\jmath_\ell \circ \iota'$ extending $E' \hra E'_{\lambda'}$.
With $S$ as above, let $S_{F'}$ denote the primes of $F'$ dividing the primes of $S$.

\begin{proposition}[see{~\cite[Theorem 2.1.2]{ribet-real-division}}]
  \label{prop:e-compat}
  The representations $\rho'_{\lambda'}$ appearing below~\cref{eq:structure-2} fit into a
  $\f{2g}{e'}$-dimensional Schur unobstructed compatible system
  $\cW' := \paren{F' ; E', S_{F'}, \{Q_v(X)\}, \{\rho'_{\lambda'}\}}$
  such that $\Res_{G_{F'}} \cV \cong \CRes_{E'/\Q} \cW'$.
\end{proposition}

For any $\ell$, we have
$D \otimes_\Q \Qlbar \cong \prod_{\iota \in \Sigma_E} M_r(\Qlbar)$.
In the $\iota^{\t{th}}$ factor of this decomposition,
an endomorphism $e \in E$ is represented by the scalar $(\jmath_\ell \circ \iota)(e) \in \Qlbar$.
% One way to see this is that D' = E'<i,j>/(i^2 = a, j^2 = b, ij = -ji), and
% D' \otimes_\Q \Qlbar = (E' \otimes_\Q \Qlbar)<i,j>(i^2 = a, j^2 = b, ij = -ji) = \prod_\iota M_2(\Qlbar)
% by Chinese remainder theorem. And by Chinese remainder theorem, the action of E' is via the embedding
% \iota on the \iota-th factor
Applying~\cref{prop:e-compat} with $F' = L$ and $E' = E$, there is a compatible system
$\cU' := (L ; E, S_L, \{Q_w(X)\}_w, \{u'_\lambda\}_\lambda)$, $w$ ranging over primes of $L$
not in $S_L$ and $\lambda$ ranging over primes of $E$, such that
$\Res_{G_L} \cV \cong \CRes_{E/\Q} \cU'$. For our choice of $\ell$,
\begin{equation}
  \label{eq:1}
  \Res_{G_L} \rho_A \cong \bigoplus_{\lambda | \ell} u'_\lambda,
\end{equation}
and there exist representations $u_\lambda$ such that
$u'_\lambda \otimes_{E_\lambda} \Qlbar \cong u_\lambda^{\oplus r}$,
where in the tensor product we choose an arbitrary embedding of $E_\lambda$
into $\Qlbar$.
Note that when $\lambda$ is split in $D$, we do not need to tensor with $\Qlbar$
in order to define $u_\lambda$.
The representations $u_\lambda$ are strongly irreducible as otherwise,
by Faltings' theorem, the geometric endomorphism algebra of $A$ would be larger
than $D$.
Let $w$ be a prime of $L$ not in $S_L$.
Because the characteristic polynomial
$u'_\lambda(\Frob_w)$ is monic, has coefficients in $E$, and is independent of $\lambda$,
the same is true for the characteristic polynomial of $u_\lambda(\Frob_w)$.
Therefore, $\cU := (L ; E, S_L, \{Q_w(X)^{\nf{1}{r}}\}, \{u_\lambda\}_\lambda)$ also defines a
(Schur obstructed, when $r > 1$ and $D$ has nonarchimedean ramification)
weakly compatible system with coefficients in $E$, and $\cU' \cong \cU^{\oplus r}$.
Because the $(u_\lambda)_\lambda$ are strongly irreducible, $\cU$ is strongly irreducible.

Decomposing~\cref{eq:1} even further, we have
\begin{equation}
  \label{eq:main-3}
  \Res_{G_L} \rho_{A} \otimes \Qlbar \cong \bigoplus_{\iota \in \Sigma_E} \xi_\iota^{\oplus r},
\end{equation}
where $\xi_\iota^{\oplus r}$ acts on the subspace $V_\iota$ defined prior to~\cref{prop:e-compat}.
Consider the inner conjugation action of $\sigma \in G_F$ on the direct summands in~\cref{eq:main-3}.
We have
\begin{equation}
  \label{eq:2}
  \bigoplus_{\iota \in \Sigma_E} (\xi_\iota)_\sigma^{\oplus r} \cong \Res_{G_L} (\rho_A)_\sigma \otimes \Qlbar \cong \Res_{G_L} \rho_A \otimes \Qlbar \cong \bigoplus_{\iota \in \Sigma_E} \xi_\iota^{\oplus r},
\end{equation}
where in the middle isomorphism we use that $\rho_A$ is a representation of $G_F$ (and not just of $G_L)$.
By~\cref{eq:2}, $G_F$ acts on the set $\{\xi_\iota\}$ by inner conjugation.
Because $E \hra \End^0_K(A)$, any $\sigma \in G_K$ must respect the $E$-eigenspace
decomposition of $V_\ell(A)$,
and hence conjugation by any $\sigma \in G_K$ must stabilize every $\xi_\iota$.
(As we will see later, $G_K$ is in fact the shared stabilizer of all of the $\xi_\iota$
under the inner conjugation action).

Applying~\cref{prop:e-compat} with $F' = K$ and $E' = E$,
there exists a compatible system of $G_K$-representations
$\cW$ with coefficients in $E$ such that
$\Res_{G_K} \cV \cong \CRes_{E/\Q} \cW$ and $\Res_{G_L} \cW \cong \cU^{\oplus r}$.
By definition, $\cU_\sigma \cong \cU$ for every $\sigma \in G_K$.
We claim that there are compatible systems $\cR$ and $\cA$ of $G_K$-representations,
as in the statement of~\cref{thm:structure},
with coefficients in some extension of $E$,
such that the compatible system $\cR \otimes \cA$ descends to $E$
and $\cW \cong \Des_{E} (\cR \otimes \cA)$.

Fix a prime $\lambda_0 | \ell_0$ of $E$.
We have $(u_{\lambda_0})_\sigma \cong u_{\lambda_0}$ for every $\sigma \in G_K$, so
by~\cref{cor:gal-conj-res}, there exists a $G_K$-representation $r_0$
and a finite Galois extension $M_0/K$ such that
$\Res_{G_{M_0}} r_0 \cong \Res_{G_{M_0}} u_{\lambda_0}$.
By~\cref{lem:artin-tensor}, there then exists an Artin representation
$a_0 \colon G_K \dra \Gal(M_0/K) \ra \GL_r(\overline{\Q_{\ell_0}})$ 
such that $w_{\lambda_0} \cong r_0 \otimes a_0$.
In particular, $r_0 \otimes a_0$ is a subrepresentation of $\Res_{G_K} \rho_A$.
Because $\End_{G_L} V_\ell(A) \otimes \Qlbar \cong D \otimes \Qlbar$, the projective kernel of $a_0$
is $G_L$.

Consider the abelian variety $A' := \Res_{M_0/K} A_{M_0}$,
the Weil restriction to $K$ of the base change to $M_0$ of $A$.
Let $\rho_A := \rho_{A,\ell_0}$ and $\rho_{A'} := \rho_{A', \ell_0}$.
Then, 
$\Ind_{G_{M_0}}^{G_K} (\Res_{G_{M_0}} \rho_A) \cong (\Res_{G_K} \rho_A) \otimes \Q_{\ell_0}[\Gal(M_0/K)]$.
Because $a_0 \otimes \Q_{\ell_0}[\Gal(M_0/K)]$
has a trivial representation summand (consider any irreducible subrepresentation of $a_0^\vee$),
$r_0$ is a direct summand of $\rho_{A'}$.
By~\cite[Lemma 1.6]{gu-k3}, it follows that $r_0$ is a member of a compatible system of
Galois representations $\cR$ over $K$ with coefficients in some extension $E'/E$.
Concretely, this means that $r_0 = r_{\lambda'_0}$ for some prime $\lambda'_0 | \ell_0$ of $E'$.
Up to replacing $\cR$ with a coefficient-wise Galois conjugate, we can assume that
$\lambda'_0 | \lambda_0$ and that $\iota_{\lambda'_0}$ extends $\iota_{\lambda_0}$.
The compatible system $\cR$ is strongly irreducible
because $\Res_{G_{M_0}} \cR \cong \Res_{G_{M_0}} \cU$ and $\cU$ is strongly irreducible.

Assume without loss of generality that $E'$ is large enough so that
$a_0$ can be defined over $E'$.
Then, the Artin representation $a_0$ fits into a compatible system
$\cA = \paren{(\jmath_\ell \circ \sigma_{\lambda'} \circ \jmath_{\ell_0}^{-1})(a_0)}_{\lambda'}$,
where $\lambda' | \ell$ ranges over the primes of $E'$
and $\sigma_{\lambda'} \in G_\Q$ is an element
taking $\iota_{\lambda'_0}$ to $\iota_{\lambda'}$ (recall that these are both elements
of $\Sigma_{E'}$, see~\cref{subsec:embeddings}).
In particular, $a_0 = a_{\lambda'_0}$.

It follows that $\cW' := \cR \otimes \cA$ is a compatible system over $K$ with coefficients in $E'$.
We want to show that $\cW'$ descends to $E$ and that $\cW \cong \Des_E \cW'$.
Fixing a prime $\lambda'$ of $E'$, it suffices to show that
the Frobenius characteristic polynomials of
$w'_{\lambda'} = r_{\lambda'} \otimes a_{\lambda'}$
lie in $((\jmath_\ell \circ \iota_{\lambda'})(E))[X]$.
Because $\cW'$ is a compatible system, these characteristic polynomials
are equal to $\jmath_\ell \circ \iota_{\lambda'} \circ \iota^{-1}_{\lambda'_0} \circ \jmath_{\ell_0}^{-1}$
applied to the Frobenius characteristic polynomial of
$r_{\lambda'_0} \otimes a_{\lambda'_0} \cong w_{\lambda_0}$.
As $w_{\lambda_0}$ is a member of a compatible system $\cW$ with coefficients in $E$
and $\lambda'_0 | \lambda_0 | \ell_0$, its Frobenius characteristic polynomials lie in
$((\jmath_{\ell_0} \circ \iota_{\lambda_0})(E))[X]$.
Because $\iota_{\lambda_0}(E) = \iota_{\lambda'_0}(E)$, it follows
that $\cW'$ descends to $E$ and that
$\cW \cong \Des_{E} \cW' \cong \Des_{E} (\cR \otimes \cA)$
as desired.

So far, we have shown that
\begin{equation}
  \label{eq:structure-4}
  \Res_{G_K} \cV \cong \CRes_{E/\Q} \cW \cong \CRes_{E/\Q} \Des_E (\cR \otimes \cA).
\end{equation}
It remains to understand $\cV$ itself.

Earlier, we fixed an $\ell$ and considered the inner conjugation action of $\sigma \in G_F$ on
$\bigoplus_{\iota \in \Sigma_E} \xi_\iota^{\oplus r}$, and observed that $G_K$ is contained in
the intersection of the stabilizers of the $\xi_\iota$.
Now, we can do better. By~\cref{eq:structure-4}, we have
\[(\Res_{G_K} \cV)_{E^\gal} \cong \bigoplus_{\tau \in \cT} \prescript{\tau}{}{\cW}.\]
For any $\sigma \in G_F$, $(\Res_{G_K} \cV)_\sigma \cong \Res_{G_K} \cV$.
Suppose that $\sigma$ stabilizes $^\tau\cW$ for some $\tau \in \cT$.
Because inner and outer Galois conjugation commute, it follows that $\sigma$ stabilizes
$^\tau\cW$ for every $\tau \in \cT$.
But then, looking at any $r_{\lambda}$, we see that $\sigma$ stabilizes the
$E$-eigenspace decomposition, and hence that it lies in the kernel of the map $G_F \ra \Aut_\Q(E)$.
In particular, any $\sigma \in G_F$ fixing any of the $^\tau\cW$ fixes all of them and
hence lies in $G_K$.
Therefore, $\Gal(K/F)$ acts freely on the $\{^\tau\cW\}_{\tau \in \cT}$,
and hence -- picking an $\ell$, on the $\{w_\iota\}_{\iota \in \Sigma_E}$, where $w_\iota = \xi_\iota \otimes \varrho_\iota$.
Let $S \subset \Sigma_E$ be a set of orbit representatives for the $\Gal(K/F)$ action.
Because $\Res_{G_K} \rho_A \cong \bigoplus_{\iota \in \Sigma_E} w_\iota$ and the $\{w_\iota\}$
are pairwise nonisomorphic, Frobenius reciprocity implies that
\[\rho_A \otimes \Qlbar \cong \bigoplus_{\iota \in S} \Ind_{G_K}^{G_F} w_\iota \cong \bigoplus_{\iota \in S} \Ind_{G_K}^{G_F} (\xi_\iota \otimes \varrho_\iota),\]
proving~\cref{cor:structure}.
The $\Ind_{G_K}^{G_F} w_\iota$ are not guaranteed to be irreducible
(because each $w_\iota$ need not be, as $\varrho_\iota$ can be reducible)
but each $\Ind_{G_K}^{G_F} w_\iota$ is a minimal direct sum of $E$-eigenspaces which are stable
under the $G_F$-action (on $E \hra \End^0_{\Fbar}(A)$). By construction, each is necessarily
an $E_0$-eigenspace as $E_0 = E^{\Gal(K/F)}$. 
Applying~\cref{prop:e-compat} with $E' = E_0$ and $F' = F$, we deduce that
$\Ind_{K}^{F} \cW$ is Schur unobstructed and descends to $E_0$, and furthermore that
\[\cV \cong \CRes_{E_0/\Q}\paren{\Des_{E_0} \paren{\Ind_{K}^{F} \cW}} \
\cong \CRes_{E_0/\Q} \paren{ \Des_{E_0} \paren{ \Ind_{K}^{F} \Des_E \paren{\cR \otimes \cA}}},\]
concluding the proof of~\cref{thm:structure}.

\subsection{An integral version of \texorpdfstring{\cref{cor:structure}}{Corollary 1.4}}
\label{subsec:structure-int}

Our goal in this section will be to show that, for all but finitely many $\ell$, 
the decomposition of~\cref{cor:structure} is not just rational but integral.
As noted in the proof of~\cref{thm:structure}, $E \hra \End^0_K(A)$, and
\begin{equation}
  \label{eq:structure-1}
  \Res_{G_K} \rho_{A,\ell} \otimes \Qlbar \cong \bigoplus_{\iota \in \Sigma_E} (\xi_\iota \otimes \varrho_\iota).
\end{equation}

\begin{corollary}
  \label{cor:structure-int}
  Suppose that $A$ has geometric endomorphisms by an order $\O \subseteq D$. 
  If $\ell$ is a rational prime coprime to $\discrd \O$, then
  for all $\iota \in \Sigma_E$,
  we may take the representations $\xi_\iota$ and $\varrho_\iota$ appearing 
  in~\cref{cor:structure} to be valued in the ring of integers of a finite
  extension of an $\ell$-adic completion of $E$.
\end{corollary}

\cref{cor:structure-int} allows us to obtain the analogue of~\cref{cor:structure}
for residual representations, which will be necessary as we apply our 
automorphy lifting argument in~\cref{sec:fourfolds}.

\begin{proof}
  It suffices to show that the decomposition of~\cref{eq:structure-1} is integral.
  Write $E_\iota$ for the $\ell$-adic completion of $E$ associated to $\iota \in \Sigma_E$, 
  $D_\iota := D \otimes_{E,\iota} E_\iota$, and $\Z_{E_\iota}$ the ring of integers in $E_\iota$.
  Consider the $\ell$-adic Tate module $T_\ell \subset V_\ell$.
  It is an $\O \otimes \Z_\ell$-lattice.
  For $\iota \in \Sigma_E$, we define $\O_\iota := \O \otimes_{\Z_E} \Z_{E_\iota}$.
  After extending scalars, the lattice $T_\ell$ decomposes naturally into 
  a direct sum of lattices $T_\iota \subset V_\iota$, indexed by $\iota \in \Sigma_E$,
  where each $T_\iota$ is an $\O_\iota$-lattice. We write $\rho_\iota$ for the 
  subrepresentation of $\Res_{G_K} \rho_{A,\ell}$ on $T_\iota$.
  
  Because $\ell$ is coprime to the $\discrd \O$,
  $\O_\iota$ is Azumaya for every $\iota$,
  and~\cite[Theorem 3.3]{auslander-goldman} gives us a decomposition 
  \begin{equation}
    \label{eq:int-tensor-1}
    \End_{\Z_{E_\iota}}(T_\iota) \cong \End_{\O_\iota}(T_\iota) \otimes_{\Z_{E_\iota}} \O_\iota \
    \hra \End_{D_\iota}(V_\iota) \otimes_{E_\iota} D_\iota.
  \end{equation}
  This is an integral version (valid because $\O_\iota$ is Azumaya) of a corollary 
  of the usual (rational) double centralizer theorem~\cite[Theorem 1.5]{the-boi}, 
  \begin{equation}
    \label{eq:double-cent}
    \End_{E_\iota}(V_\iota) \cong \End_{D_\iota}(V_\iota) \otimes_{E_\iota} D_\iota.
  \end{equation}
  Again because $\ell \nmid \discrd \O$,
  $\O_\iota$ and $\End_{\O_\iota}(T_\iota)$ are both matrix algebras over $\Z_{E_\iota}$,
  and we may fix an element $v \in T_\iota$ such that $\End_{\O_\iota}(T_\iota) v$ and $\O_\iota v$
  are $\Z_{E_\iota}$-lattices (of $\Z_{E_\iota}$-rank $\f{2g}{re}$ and $r$, respectively)
  whose tensor product is $T_\iota$. Tensoring by $\Ql$, we obtain the same decomposition rationally.
  We think of $\End_{\O_\iota}(T_\iota)$ (resp. $\End_{D_\iota}(V_\iota)$) and $\O_\iota$ (resp. $D_\iota$)
  as acting on $T_\iota$ (resp. $V_\iota$) via this tensor decomposition of lattices (resp. vector spaces).

  By~\cref{cor:structure}, we have the rational tensor decomposition
  $\rho_\iota \otimes \Qlbar \cong \xi_\iota \otimes \varrho_\iota$.
  We first show that this decomposition is compatible with~\cref{eq:double-cent}.
  Because $\Res_{G_L} \rho_\iota$ has image in $\End_{D_\iota}(V_\iota)$ (in~\cref{eq:double-cent}),
  $\Res_{G_L} \xi_\iota$ has a representation, after possibly extending scalars,
  on the space $\End_{D_\iota}(V_\iota)v$. 
  %it follows from
  %the construction of $\xi_\iota$ in~\cref{subsec:structure-proof} that
  %(viewing $\xi_\iota$ as acting on $\End_{D_\iota}(V_\iota) v$ via the image of $\xi_\iota \otimes I$
  %in $\Res_{G_L} \rho_\iota \cong \Res_{G_L} \xi_\iota \otimes \Res_{G_L} \varrho_\iota$)
  %the projectivization of $\Res_{G_L} \xi_\iota$ has image in $\PGL_{D_\iota}(V_\iota)$
  Therefore, $\Res_{G_L} \xi_\iota$ factors through
  \begin{equation}
    \label{eq:int-tensor-3}
    \GL_{D_\iota}(V_\iota \otimes E'_{\iota'}) \
    \hra \End_{D_\iota \otimes E'_{\iota'}}(V_\iota \otimes E'_{\iota'}) \
    \otimes_{E'_{\iota'}} (D_\iota \otimes E'_{\iota'})
  \end{equation}
  for a suitable extension $E'/E$ and $\iota' \in \Sigma_{E'}$ extending $\iota$.
  Because $\Res_{G_L} \xi_\iota$ and $\xi_\iota$ act on the same $\Qlbar$-vector space,
  after possibly replacing $E'$ with a further extension, $\xi_\iota$ 
  also has image in~\cref{eq:int-tensor-3}.
  The image of $(I \otimes \varrho_\iota)$ certainly commutes with
  $E'_{\iota'}[\xi_\iota \otimes I]$, so by the double centralizer theorem 
  $\varrho_\iota$ has image in 
  \[(D_\iota \otimes E'_{\iota'})^\times \hra \End_{D_\iota \otimes E'_{\iota'}}(V_\iota \otimes E'_{\iota'}) \
      \otimes_{E'_{\iota'}} (D_\iota \otimes E'_{\iota'}).\]

  We now want to upgrade this to an integrality statement. 
  We have the following diagram:

  % https://q.uiver.app/#q=WzAsNSxbMSwwLCIoXFxFbmRfe1xcT19cXGlvdGF9KFRfXFxpb3RhKSBcXG90aW1lc197XFxaX3tFX1xcaW90YX19IFxcT19cXGlvdGEpXlxcdGltZXMgXFxjb25nIChNX3tcXGZ7Mmd9e3JlfX0oXFxaX3tFX1xcaW90YX0pIFxcb3RpbWVzIE1fcihcXFpfe0VfXFxpb3RhfSkpXlxcdGltZXMiXSxbMywwLCIoXFxFbmRfe1xcWl97RV9cXGlvdGF9fSBUX3tcXGlvdGF9KV5cXHRpbWVzIFxcY29uZyBcXEdMX3tcXGZ7Mmd9e2V9fShcXFpfe0VfXFxpb3RhfSkgIl0sWzEsMiwiKFxcRW5kX3tEX1xcaW90YX0oVl9cXGlvdGEpIFxcb3RpbWVzX3tFX1xcaW90YX0gRF9cXGlvdGEpXlxcdGltZXMgXFxjb25nIChNX3tcXGZ7Mmd9e3JlfX0oRV9cXGlvdGEpIFxcb3RpbWVzIE1fcihFX1xcaW90YSkpXlxcdGltZXMiXSxbMywyLCJcXEVuZF97RV9cXGlvdGF9KFZfXFxpb3RhKV5cXHRpbWVzIFxcY29uZyBcXEdMX3tcXGZ7Mmd9e2V9fShFX1xcaW90YSkiXSxbMCwwLCIgR19LIl0sWzAsMSwiXFxzaW0iXSxbMCwyLCIiLDIseyJzdHlsZSI6eyJ0YWlsIjp7Im5hbWUiOiJob29rIiwic2lkZSI6InRvcCJ9fX1dLFsxLDMsIiIsMCx7InN0eWxlIjp7InRhaWwiOnsibmFtZSI6Imhvb2siLCJzaWRlIjoidG9wIn19fV0sWzIsMywiXFxzaW0iXSxbNCwwLCJcXHJob197QSxcXGlvdGF9Il1d
  \begin{equation}
  \begin{tikzcd}
    { G_K} & {(\End_{\O_\iota}(T_\iota) \otimes_{\Z_{E_\iota}} \O_\iota)^\times \cong (M_{\f{2g}{re}}(\Z_{E_\iota}) \otimes M_r(\Z_{E_\iota}))^\times} && {(\End_{\Z_{E_\iota}} T_{\iota})^\times \cong \GL_{\f{2g}{e}}(\Z_{E_\iota}) } \\
    \\
    & {(\End_{D_\iota}(V_\iota) \otimes_{E_\iota} D_\iota)^\times \cong (M_{\f{2g}{re}}(E_\iota) \otimes M_r(E_\iota))^\times} && {\End_{E_\iota}(V_\iota)^\times \cong \GL_{\f{2g}{e}}(E_\iota)}
    \arrow["{\rho_{A,\iota}}", from=1-1, to=1-2]
    \arrow["\sim", from=1-2, to=1-4]
    \arrow[hook, from=1-2, to=3-2]
    \arrow[hook, from=1-4, to=3-4]
    \arrow["\sim", from=3-2, to=3-4]
  \end{tikzcd}
  \label{eq:int-tensor-2}
  \end{equation}
  Let the horizontal isomorphisms in~\cref{eq:int-tensor-2} be given
  by the Kronecker product map.
  For any $g \in G_K$, $\xi_\iota(g) \in \GL_{\f{2g}{er}}(E'_{\iota'})$,
  $\varrho_\iota(g) \in \GL_r(E'_{\iota'})$, 
  and their Kronecker product has entries in $\Z_{E'_{\iota'}}$ (in fact, in $\Z_{E_\iota}$).
  Furthermore, $\xi_\iota$ and $\varrho_\iota$ have determinant valued in $\Z_{E'_{\iota'}}^\times$
  by compactness.
  Therefore, we must have
  $\xi_\iota(g) \in \GL_{\f{2g}{er}}(\Z_{E'_{\iota'}})$
  and
  $\varrho_\iota(g) \in \GL_r(\Z_{E'_{\iota'}})$ for all $g \in G_K$.
\end{proof}

The proof of~\cref{cor:structure-int} also makes concrete our intuition
that $\cA$ captures the part 
of the compatible system $\Res_K \cV(A)$ which interacts with $\End^0_{\Qbar}(A) = \End^0_L(A)$ and $\cR$
captures the part which commutes with $\End^0_L(A)$. 

\subsection{Pairings}

Throughout this subsection, we fix a rational prime $\ell$.

\begin{lemma}
  \label{lem:self-dual}
  \hfill
  \begin{enumerate}
    \item If $A$ is not geometrically type IV, the compatible system $\Des_{E} (\cR \otimes \cA)$
      associated to $A_K$ by~\cref{thm:structure} is
      of symplectic type with cyclotomic similitude character.
    \item If $A$ is geometrically type IV, the compatible system $\Des_E (\cR \otimes \cA)$
      associated to $A_K$ by~\cref{thm:structure} is of unitary type with
      cyclotomic similitude character.
  \end{enumerate}
\end{lemma}

\begin{proof}
  Since $V_\ell(A)^\vee \cong V_\ell(A) \otimes \vareps^{-1}$, for any $\iota$ we have
  $(\xi_\iota \otimes \varrho_\iota)^\vee \cong (\xi_{\iota'} \otimes \varrho_{\iota'}) \otimes \vareps^{-1}$
  for some $\iota'$.
  Let $\phi \colon V_\ell(A) \ra V_\ell(A)^\vee \otimes \vareps$ be induced by the polarization on $A$.
  Because the Rosati involution is the adjoint involution for the polarization, 
  for any $d \in \End^0(A) \hra \End_{G_F} V_\ell(A)$
  we have $d^\vee \circ \phi = \phi \circ d^\dagger$.
  If $E \subset D$ acts self-adjointly with respect to the Rosati involution,
  distinct $E$-eigenspaces (the $\{\xi_\iota \otimes \varrho_\iota\}$)
  are orthogonal with respect to the pairing $\psi$ on $V_\ell(A)$ induced by $\phi$.
  If $A$ is not geometrically type IV, then this applies to every $e \in E$.
  The pairing on $V_\ell(A)$ is then the sum of the pairings on the
  $E$-eigenspaces, so each $E$-eigenspace must preserve a symplectic pairing and the first part
  of the result follows.
  If $A$ is geometrically type IV, then we can apply the same reasoning to the 
  eigenspaces of the totally real subfield $E^+$ (the subfield of $E$ fixed by $\dagger$) of $E$.
  Each $E^+$-eigenspace is a direct sum of two complex-conjugate $E$-eigenspaces corresponding
  to embeddings $\iota, \overline{\iota} \in \Hom_{E^+}(E, \Qbar)$.
  Without loss of generality, suppose that $x$ and $y$ are in the $E$-eigenspace corresponding
  to $\iota$. Then, $\iota(e) \psi(x,y) = \psi(ex,y) = \psi(x,e^\dagger y) = \iota(e^\dagger) \psi(x,y)$.
  Taking $e \in E \setminus E^+$, $\iota(e) \neq \iota(e^\dagger)$ and $\psi(x,y) = 0$.
  By nondegeneracy of the Weil pairing, we deduce that the two $E$-eigenspaces are paired
  against one another and that $\xi_\iota \otimes \varrho_\iota$ is
  essentially conjugate self-dual.
  Because the pairing on the entire $E^+$-eigenspace is alternating with cyclotomic similitude character,
  the pairing on each $E$-eigenspace is skew-Hermitian and with cyclotomic similitude character.
\end{proof}

As before, let $M/K$ be the extension
through which the $\{\varrho_\iota\}$ (or equivalently, the compatible system $\cA$) factor(s).
Recall the decomposition of~\cref{eq:structure-1}.

\begin{lemma}
  \label{lem:xi-self-dual}
  \hfill
  \begin{enumerate}
    \item When $A$ is not geometric type IV, the $\{\xi_\iota\}$ and $\{\varrho_\iota\}$ appearing
      in~\cref{eq:structure-1}
      (and hence, the $\{\xi_{\iota_0}\}$ and $\{\varrho_{\iota_0}\}$ appearing in~\cref{cor:structure})
      are self-dual up to similitude.
    \item When $A$ is geometric type IV, the $\{\xi_\iota\}$ and $\{\varrho_\iota\}$ appearing
      in~\cref{eq:structure-1}
      (and hence, the $\{\xi_{\iota_0}\}$ and $\{\varrho_{\iota_0}\}$ appearing in~\cref{cor:structure})
      are conjugate self-dual up to similitude.
  \end{enumerate}

  Furthermore, the Weil pairing on $V_\ell(A)$ is the sum of the products of the pairings
  on the $\{\xi_\iota\}$ and $\{\varrho_\iota\}$.
\end{lemma}

\begin{proof}
  Fix an $\iota_\ell := \jmath_\ell \circ \iota \colon E \hra \Qlbar$.
  If $A$ is not geometric type IV,~\cref{lem:self-dual} implies that
  \begin{equation}
    \label{eq:xi-varrho-dual-2}
    (\xi_\iota \otimes \varrho_\iota)^\vee \cong (\xi_\iota \otimes \varrho_\iota) \otimes \vareps^{-1}.
  \end{equation}
  Therefore $(\Res_{G_M} \xi_\iota)^\vee \cong \Res_{G_M} (\xi_\iota \otimes \vareps^{-1})$ 
  -- $\Res_{G_M} \xi_\iota$ is self-dual up to similitude --
  and by Frobenius reciprocity and strong irreducibility of $\xi_\iota$,
  $\xi_\iota$ itself is self-dual up to similitude.

  Let $\vareps \nu$ be the similitude character of $\xi_\iota$.
  Plugging this into~\cref{eq:xi-varrho-dual-2}, we have
  \begin{equation}
    \label{eq:xi-varrho-dual-3}
    \xi_\iota \otimes \varrho_\iota^\vee \cong \xi_\iota \otimes \varrho_\iota \otimes \nu.
  \end{equation}

  Tensoring both sides of~\cref{eq:xi-varrho-dual-3} with $\xi_\iota^\vee$ and noting that
  $\xi_\iota^\vee \otimes \xi_\iota$ has a unique $1$-dimensional direct summand 
  (again by strong irreducibility of $\xi_\iota$), we deduce that 
  $\varrho_\iota^\vee \cong \varrho_\iota \otimes \nu$.
  Unlike $\xi_\iota$, there may be multiple choices of pairing 
  on $\varrho_\iota$ as it need not be irreducible.

  The product of the unique pairing on $\xi_\iota$ with 
  any pairing on $\varrho_\iota$ gives rise to a product pairing on 
  $\xi_\iota \otimes \varrho_\iota$.
  By~\cref{eq:xi-varrho-dual-3} and Schur's lemma,
  \[\dim \Hom((\xi_\iota \otimes \varrho_\iota)^\vee, \xi_\iota \otimes \varrho_\iota\otimes \vareps^{-1}) \
    = \dim \Hom(\xi_\iota \otimes \varrho_\iota^\vee, \xi_\iota \otimes \varrho_\iota \otimes \nu) \
    = \dim \Hom(\varrho_\iota^\vee, \varrho_\iota \otimes \nu).\]
  Therefore, every pairing on $\xi_\iota \otimes \varrho_\iota$ is a product pairing, as desired.

  Similarly, if $A$ is of geometric type IV, we deduce that $\Res_{G_M} \xi_\iota$
  is conjugate self-dual up to similitude, and again by Frobenius reciprocity
  and strong irreducibility of $\xi_\iota$ conclude that $\xi_\iota$ and $\varrho_\iota$ are
  conjugate self-dual up to similitude, with similitude characters $\vareps \nu$ and $\nu^{-1}$.
  As before, we can deduce that the unitary pairing on $\xi_\iota \otimes \varrho_\iota$ is 
  the product of pairings on $\xi_\iota$ and $\varrho_\iota$.
\end{proof}

Suppose that $A$ is not geometrically type IV. 
We know from~\cref{lem:self-dual} that for each $\iota \in \Sigma_E$,
  \begin{equation}
    \label{eq:xi-varrho-dual-1}
    \wedge^2(\xi_\iota \otimes \varrho_\iota) \cong \
      \Sym^2 \xi_\iota \otimes \wedge^2 \varrho_\iota \oplus \wedge^2 \xi_\iota \otimes \Sym^2 \varrho_\iota
  \end{equation}
must have a $1$-dimensional irreducible constituent.
Because $\xi_\iota$ is strongly irreducible, exactly one of 
$\wedge^2 \xi_\iota$ and $\Sym^2 \xi_\iota$ has a $1$-dimensional constituent.
By~\cref{lem:xi-self-dual}, the pairing on $\xi_\iota \otimes \varrho_\iota$ then comes
from taking the product of this pairing and a complementary pairing on $\varrho_\iota$. 

The pairing we choose on $\varrho_\iota$ is determined by the Rosati involution $\dagger$.
Recall from the proof of~\cref{cor:structure-int} 
the definitions of $E_\iota, D_\iota$, $\rho_\iota$, and $V_\iota$ associated to $\iota \in \Sigma_E$.
As in the proof of~\cref{cor:structure-int}, we can think of $\varrho_\iota$ 
as mapping into $(D_\iota \otimes_{E_\iota} \Qlbar)^\times$,
factoring through the left action of $D_\iota \otimes_{E_\iota} \Qlbar$ on $V_\iota \otimes_{E_\iota} \Qlbar$.
The adjoint under the Weil pairing is an antiautomorphism $\star$ on $\End_{\Ql}(V_\ell)$.
By~\cref{lem:self-dual}, the Weil pairing on $V_\ell$ is the direct sum of pairings on the $V_\iota$,
and the antiautomorphism on $\End_{\Ql}(V_\ell)$ gives rise to an antiautomorphism (which we denote by $\star$)
on $\End_{E_\iota}(V_\iota)$ for all $\iota \in \Sigma_E$.
By~\cite[Theorem 1.5]{the-boi}, $\End_{E_\iota}(V_\iota) \cong \End_{D_\iota}(V_\iota) \otimes_{E_\iota} D_\iota$.
Write $\star$ for the antiautomorphism on $\End_{E_\iota}(V_\iota)$.
The restriction of $\star$ to $D_\iota$ is the Rosati involution.
We know that $\rho_{\iota}(g)^\star \rho_{\iota}(g) = \vareps_\ell(g)$, 
we must have $\varrho_{\iota}(g)^\dagger\varrho_{\iota}(g) = \nu^{-1}(g)$ for some finite order character $\nu$,
where we view $\varrho_\iota$ as valued in $(D_\iota \otimes_{E_\iota} \Qlbar)^\times$.
Under the isomorphism $D_\iota \otimes_{E_\iota} \Qlbar \cong M_r(\Qlbar)$,
the antiautomorphism $\dagger$, respected by $\varrho_\iota$, corresponds to a
$\varrho_\iota$-respecting (up to similitude character $\nu^{-1}$) 
pairing on the underlying $r$-dimensional $\Qlbar$-vector space
complementing the unique pairing respected by $\xi_\iota$ 
(which will have similitude character $\vareps \nu$).

The $\{\xi_\iota\}$ do not need to preserve symplectic pairings when $r > 1$
-- as we will see,
either summand in~\cref{eq:xi-varrho-dual-1} can have the $1$-dimensional subrepresentation,
depending on the geometric Albert type of the abelian variety.
Suppose $A$ is of geometric Albert type II or III, so $D := \End_{\Fbar}^0(A)$ is a quaternion
algebra and $r = 2$.
Let $\hg_\ell$ be the traceless Lie algebra of 
the Zariski closure over $\Q_\ell$ of 
the image of the $\ell$-adic Galois representation.
%By~\cite[5.13]{pink}, there exists a Lie algebra $\hg$ over $\Q$ such that
%(this is from noot galois reps page 5)
%$\hg_\ell \cong \hg \otimes_\Q \Ql$ for a density one subset of the primes.
%(Assuming the Mumford--Tate conjecture, this holds for all primes.)

Let $W_\iota := \Res_M \xi_\iota$. Restricting both sides of~\cref{eq:structure-1}
to $G_M$, we have
\[\Res_{G_M} V_\ell(A) \otimes \Qlbar \cong \bigoplus_{\iota \colon E \hra \Qlbar} W_\iota^{\oplus 2}\]
as $\hg_\ell$-representations.
The following result is well-known.

\begin{lemma}
  \label{lem:def-orth}
  Suppose that $A$ is geometrically type II or III.
  For all $\iota \colon E \hra \Qlbar$,
  the representation of $\hg_\ell$ on $W_\iota$ is self-dual.
  This representation preserves a symplectic pairing if $D$ is indefinite,
  and an orthogonal pairing if $D$ is definite.
\end{lemma}

\begin{proof}
  Because $V_\iota := W_\iota^{\oplus 2} \cong \Res_M (\xi_\iota \otimes \varrho_\iota) \cong (\Res_M \xi_\iota)^{\oplus 2}$,
  self-duality of $W_\iota$ follows from the self-duality (up to similitude)
  of $\xi_\iota$ given by~\cref{lem:xi-self-dual}.
  Henceforth, we write $V := V_\iota$ and $W := W_\iota$.
  %Because $V$ is a polarized Hodge structure of weight one, it
  %is self-dual and preserves an alternating pairing. Since
  %\[W \oplus W \cong V \otimes \C \cong V^\vee \otimes \C \cong W^\vee \oplus W^\vee,\]
  %we have $W \cong W^\vee$.
  Because $W$ is irreducible, the pairing is unique by Schur's lemma.
  Therefore, we can write the matrix of the pairing on $V$ as
  $\Omega' \otimes \Omega_W$
  where $\Omega_W$ is the matrix of the pairing on $W$ and
  $\Omega' = \begin{pmatrix} a & b \\ c & d \end{pmatrix} \in M_2(\Qlbar)$.
  If $(\Omega')^T = \Omega'$, then the pairing on $W$ is alternating, and
  if $(\Omega')^T = -\Omega'$, then the pairing on $W$ is symmetric.
  In the former case, we may change basis so that $\Omega' = \begin{pmatrix} 1 & 0 \\ 0 & 1 \end{pmatrix}$,
  and in the latter, $\Omega' = \begin{pmatrix} 0 & 1 \\ - 1 & 0 \end{pmatrix}$.
  This lets us express the pairing $\angs{\cdot, \cdot}_V$ on $V$ in terms of that
  on $W$.

  Since we are working with a single $\iota$-eigenspace, we pick a corresponding
  embedding of $D$ into $M_2(\Qlbar)$. Because the endomorphisms in $D$ commute with
  the action of $\hg_\ell$, $D$ acts via this $2 \times 2$ matrix on the
  decomposition $V \cong W \oplus W$.
  The Rosati involution respects the pairing, so writing $x, y \in V$ as $(x_1, x_2), (y_1, y_2) \in W \oplus W$, we have
  \[\angs{d(x_1, x_2), (y_1, y_2)}_V = \angs{dx, y}_V = \angs{x, d^\dagger y}_V = \angs{(x_1, x_2), d^\dagger(y_1, y_2)}.\]
  By direct computation, we can work out what the matrix of $d^\dagger \in M_2(\Qlbar)$ should be in terms of that
  of $d$, and we find that $\dagger$ is the standard involution on $M_2(\Qlbar)$ when
  $\Omega_W$ is symmetric, and the transpose when $\Omega_W$ is alternating. % TODO should you include details here?
  The standard involution (which is invariant under base change and change of basis)
  is a positive involution of $D$ if $D$ is definite, and is not a positive involution if $D$ is indefinite.
  Since the Rosati involution is a positive involution, the result follows.
\end{proof}

\begin{remark}
  Suppose that $A$ is a ``Weil type'' type IV abelian fourfold (see e.g.~\cite[Section $2$]{weil-type}),
  and that $\End^0_{\Qbar}(A)$ is an imaginary quadratic field with nontrivial automorphism $\tau$.
  One can check in this case that $\Res_{G_L} \rho_A \otimes \Qlbar \cong \xi \oplus \xi^\tau$
  and that $\xi^\vee \cong \xi^\tau \otimes \vareps^{-1}$ -- in this case, $\xi$ preserves a unitary pairing,
  rather than a symplectic or orthogonal one.
\end{remark}

All told, each $\xi_\iota$ in~\cref{cor:structure} preserves -- up to similitude --
a symplectic pairing when $A$ is geometric type I or II, an orthogonal pairing when $A$ is geometric type III,
and a unitary pairing when $A$ is geometric type IV.

The following corollary addresses a question of~\cite{bcgp}, by showing that their counterexamples
to the original version of the paramodular conjecture of Brumer--Kramer (see e.g.~\cite{paramodular})
cannot be abelian varieties of type III. A similar result appears in~\cite[Theorem 5.6.4]{florit-thesis}.

\begin{corollary}
  Let $A/\Q$ be a geometrically simple abelian fourfold.
  Suppose that $\rho_A \otimes \Qlbar \cong \rho_\ell \oplus \rho_\ell$ for some
  strongly irreducible $\rho_\ell \colon G_\Q \ra \GSp_4(\Qlbar)$.
  Then, $A$ is of type $\mathrm{II(1)}$.
\end{corollary}

\begin{proof}
  Because $A$ is geometrically simple and
  $\End_{G_\Q} V_\ell(A) \otimes \Qlbar \cong M_2(\Qlbar)$,
  $\End^0(A)$ is a quaternion algebra $D/\Q$.
  Suppose that $D$ is definite.
  Let $W_\ell$ be the vector space underlying $\rho_\ell$.
  By the Mumford--Tate conjecture (known for fourfolds with geometric quaternionic multiplication
  by~\cite{moonen-zarhin}),~\cref{lem:def-orth} implies that
  the representation of $\hg_\ell$ on $W_\ell$ preserves an orthogonal pairing.
  Because $\rho_\ell$ preserves a symplectic pairing up to similitude,
  the representation of $\hg_\ell$ on $V_\ell$ also preserves a symplectic pairing.
  Because $\rho_\ell$ is strongly irreducible, the representation of
  $\hg_\ell$ is irreducible, and so by Schur's lemma there is a unique
  nonzero $\hg_\ell$-invariant pairing on $W_\iota$ up to scaling.
  This pairing cannot be both orthogonal and symplectic, so we have a contradiction.
  It follows that $D$ is type $\mathrm{II(1)}$.
\end{proof}

\subsection{Fields of definition of endomorphisms of abelian varieties}

\cref{thm:structure} lets us reinterpret some facts about
the field of definition of endomorphisms of abelian varieties in the language of
Galois representations.

The compatible systems $\cR$ and $\cA$ appearing in~\cref{thm:structure}
are only canonical up to twist. Nonetheless, it makes sense to talk about the projective
kernel of $\cA$, or equivalently, the shared projective kernel of the
$\{\Proj \varrho_{\iota_0}\}_{\iota_0}$ appearing in~\cref{cor:structure}.
The field fixed by this projective kernel is exactly the field $L$ over which
$\End_{G_L} V_\ell(A) \otimes \Qlbar \cong M_r(\Qlbar)^e$, i.e.\ the field
over which the geometric endomorphisms of $A$ are defined.

As in~\cref{thm:structure}, let $K$ be the minimal field of definition
of the endomorphisms in $E$.
By Skolem-Noether, $\Gal(L/K)$ embeds into $D^\times / E^\times$.
Picking an embedding of $E$ into $\C$ gives us an embedding of
$D^\times / E^\times$ into $\PGL_r(\C)$.
When $A$ is type II, $r = 2$, and choosing an embedding of $E$ into $\R$ induces
an embedding of $D^\times / E^\times \hra \PGL_2(\R)$.
The only finite subgroups of $\PGL_2(\R)$ are cyclic or dihedral,
and it follows that any finite subgroup of $D^\times / E^\times$ is necessarily
cyclic or dihedral when $D$ is indefinite,
and hence $\Gal(L/K)$ is cyclic or dihedral for geometrically type II
abelian varieties (this is part of a much stronger result proved
in~\cite[Lemma 2.8]{chinburg-friedman}).
\cref{lem:symp-cn-dn} gives an alternative proof of this fact
-- it reflects the Artin compatible system $\cA$ being of orthogonal type,
which in turn follows from $\cR$ being of symplectic type.

We can make the relationship between $\cA$ and the Galois action on $D$ more concrete.
For any embedding $\jmath_\ell \circ \iota \colon E \hra \Qlbar$, we obtain as above a map
$\prescript{\mathbb{P}}{}{\!\varrho'} \colon \Gal(L/K) \ra \PGL_r(\Qlbar)$ sending $\sigma$ to a 
matrix $\gamma_\sigma$ realizing the Galois conjugation action on $(\jmath_\ell \circ \iota)(D)$ 
(choosing a splitting) as the inner conjugation 
$(\jmath_\ell \circ \iota)(d) \mapsto \gamma_\sigma (\jmath_\ell \circ \iota)(d) \gamma_\sigma^{-1}$.
(That such a $\gamma_\sigma$ exists follows from the Skolem--Noether theorem).
As discussed in the proof of~\cref{cor:gal-conj-res}, Tate's lifting theorem 
(see~\cite[Theorem 2.11]{pat-tate}) implies the existence of genuine lifts 
$\varrho'_\iota \colon G_K \ra \GL_r(\Qlbar)$ of $\prescript{\mathbb{P}}{}{\!\varrho'}$.
By the proof of~\cref{cor:structure-int}, there exists an extension $E'_\iota$ such that
the Galois conjugation action on 
$D_\iota \otimes E'_\iota$ is given by conjugation by $\varrho_\iota \colon G_K \ra (D_\iota \otimes E'_\iota)^\times \ra \GL_r(\Qlbar)$.
Therefore, we have the following, which was also observed in~\cite{fite-guitart}.

\begin{corollary}
  \label{cor:varrho-conj}
  Let $\varrho_\iota$ be as in~\cref{cor:structure}
  and $\varrho'_\iota$ be as above. Then, $\varrho'_\iota$ and $\varrho_\iota$
  are isomorphic up to twist.
\end{corollary}

\begin{example}
  There are abelian varieties where $E \subsetneq \End^0_K(A)$.
  Let $f \in S_2(\Gamma_0(243))$ be the newform
  \href{https://www.lmfdb.org/ModularForm/GL2/Q/holomorphic/243/2/a/d/}{243.2.a.d}.
  It has coefficients in $\Q(\sqrt{6})$, and writing $\beta^2 = 6$, its $q$-expansion is
  \[f := q + \beta q^2 + 4 q^4 - \beta q^5 + 2q^7 + 2\beta q^8 - 6  q^{10} + \beta  q^{11} - q^{13} + 2\beta  q^{14} + \cdots.\]
  Let $A$ be the abelian variety of $\GL_2$-type associated to $f$, so
  $\rho_A \otimes \Qlbar \cong \rho_{f,\ell} \oplus \rho_{\prescript{\tau}{}{\!f},\ell}$.
  This $f$ admits the inner twist $\prescript{\tau}{}{\!f} = f \otimes \leg{-3}{\cdot}$,
  so writing $L := \Q(\sqrt{-3})$,
  $\Res_{G_L} V_\ell(A) \otimes \Qlbar \cong \paren{\Res_{G_L} \rho_f}^{\oplus 2}$.
  In particular, $\End^0_L(A) \otimes \Qbar \cong M_2(\Qbar)$, so $\End^0_{L}(A)$ is either
  $M_2(\Q)$ or a quaternion algebra $D$ with center $\Q$.
  Looking at the Fourier coefficients of $f$, we see that $a_p(f) \in \Q$ whenever $p$ is split in $L$,
  so $\Res_{L} \rho_f$ has traces in $\Q$.
  If it were defined over $\Ql$ for all $\ell$, then
  $\Res_{L} \rho_f$ would be the Galois representation associated to an elliptic curve $E/L$
  that is isogenous to its Galois conjugate (a so-called $\Q$-curve),
  $A$ would be geometrically reducible, and $\End^0_L(A)$ would be $M_2(\Q)$.
  However, it turns out that $\rho_f$ is not defined over $\Ql$ for all $\ell$,
  and $\End^0_L(A)$ is in fact the quaternion algebra $D/\Q$ with discriminant $6$.
  In particular, $\End^0_\Q(A) \cong \Q(\sqrt{6})$, $E := \Q$, and $D$ is the aforementioned
  quaternion algebra.
\end{example}

\subsection{Potential automorphy}

The following is our main tool to prove potential automorphy.

\begin{corollary}
  \label{cor:xi-aut-vl-aut}
  An abelian variety $A/F$
  is potentially automorphic if $L/F$ is solvable
  and the compatible system $\cR$ associated to $A$ by~\cref{thm:structure}
  is MB-potentially automorphic.
\end{corollary}

\begin{proof}
  It suffices to show that $\rho_{A,\ell}$ is (MB-potentially) automorphic for some $\ell$.
  Because $\cR$ is (MB-potentially) automorphic, we may assume that all
  of the $\{\xi_{\iota_0}\}_{\iota_0}$ appearing in~\cref{cor:structure} are
  MB-potentially automorphic.

  Let $M/K$ be the field fixed by the kernel of the Artin compatible system $\cA$ appearing in~\cref{thm:structure}.
  First, $M/K$ is solvable (because $M/L$ is cyclic), 
  so $\Res_{G_{M}} \xi_{\iota_0}$ is potentially automorphic by~\cref{lem:strong-pot-aut-props}.
  Therefore, $\Res_{G_{M}} (\xi_{\iota_0} \otimes \varrho_{\iota_0}) \cong (\Res_{G_{M}} \xi_{\iota_0})^{\oplus r}$
  is potentially automorphic,
  meaning that $\xi_{\iota_0} \otimes \varrho_{\iota_0}$ itself is.
  Second, because $K/F$ is solvable, applying~\cref{lem:strong-pot-aut-props}
  implies that
  $\Ind_{G_K}^{G_F} (\xi_{\iota_0} \otimes \varrho_{\iota_0})$ is
  potentially automorphic.
  By~\cref{lem:strong-pot-aut-props}, the direct sum of these representations is 
  potentially automorphic, so the result follows from~\cref{cor:structure}.
\end{proof}

Combining~\cref{cor:xi-aut-vl-aut}, class field theory,~\cref{thm:pot-aut},
and noting that a $2$-dimensional semisimple Galois representation without big image
is (after restricting to a finite extension) a direct sum of characters,
we deduce the following.

\begin{corollary}
  \label{cor:one-two-pot-aut}
  Let $F$ be a totally real or CM field and $A/F$ be an abelian variety.
  Let the extension $K/F$ and the compatible system $\cR$ be as in~\cref{thm:structure}.
  If $K$ is totally real or CM, $L/F$ is solvable, $\cR$ is $1$- or $2$-dimensional,
  and (if $\dim \cR = 2$) $\cR$ satisfies the hypothesis of~\cref{thm:pot-aut},
  then $A$ is potentially automorphic.
\end{corollary}
We will use~\cref{cor:one-two-pot-aut} to prove potential automorphy of some atypical
abelian fourfolds.

\section{Geometrically type II abelian varieties}
\label{sec:type-ii}

In this section, we discuss some phenomena specific to the case of geometrically type II abelian varieties,
where $D/E$ is an indefinite quaternion algebra and $E$ is a totally real field.

\begin{lemma}
  \label{lem:symp-cn-dn}
  Let $A/F$ be an abelian variety of geometric type II.
  The $\{\varrho_\iota\}$ appearing in~\cref{eq:structure-1} (and in particular
  the $\{\varrho_{\iota_0}\}$ appearing in~\cref{cor:structure}) preserve orthogonal pairings
  up to similitude and have either cyclic or dihedral projective image.
\end{lemma}

\begin{proof}
  Let $E$ be the center of the quaternion algebra $D := \End^0_{\Fbar}(A)$.
  By~\cref{lem:def-orth}, the $\{\xi_\iota\}_\iota$ appearing in~\cref{eq:structure-1}
  all preserve symplectic pairings up to similitude.
  By~\cref{lem:xi-self-dual}, the $\{\varrho_\iota\}_\iota$ must hence preserve orthogonal
  pairings up to similitude. Because the $\{\varrho_\iota\}_\iota$ are $2$-dimensional orthogonal
  representations, they have cyclic or dihedral projective images.
\end{proof}

We recall the notion of a distinguished quadratic subfield of $D$ from~\cite[Subsection 3.4]{voight-laga-torsion}.
By Skolem-Noether, the Rosati involution on $d \in D$ has the form
$d \mapsto \mu \overline{d} \mu^{-1}$ for some 
nontrivial $\mu \in D^\times / E^\times$,
where $d \mapsto \overline{d}$ denotes the standard involution.
Because $D$ is indefinite, the standard involution on $D$ is not a positive involution, as discussed in the
proof of~\cref{lem:def-orth}, so we must have $\overline{\mu} = -\mu$ and $\mu^2 < 0$ at every real place of $E$.
Because the Rosati involution is an involution and the center of $D$ is $E$,
$E' := E(\mu)$ is a well-defined CM extension
of $E$ depending only on $A$ and its polarization.

\begin{lemma}
  \label{lem:indef-cm}
  Suppose that $A/F$ is such that $\End^0_{\Fbar}(A)$ contains a
  Galois- and Rosati-stable indefinite quaternion algebra $D / E$
  for some totally real field $E$. As in~\cref{thm:structure}, let $K/F$ be the minimal field
  over which $E \hra \End^0_K(A)$.
  Then, there exists a quadratic extension $K'/K$ such that $\End^0_{K'}(A)$ contains the distinguished
  CM subfield $E' := E(\mu)$ of $D$.
\end{lemma}

\begin{proof}
  As usual, write $\rho_A$ for the representation on $V_\ell(A)$, and let $L/F$ be the minimal extension
  over which $\End_L^0(A) = \End^0_{\Fbar}(A)$. Recall that $G_L$ is a normal subgroup of $G_F$.
  As discussed in~\cref{cor:structure-int}, an element $d \in D \hra \End_{G_L}(V_\ell(A))$
  is in (the image of) $\End^0_{F'}(A)$ if and only if it commutes with the image of $G_{F'}$,
  i.e.\ if $\rho_A(g') d \rho_A(g')^{-1} = d$ for any $g' \in G_{F'}$.

  The Rosati involution (or rather, its $\Qlbar$-linear extension to $D \otimes \Qlbar$)
  commutes with the $G_F$-action on $D$ -- for any $v,v' \in V_\ell(A)$,
  letting $\psi(\cdot, \cdot)$ denote the Weil pairing on $V_\ell(A)$, we have
  \begin{equation}
    \label{eq:rosati-gal-inv}
    \psi(\rho_A(g)d\rho_A(g)^{-1} v, v') = \vareps(g) \psi(\rho_A(g)^{-1} v, d^\dagger \rho_A(g)^{-1} v') = \psi(v, \rho_A(g) d^\dagger \rho_A(g)^{-1}v').
  \end{equation}
  However, we also know that $d^\dagger = \mu \overline{d} \mu^{-1}$ for some $\mu \in D \hra M_{2g}(\Qlbar)$.
  As such,
  \[(\rho_A(g) d \rho_A(g)^{-1})^\dagger = \mu \overline{\rho_A(g) d \rho_A(g)^{-1}} \mu^{-1} = \mu \rho_A(g) \overline{d} \rho_A(g)^{-1} \mu^{-1},\]
  where in the second equality we use that because $D$ is a quaternion algebra,
  after embedding into $M_2(\Qlbar)^e$, the standard involution is given by sending
  a matrix to its adjugate. 

  This is equal to $\rho_A(g) d^\dagger \rho_A(g)^{-1}$ for all $d \in D$
  if and only if $\rho_A(g)^{-1} \mu \rho_A(g) = \omega(g) \mu$ for some 
  $E$-valued character $\omega$ of $G_K$. 
  Squaring both sides, we see that $\omega$ must have order at most $2$.
  As such, taking $K'$ to be the fixed field of the kernel of $\omega$,
  $\rho_A(g)^{-1} \mu \rho_A(g) = \mu$ for all $g \in G_{K'}$ and hence
  $\mu \in \End_{K'}^0(A)$.
\end{proof}

\cref{lem:indef-cm} is not true without allowing an extension $K'/K$ --
consider for instance $\GL_2$-type abelian surfaces over $\Q$,
which have endomorphisms by a real quadratic field over $\Q$ but acquire
quaternionic multiplication over a quadratic extension.

\begin{lemma}
  \label{lem:im-real}
  Suppose that $\Res_{G_{F'}} V_\ell(A) \otimes \Qlbar \cong \bigoplus_{\iota \in \Sigma_E} \xi'_\iota \otimes (1 \oplus \eta'_\iota)$,
  where $E' := \End_{F'}^0(A)$ and the $\xi'_\iota$ are strongly irreducible and self-dual up to similitude.
  Then, the pairing induced by the Weil pairing on
  $(1 \oplus \eta'_\iota)$ (given by~\cref{lem:xi-self-dual}) is
  \begin{enumerate}
    \item $e_1 \otimes e_1 + e_2 \otimes e_2$ if $E'/E$ is totally real;
    \item $e_1 \otimes e_2 + e_2 \otimes e_1$ if $E'/E$ is CM,
  \end{enumerate}
  where $e_1$ and $e_2$ are basis vectors for the subrepresentations $1$ and $\eta'_\iota$,
  respectively.
\end{lemma}

For example, in the context of~\cref{cor:structure},~\cref{lem:im-real} applies to abelian varieties $A/F$
with fields $F'/F$ such that
$\End_{F'}^0(A) = E' \supseteq E$, in which case $\Res_{G_{F'}} \varrho_\iota \cong 1 \oplus \eta_\iota$
with $\eta_\iota \neq 1$.

\begin{proof}
  The subspaces $\xi'_\iota$ and $\xi'_\iota \otimes \eta'_\iota$ are the eigenspaces of the
  $E'$-action on $V_\ell(A)$ with respect to the two embeddings
  $\tildiota, \tildiota' \in \Sigma_{E'}$ extending $\iota \in \Sigma_E$.
  By~\cref{lem:self-dual}, the Weil pairing restricts to a pairing on
  $\xi'_\iota \otimes (1 \oplus \eta'_\iota)$.
  The Rosati involution $\dagger \colon E' \ra E'$ -- which is trivial if $E'$ is totally real and
  is complex conjugation if $E'$ is CM -- is the adjoint operation for $e \in E'$
  with respect to the Weil pairing. Let $\tildiota_\ell := \jmath_\ell \circ \tildiota$
  and define $\tildiota'_\ell$ analogously.
  Writing $\psi(\cdot, \cdot)$ for the Weil pairing %and $\psi_\xi$ for the symplectic pairing on $\xi$,
  this means that for any $e \in E'$, $x \in \xi'_\iota$, and $y \in \xi'_\iota \otimes \eta'_\iota$,
  \[\tildiota_\ell(e) \psi(x, y) = \psi(ex, y) = \psi(x, e^\dagger y) = \tildiota'_\ell(e^\dagger) \psi(x, y).\]
  In particular, if $E'$ is totally real, $\dagger$ is trivial, and $\psi(x,y) = 0$.
  Similarly, taking $x,y \in \xi'_\iota$,
  \[\tildiota_\ell(e) \psi(x, y) = \psi(ex, y) = \psi(x, e^\dagger y) = \tildiota_\ell(e^\dagger) \psi(x, y).\]
  In particular, if $E'/E$ is CM, $\dagger$ is nontrivial, and $\psi(x,y) = 0$.
  We can do the same computation for $x,y \in \xi'_\iota \otimes \eta'_\iota$ and $x,y \in \xi'_\iota$
  and deduce the result.
\end{proof}

Known automorphy theorems that we might want to apply to the compatible
system $\cR$ over a totally real field typically impose a parity condition on
the representations in $\cR$.
For example, the automorphy lifting theorem of Boxer--Calegari--Gee--Pilloni (\cref{thm:gsp4-mod-lift})
for $4$-dimensional symplectic Galois representations,
which we wish to apply to prove potential automorphy of type I(2) and II(1) abelian fourfolds,
requires $\cR$ to be odd --
in this case, the associated automorphic forms are Siegel modular forms.
However, there are in fact abelian varieties whose associated compatible systems $\cR$
are even (\cref{sec:even}).
As such, we will content ourselves with the following weaker result.

\begin{lemma}
  \label{lem:odd}
  Suppose that $A/F$ is geometrically type II.
  Assume that the field $K$ in~\cref{thm:structure} is totally real,
  and there is no field $K'/K$ with a real embedding for which $\End^0_{K'}(A)$ is a CM
  extension of $E$.
  Then, the $\{\xi_\iota\}$ appearing in~\cref{eq:structure-1}
  (and hence, the compatible system $\cR$ appearing in~\cref{thm:structure})
  are (is) odd.
\end{lemma}

Note that because the $\{\xi_\iota\}_\iota$ are representations of $G_K$,
the question of oddness only makes sense when $K$ is totally real.
The third condition of~\cref{lem:odd} may seem unnatural,
but~\cref{thm:even-gsp4} demonstrates that a condition of this sort is necessary.

\begin{proof}
  Fix an embedding $\iota \colon E \hra \Qlbar$,
  and let $\xi := \xi_\iota$ and $\varrho := \varrho_\iota$.
  As discussed earlier, $\varrho$ preserves an orthogonal pairing (up to similitude).
  The similitude character of $\varrho$ is then a $1$-dimensional summand in $\Sym^2 \varrho$.

  First suppose that $\varrho$ has cyclic projective image, so -- up to possibly replacing $\xi$ by a twist --
  $\varrho \cong 1 \oplus \eta$.
  Then,
  \begin{equation}
    \label{eq:symp-odd-2}
    \Sym^2 \varrho \cong 1 \oplus \eta^2 \oplus \eta.
  \end{equation}
  The first two direct summands in~\cref{eq:symp-odd-2} are automatically even.
  The similitude character can only be $\eta$ when the direct summands of $\varrho$ corresponding
  to $1$ and $\eta$ are paired against each other by the Weil pairing, which by~\cref{lem:im-real}
  can happen only if $\End^0_K(A)$ is a CM extension of $E$.
  Under our assumptions, any possible similitude character in~\cref{eq:symp-odd-2} is thus even.

  Suppose instead that $\varrho$ has dihedral projective image, so $\varrho \cong \Ind_{G_{K'}}^{G_K} \eta$
  for $K'/K$ a quadratic extension, and $\End^0_K(A) = E$. Let $M/K'$ be the field cut out by $\eta$.
  Considering the restriction to $G_{K'}$ and the determinant, one can show that
  \begin{equation}
    \label{eq:symp-odd-3}
    \Sym^2 \Ind_{G_{K'}}^{G_K} \eta \cong \Ind_{G_{K'}}^{G_K} \eta^2 \oplus (\eta \circ \Ver),
  \end{equation}
  where $\Ver \colon G_K^\ab \ra G_{K'}^\ab$ is the transfer map.
  Here, $\eta \circ \Ver$ is the similitude character of a pairing that is given (in an appropriate basis) by
  the matrix $\begin{pmatrix} & 1 \\ 1 & \end{pmatrix}$.
  % We want to understand \Sym^2 \Ind_F'^F \eta since we . Restricting to F',
  % this is \Sym^2 (\eta \oplus \eta_\sigma), for \sigma the nontrivial automorphism
  % of F'/F. This is \eta^2 \oplus \eta_\sigma^2 \oplus \eta \eta_\sigma.
  % The first two are swapped by internal conjugation by \sigma, so over F,
  % \Sym^2 \Ind_F'^F \eta = \Ind_F'^F \eta^2 \oplus \nu for some character \nu.
  % It's worth remembering that \Ind_F'^F \eta^2 need not be irreducible, if \eta^2 = \eta_\sigma^2,
  % which I think is if the projective image of \varrho is D_2.
  % Let V be the transfer map. Then, \det \varrho = (\eta \circ V) \omega_{F'/F}.
  % \det \Sym^2 \varrho = (\eta \circ V)^3 \omega_{F'/F}^3 = (\eta \circ V)^3 \omega_{F'/F}
  % Comparing this to the decomposition, we deduce that \nu = \eta \circ V.
  If $\eta^2 \not \cong \eta_\sigma^2$ and $\Ind_{G_{K'}}^{G_K} \eta^2$ is irreducible,
  the similitude character of the orthogonal pairing on $\varrho$ is necessarily
  $\eta \circ \Ver$ as it is the only $1$-dimensional summand in~\cref{eq:symp-odd-3}.
  We have
  \[(\eta \circ \Ver)(c) = \begin{cases} \eta(c) \eta(\sigma c \sigma^{-1}) & c \in G_{K'} \\ \eta(c^2) & c \not \in G_{K'}.\end{cases}\]
  In the second case, $\eta(c^2) = \eta(1) = 1$.
  In the first case, $K'$ has a real embedding and as $\Res_{G_{K'}} \varrho$ has
  cyclic projective image, $\xi$ is odd by our assumptions and our
  discussion of the cyclic projective image case at the real place.

  If $\eta^2 \cong \eta_\sigma^2$, then the projective image of $\varrho$ is $D_2$,
  and additionally $\eta^2$ extends to a character $\widetilde{\eta^2}$ of $G_K$.
  % after restricting to $G_{K'}$, it's \eta 0 \\ 0 \eta_\sigma, and projectively the
  % order is the order of the ratio
  In this case, $\varrho$ can be induced from three different index $2$ subgroups of $G_K$, corresponding
  to the three index $2$ subgroups of $D_2$.
  Any extension of $K$ over which $\varrho$ becomes reducible must contain
  one of these three extensions, and so by~\cref{lem:indef-cm},
  one of the corresponding extensions $K'/K$
  is such that $\End_{K'}^0(A)$ is a CM extension of $E$.
  We have
  \begin{equation}
    \label{eq:symp-odd-1}
    \Sym^2 \Ind_{G_{K'}}^{G_K} \eta \cong \widetilde{\eta^2} \oplus \paren{\widetilde{\eta^2} \otimes \omega_{K'/K}} \oplus (\eta \circ \Ver).
  \end{equation}
  Because $\End_{K'}^0(A)$ is a CM field, the similitude character of
  the orthogonal pairing must be $\eta \circ \Ver$ by~\cref{lem:im-real}.
  The result then follows from the earlier discussion.
\end{proof}

\section{Twisted moduli spaces of abelian schemes}
\label{sec:twisted-moduli}

Let $D$ be a division ring
with center $E$ of degree $e$ equipped with a positive involution $\dagger$,
and let $\O$ be an order of $D$ stable under $\dagger$. 
Let $V$ be a $2g$-dimensional vector space over $\Q$ and
$\Lambda \subset V$ a lattice defining a weight $1$ $\O$-Hodge structure
with polarization $\psi \colon \Lambda \times \Lambda \ra \Z$ such that
$\psi(dx, y) = \psi(x, d^\dagger y)$ for $d \in \O$ and $x,y \in \Lambda$.
Let $h$ be the Hodge cocharacter associated to $\Lambda$.

% You need to choose an \O here because you need a \Lambda, and you need a \Lambda
% in order to make sure that your points actually parameterize \Z-Hodge structures
% and not just $\Q$-Hodge structures (since a priori the quadruples are abelian varieties
% up to isogeny).

Define $G := \CSp_D(V, \psi)$ and let $X$ be the $G_\R$-conjugacy class 
%\cite[3.1]{zink83} (see also~\cite[Proposition 8.14]{milne-shimura}) implies that there exists a unique conjugacy class of X
of $h \colon \Res_{\C/\R} \GG_m \ra G_\R$, so that 
$(G,X)$ is a PEL Shimura datum.
Let $F_0$ be the reflex field of $(G,X)$.
Fix an extension $F'/F_0$, a finite Galois extension $L'/F'$,
a finite set of rational primes $S$. Choose homomorphisms
\[\rho_D \colon \Gal(L'/F') \ra \mathrm{Aut}_\Q(D) \qquad \t{ and } \qquad \rhobar_\ell \colon \Gal(L'/F') \ra \GSp(\Lambda / \ell \Lambda, \psi) \t{ for all } \ell \in S,\]
such that the action of $\im \rho_D$ preserves $\O$, commutes with $\dagger$, 
and, if $E$ is CM, is valued in $\Aut_E(D) \subset \Aut_\Q(D)$.
Additionally, we require for all primes $p$ dividing $2 \deg(\psi) \disc(\O)$
and all $\sigma \in \Gal(L'/F')$ 
that there exists a $\hat{u}_p(\sigma) \in \GSp(\Lambda \otimes \Zp, \psi)$
such that $\rho_D(\sigma)(d) = \hat{u}_p(\sigma) d \hat{u}_p(\sigma)^{-1}$ as endomorphisms on $\Lambda \otimes \Zp$.
These conditions are automatically satisfied for Galois actions on the endomorphisms
of an abelian variety -- the Galois action commuting with $\dagger$ is~\cref{eq:rosati-gal-inv},
and we may take $\hat{u}_p(\sigma) = \rho_{A,p}(\tilde{\sigma})$. These primes are (more or less) the
``bad primes'' appearing in~\cite[1.4.1.1]{lan-pel}, except we handle the primes dividing $n$ separately.

Let $n$ be the product of the primes in $S$.
We can combine the data of the $\rhobar_\ell$ into a single group homomorphism
$\rhobar_n \colon \Gal(L'/F') \ra \GL(\Lambda / n \Lambda)$.
Intuitively, $\rho_D$ and $\rhobar_n$ will specify a Galois action on the endomorphism algebra and on the mod-$n$ principal level structure.
Let $G'_n$ denote the \'etale group scheme over $F'$ (of order $n^{2g}$) associated to $\rhobar_n$.
Let $U \subset G(\AA_f)$ be the compact open subgroup associated to the principal level-$n$
structure and stabilizing the lattice away from $n$.

The following definitions are largely motivated by~\cite[Definition 1.4.1.2]{lan-pel}.
We define a moduli functor $\cM_{F'} \colon \Sch_{/F'} \ra \Set$.
For any $S \in \Sch_{/F'}$, let $S_{L'} := S \times_{\Spec F'} \Spec L'$.
We associate to $S$ a set of quadruples $(A, \lambda, \iota, \eta)$ up to isomorphism (defined later),
where:
\begin{itemize}
  \item $A$ is an abelian scheme over $S$ of relative dimension $g$;
  \item $\lambda \colon A \ra A^\vee$ is a polarization of $A$;
  \item $\iota \colon \O \ra \End(A \times_S S_{L'})$ defines an $\O$-structure
    of $(A \times_S S_{L'}, \lambda)$
    (in the sense of~\cite[Definition 1.3.3.1]{lan-pel})
    such that the action of $\Gal(L'/F')$ on $\iota(\O) \subseteq \End(A \times_S S_{L'})$
    is given by $\rho_D$;
  \item $\eta$ consists of a group scheme isomorphism
    $\alpha_n \colon (G'_n)_{S} \xra{\sim} A[n]_{S}$
    and a group scheme isomorphism $\nu_n \colon (\Z/n\Z)_{S}(1) \xra{\sim} \mu_{n,S}$
    such that:
    \begin{itemize} 
      \item $(\alpha_n)_{S_{L'}}$ is $\O$-equivariant;
      \item For any $y \in A[n]_{S_{L'}}$ and $d \in \O$, 
        the equality 
        $^\sigma \! (\iota(d) y) = \ ^\sigma \! \iota(d) ^\sigma \! y$ holds in $^\sigma \! A[n]_{S_{L'}}$.
      \item The diagram
        % https://q.uiver.app/#q=WzAsNCxbMCwwLCJHJ19uIFxcdGltZXMgRydfbiJdLFsyLDAsIihcXFovblxcWilfUyAoMSkiXSxbMCwyLCJBW25dIFxcdGltZXMgQVtuXSJdLFsyLDIsIlxcbXVfe24sU30iXSxbMSwzLCJcXG51X24iXSxbMCwyLCJcXGFscGhhX24iLDJdLFswLDEsIlxccHNpKFxcY2RvdCwgXFxjZG90KSJdLFsyLDNdXQ==
        \begin{equation}
          \label{eq:O-eq-symp-iso}
          \begin{tikzcd}
          {(G'_n)_S \times (G'_n)_S} && {(\Z/n\Z)_S (1)} \\
          \\
          {A[n]_S \times A[n]_S} && {\mu_{n,S}}
          \arrow["{\psi(\cdot, \cdot)}", from=1-1, to=1-3]
          \arrow["{\alpha_n \times \alpha_n}"', from=1-1, to=3-1]
          \arrow["{\nu_n}", from=1-3, to=3-3]
          \arrow["{e^\lambda}", from=3-1, to=3-3]
          \end{tikzcd}
        \end{equation}
        commutes, where $e^\lambda$ denotes the $\lambda$-Weil pairing (\cite[Corollary 5.2.4.5]{lan-pel});
      \item $\eta_{S_{L'}}$ is symplectic-liftable (in the sense of~\cite[Definition 1.3.6.2]{lan-pel}).
        The symplectic-liftability condition essentially imposes the condition 
        that the pullback of the map $(\alpha_n)_{S_{L'}} (\Lambda / n\Lambda)_{S_{L'}} \xra{\sim} A[n]_{S_{L'}}$
        to every geometric point $\overline{s}$ of $S_{L'}$
        lifts to an $\O \otimes \widehat{\Z}$-equivariant $\Lambda \otimes \widehat{\Z} \xra{\sim} \varprojlim_{m} A[m]_{\overline{s}}$
        that takes the symplectic pairing on the left-hand side to the $\lambda$-Weil pairing on the right
        (analogous to the fourth entry of the quadruple appearing 
        in~\cite[Theorem 8.17]{milne-shimura}).
    \end{itemize}
  \item $\Lie(A_{S_{L'}})$ satisfies the Kottwitz determinant condition
    described in~\cite[Definition 1.3.4.1]{lan-pel} given by $(\Lambda \otimes_\Z \R, \psi, h)$.
    Intuitively, the Kottwitz determinant condition requires that for each $d \in \O$,
    the characteristic polynomial of the action of $d$ on $\Lie(A_{S_{L'}})$ agrees with the 
  characteristic polynomial of the action of $d$ on $H^{1,0}(V)^\vee$.
\end{itemize}

In the definition of $\eta$,
$(\Z/n\Z)_S(1)$ denotes the Tate twist of the constant group scheme over $S$ associated to the finite group $\Z/n\Z$.
In order for $\psi$ to define a Galois-equivariant map from $G'_n \times G'_n$ to $(\Z/n\Z)_S(1)$,
$\rhobar_n$ must have cyclotomic similitude character with respect to the pairing induced by $\psi$.

Because $\alpha_n$ is $\O$-equivariant, the condition
$^\sigma \! (\iota(d) y) = \ ^\sigma \! \iota(d) ^\sigma \! y$
is equivalent to the following
linear algebraic relation on the $\O$-module $\Lambda/n\Lambda$:
\begin{equation}
  \label{eq:rho-d-n-compat}
  \rhobar_n(\sigma) d = \rho_D(\sigma)(d) \rhobar_n(\sigma),
\end{equation}
where we view $d \in \O$ as an element of $\End(\Lambda / n \Lambda)$ via the $\O$-module
structure of $\Lambda$.
\cref{eq:rho-d-n-compat} must hold in order for $\cM_{F'}$ to be nontrivial
(i.e.\ for there to be any quadruples satisfying the aforementioned conditions).

Given a quadruple $(A, \lambda, \iota, \eta) \in \cM(S)$ satisfying all the above properties except
symplectic-liftability of $\eta$, let us try to understand when symplectic-liftability holds.
Fix a geometric point $\overline{s}$ of $S_{L'}$.
Symplectic-liftability is a local condition and to study it,
we may work at each prime $p$ separately.
Suppose that $p \nmid 2n(\deg \psi)(\disc \O)$.
No matter what, we need there to exist an isomorphism
of symplectic $(\O \otimes \Zp)$-modules
$((\Lambda \otimes \Zp), \psi, \Zp) \ra (T_p A_{\overline{s}}, e^\lambda, \Zp(1)_{\sbar} \cong \Zp)$.
When $D$ is type I, II, or IV, symplectic $(\O \otimes \Zp)$-modules of the same $\O$-multirank (\cite[Definition 1.1.3.5]{lan-pel})
are isomorphic, by~\cite[Remark 1.4.4.4]{lan-pel}.
In particular, $p | \deg \psi$ if and only if $p | \deg \lambda$ for all primes.
If $p \nmid n$, there is no additional lifting condition.
If $p | n$, we also require that our chosen level structure $\eta$ at $p$
lift to such an isomorphism of $(\O \otimes \Zp)$-modules.
We claim that this is automatic so long as $p \nmid 2(\deg \psi)(\disc \O)$.
Let $j$ be such that $p^j || n$.
Because $p \nmid \deg \psi$ and $\deg \psi = \deg \lambda$,
the pairings induced by $\psi$ on $\Lambda \otimes \Z_p$ and $\Lambda / p^j \Lambda$ are perfect,
and the same holds for $e^\lambda$ on $(\varprojlim_m A[p^m])_{\sbar}$ and $A[p^j]_{\sbar}$.
Additionally, $\O \otimes \Zp$ and $\O/p^j\O$ are matrix algebras. 
As noted above, $\Lambda \otimes \Zp$ and $(\varprojlim_i A[p^i])_{\sbar}$
are isomorphic as symplectic $(\O \otimes \Zp)$-modules, and hence
$\Lambda \otimes \Z/p^j\Z$ and $A[p^j]_{\sbar}$ are isomorphic as 
symplectic $\O/p^j \O$-modules.
Choosing an $(\O \otimes \Zp)$-basis (resp. $(\O/p^j \O)$-basis) on $\Lambda \otimes \Zp$ 
(resp. $\Lambda / p^j \Lambda$) and on $(\varprojlim_i A[p^i])_{\sbar}$ (resp. $A[p^j]_{\sbar}$),
an $(\O \otimes \Zp)$-equivariant map that preserves the polarization is given by a matrix
in $\Sp_{\f{2g}{re}}(\Z_E \otimes_\Z \Zp, \psi)$ % $O_{\f{2g}{re}}(\Z_E \otimes_\Z \Zp, \psi)^e$,
or $U_{\f{2g}{re}}(\Z_E \otimes_\Z \Zp, \psi)$.
The relevant characteristic $0$ groups are smooth over $\Zp$, % (we require $n$ to be odd because of failure of smoothness in the orthogonal case),
and hence surject onto the corresponding groups over $\Z/p^j\Z$.
If we assume that $n$ and $2 (\deg \psi)(\disc \O)$ are coprime, the only
case where symplectic-liftability is not automatic is when $p | 2(\deg \psi)(\disc \O)$.
In the proof of~\cref{thm:twisted-moduli}, we will use the maps $\{\hat{u}_p\}_{p | 2(\deg \psi)(\disc \O)}$ 
to deal with symplectic-liftability for these primes.

%\begin{remark}
%  Symplectic-liftability really becomes nontrivial when $n$ and $2 (\deg \psi)(\disc \O)$
%  are not coprime. For example, if $p | n$ and $p | \deg \psi$,
%  then the induced polarization on $\Lambda / p \Lambda$ is degenerate.
%  Therefore, $\alpha_p$ is unconstrained, and it need not lift to a 
%  symplectic map $\hat{\alpha}_p$ on $\Lambda \otimes \Zp$.
%\end{remark}

\begin{remark}
  \label{rem:idk}
  The definition of $\eta$ is a generalization of~\cite[Definition 1.3.6.2]{lan-pel}.
  However, our notation differs slightly from~\cite{lan-pel}.
  There, $(\Z/n\Z(1))_S$ denotes the group $\Z/n\Z$ viewed as a constant group scheme over $S$,
  with trivial Galois action. Here, we omit the inner $(1)$, and $(\Z/n\Z)_S(1)$ denotes the
  Tate twist of the constant group scheme $(\Z/n\Z)_S$, with cyclotomic Galois action.
\end{remark}

An isomorphism $(A, \lambda, \iota, \eta) \ra (A', \lambda', \iota', \eta')$
is given by an isomorphism $f \colon A \xra{\sim} A'$ of abelian schemes such that
\begin{enumerate}
  \item $\lambda = f^\vee \circ \lambda' \circ f$
  \item For any $d \in \O$, the map
    \begin{align*}
      \mapdef{f_*}{\End^0(A \times_S S_{L'})}{\End^0(A' \times_S S_{L'})}{\iota(d)}{f \circ \iota(d) \circ f^{-1}}
    \end{align*}
    is an isomorphism of $\Gal(L'/F')$-modules that sends $\iota(d)$ to $\iota'(d)$.
  \item $f|_{A[n]} \circ \alpha_n = \alpha'_n$ and $\nu_n = \nu'_n$, where
    $\eta' = (\alpha'_n, \nu'_n)$.
\end{enumerate}

\begin{theorem}
  \label{thm:twisted-moduli}
  Fix $(D, \O, \dagger)$, a weight $1$ polarized $\O$-Hodge structure $(V, \Lambda, \psi)$,
  a Galois extension $L'/F'$, and actions $\rho_D$ and $\rhobar_n$
  of $\Gal(L'/F')$ on $D$ and $\Lambda / n \Lambda$, satisfying the 
  definitions and conditions described above.
  Assume that $D$ is not a definite quaternion algebra.
  Let $\cM_{F'}$ be the moduli functor described above.
  Assume that $n \geq 3$ is coprime to $2 \deg(\psi) \disc(\O)$.
  Then, there is a smooth scheme $Y'/F'$ representing $\cM_{F'}$ such that
  $Y'$ is a twist of $\Sh_U(G,X)_{F'}$ -- concretely,
  $Y'_{L'}$ and $\Sh_U(G,X)_{L'}$ are isomorphic.
\end{theorem}

\begin{proof}
  Let $Y := \Sh_U(G,X)_{F'}$. Because $n \geq 3$, $Y/F'$ is a smooth 
  scheme representing the usual PEL moduli problem.
  We prove~\cref{thm:twisted-moduli} in two steps.
  First, we define a variety $Y'/F'$ via Galois descent from $Y_{L'}$,
  and then argue that $Y'$ represents the moduli problem $\cM_{F'}$. 
  Throughout, we follow the conventions of~\cite[4.4]{poonen-rat-points}. We let
  $G := \Gal(L'/F')$ act on the left on $L'$, which defines a right action 
  on $\Spec L'$. The morphism on $\Spec L'$ associated to $\sigma \in G$ is denoted
  $\sigma^*$. Given an $L'$-scheme $S$, we write $^\sigma S$ for the pullback
  of $S$ along $\sigma^*$.

  By~\cite[Proposition 4.4.2]{poonen-rat-points}, giving a Galois descent datum is 
  equivalent to providing isomorphisms
  $\{\tilde{\sigma}_Y\}_{\sigma \in G}$ such that the square
  % https://q.uiver.app/#q=WzAsNCxbMCwwLCJZX3tMJ30iXSxbMiwwLCJZX3tMJ30iXSxbMCwyLCJcXFNwZWMgTCciXSxbMiwyLCJcXFNwZWMgTCciXSxbMiwzLCJcXHNpZ21hXnstMX0iXSxbMSwzXSxbMCwyXSxbMCwxLCJmJ19cXHNpZ21hIl1d
  \[\begin{tikzcd}
	{Y_{L'}} && {Y_{L'}} \\
	\\
	{\Spec L'} && {\Spec L'}
  \arrow["{\tilde{\sigma}_Y}", from=1-1, to=1-3]
	\arrow[from=1-1, to=3-1]
	\arrow[from=1-3, to=3-3]
	\arrow["{\sigma^*}", from=3-1, to=3-3]
  \end{tikzcd}\]
  commutes for all $\sigma \in G$ 
  and such that the ``cocycle condition''
  $\widetilde{(\sigma \tau)}_Y = \tilde{\tau}_Y \circ \tilde{\sigma}_Y$
  holds.

  By the Yoneda lemma,
  we can define $\tilde{\sigma}_Y$ by specifying for every $L'$-scheme $S$
  a bijection of sets \linebreak $\tilde{\sigma}_Y(S) \colon Y_{L'}(^\sigma S) \ra Y_{L'}(S)$
  such that $\widetilde{(\sigma \tau)}_Y(S) = \tilde{\tau}_Y(S) \circ \tilde{\sigma}_Y(^\tau S)$
  and such that 
  given a morphism $T \ra S$ of $L'$-schemes, the following square commutes:
  \begin{equation}
    \label{eq:twisted-moduli-1}
    \begin{tikzcd}
      S & {Y(\prescript{\sigma}{}{\!S})} && {Y(S)} \\
    \\
      T & {Y(\prescript{\sigma}{}{T})} && {Y(T).}
    \arrow["\tilde{\sigma}_Y(S)", from=1-2, to=1-4]
    \arrow[from=1-2, to=3-2]
    \arrow[from=1-4, to=3-4]
    \arrow[from=3-1, to=1-1]
    \arrow["\tilde{\sigma}_Y(T)", from=3-2, to=3-4]
  \end{tikzcd}
  \end{equation}

  The simplest descent datum on $Y_{L'}$ 
  (which, as we will see later, gives us descent to $Y$ itself) is given by
  \begin{align*}
    \mapdef{\tilde{\sigma}_Y(S)}{Y_{L'}(^\sigma \!S)}{Y_{L'}(S)}{(^\sigma \! A, \prescript{\sigma}{}{\! \lambda}, \prescript{\sigma}{}{\! \iota}, \prescript{\sigma}{}{\! \eta})}{(A, \lambda, \iota, \eta),}
  \end{align*}
  where $\prescript{\sigma}{}{\! \lambda}$ is the pullback of $\lambda$, 
  $^\sigma \! \iota$ sends $d \in \O$ to the pullback of $\iota(d)$ in $\End(\prescript{\sigma}{}{\! A})$,
  and given $\eta \colon (\Lambda/n\Lambda)_S \ra A[n]$, 
  $^\sigma \! \eta \colon (\Lambda/n\Lambda)_{\prescript{\sigma}{}{\!S}} \ra {^\sigma \! A}[n]$
  is the pullback of $\eta$.
  Because $F'$ contains the reflex field $F_0$, one can check that the action of 
  $^\sigma \! \iota(\O)$ on $\Lie(^\sigma \! A)$ defines the same characteristic polynomial 
  function as the action of $\iota(\O)$ on $\Lie(A)$ -- as such, the quadruple 
  $(^\sigma \! A, ^\sigma \! \lambda, ^\sigma \! \iota, ^\sigma \! \eta)$
  does indeed define a point in $Y_{L'}(^\sigma \!S)$.
  The maps $\{\tilde{\sigma}_Y(S)\}_{\sigma, S}$ satisfy the cocycle condition
  and make the square in~\cref{eq:twisted-moduli-1} commute, so they define a
  descent datum on $Y_{L'}$.

  For our purposes, we want to work with a more general descent datum that captures
  our prescribed Galois action on $D$ and on $A[n]$.
  Given representations $\rho_D$ and $\rhobar_n$, we can define the maps
  \begin{align*}
    \mapdef{h_{\sigma}(S)}{Y_{L'}(S)}{Y_{L'}(S)}{(A, \lambda, \iota, \eta)}{(A, \lambda, \iota \circ \rho_D(\sigma), \eta \circ \rhobar_n(\sigma) := (\alpha_n \circ \rhobar_n(\sigma), \nu_n \circ \vareps(\sigma))).}
  \end{align*}
  By~\cref{lem:sigma-lie} (proved later), 
  $(A, \lambda, \iota \circ \rho_D(\sigma), \eta \circ \rhobar_n(\sigma))$ 
  satisfies the Kottwitz determinant condition. 
  Because $\eta$ was symplectic-liftable and $\rhobar_n(\sigma)$ only changes $\eta$ at primes dividing $n$,
  \cref{eq:rho-d-n-compat} and the ensuing discussion imply that 
  $\eta \circ \rhobar_n(\sigma)$ is symplectic-liftable at 
  primes coprime to $2 \deg(\psi) \disc(\O)$ (where $\O$-equivariance is now with 
  respect to $\iota \circ \rho_D(\sigma)$). 
  If $p | 2 \deg(\psi) \disc(\O)$, because $p \nmid n$, it suffices to check that
  at every geometric point $\sbar$ of $S$,
  there exists an $(\O \otimes \Zp)$-equivariant symplectic isomorphism from 
  $\Lambda \otimes \Zp$ to $T_p(A)_{\sbar}$,
  where again $(\O \otimes \Zp)$-equivariance is with respect to $\iota \circ \rho_D(\sigma)$.
  This is not automatic -- by symplectic-liftability of $\eta$, there exists a symplectic 
  isomorphism $\hat{\alpha}_{p,\sbar}$ such that $\hat{\alpha}_{p,\sbar} d = \iota(d) \hat{\alpha}_{p,\sbar}$,
  but this does not furnish us with an $\hat{\alpha}'_{p,\sbar}$ such that 
  $\hat{\alpha}'_{p,\sbar} d = \iota(\rho_D(\sigma)(d)) \hat{\alpha}'_{p,\sbar}$. 
  However, because we previously imposed the condition that 
  $\rho_D(\sigma)(d) = \hat{u}_p(\sigma) d \hat{u}_p(\sigma)^{-1}$
  on $\Lambda \otimes \Zp$, at $p | 2 \deg(\psi) \disc(\O)$ 
  we may define $\hat{\alpha}'_{p,\sbar} := \hat{\alpha}_{p,\sbar} \hat{u}_p(\sigma)$
  and define $\nu'_{p,\sbar}$ to be $\nu_{p,\sbar}$ scaled by the similitude of $\hat{u}_p(\sigma)$.

  Therefore, $(A, \lambda, \iota \circ \rho_D(\sigma), \eta \circ \rhobar_n(\sigma))$ 
  does indeed lie in $Y_{L'}(S)$.
  For any given $\sigma \in G$, the maps $\{h_\sigma(S)\}_{S}$ are compatible 
  for any morphism $T \ra S$ of $L'$-schemes, and hence define 
  a morphism $h_\sigma$ of $L'$-schemes.
  This map can be thought of as relabelling the endomorphism and level structure 
  on each abelian scheme parameterized by $Y_{L'}$
  according to $\rho_D(\sigma)$ and $\rhobar_n(\sigma)$.

  Since $\rho_D$ and $\rhobar_n$ are homomorphisms, the $(h_\sigma)_{\sigma}$
  satisfy the condition $h_{\sigma \tau} = h_{\tau} h_{\sigma}$.
  Because $\tilde{\tau}_Y(S) \circ h_\sigma(^\tau \! S) = h_\sigma(S) \circ \tilde{\tau}_Y(S)$ 
  (as precomposition commutes with pullback),
  the maps $\tilde{\sigma}'_Y := h_\sigma \circ \tilde{\sigma}_Y$
  define a new Galois descent datum on $Y_{L'}$.
  We write $Y' / \Spec F'$ for the resulting descended variety over $F'$.

  It remains to verify that $Y'$ solves the moduli problem $\cM_{F'}$. For this, we will show that 
  for any scheme $S/\Spec F'$, 

  \begin{equation}
    \label{eq:moduli-descent}
    Y'(S) = Y'(S_{L'})^G = \cM_{L'}(S_{L'})^G = \cM_{F'}(S)
  \end{equation}
  for appropriately defined Galois actions on $Y'(S_{L'})$ and $\cM_{L'}(S_{L'})$.
  On $Y'(S_{L'}) = \Hom_{L'}(S_{L'}, Y')$, we define the Galois action 
  \[h \mapsto (\tilde{\sigma}'_Y)^{-1} \circ h \circ \tilde{\sigma}_S =: \sigma \cdot h.\]
  On $\cM_{L'}(S_{L'})$, we define the Galois action 
  \begin{equation}
    \label{eq:quad-action}
    \paren{A, \lambda, \iota, \eta} \mapsto \paren{\tilde{\sigma}_S^* A, \
    \tilde{\sigma}_S^* \lambda, \
    \tilde{\sigma}_S^* (\iota \circ \rho_D(\sigma)^{-1}),\
    \tilde{\sigma}_S^* (\eta \circ \rhobar_n(\sigma)^{-1})}
  \end{equation}

  The first equality of~\cref{eq:moduli-descent} is essentially Galois descent for morphisms,
  and follows from full faithfulness of fpqc descent.

  Next, we consider the second equality of~\cref{eq:moduli-descent}.
  Let $(A^\univ, \lambda^\univ, \iota^\univ, \eta^\univ)$ be the universal abelian scheme
  on $Y_{L'}$, and $h \in \Hom_{L'}(S_{L'}, Y_{L'})$ the morphism such that $h^*(A^\univ, \lambda^\univ, \iota^\univ, \eta^\univ) = (A, \lambda, \iota, \eta)$.
  We have
  \begin{align*}
    \sigma \cdot (A, \lambda, \iota, \eta) & = \paren{\tilde{\sigma}_S^* A, \tilde{\sigma}_S^* \lambda, \tilde{\sigma}_S^* (\iota \circ \rho_D(\sigma)^{-1}), \tilde{\sigma}_S^* (\eta \circ \rhobar_n(\sigma)^{-1})} \\
                                           & = \paren{\tilde{\sigma}_S^* h^* A^\univ, \tilde{\sigma}_S^* h^* \lambda^\univ, \tilde{\sigma}_S^* h^* (\iota^\univ \circ \rho_D(\sigma)^{-1}), \tilde{\sigma}_S^* h^* (\eta^\univ \circ \rhobar_n(\sigma)^{-1})} \\
                                           %& = \paren{(\tilde{\sigma}'_Y \circ (\sigma \cdot h))^* A^\univ, (\tilde{\sigma}'_Y \circ (\sigma \cdot h))^* \lambda^\univ, (\tilde{\sigma}'_Y \circ (\sigma \cdot h))^*(\iota^\univ \circ \rho_D(\sigma)^{-1}), (\tilde{\sigma}'_Y \circ (\sigma \cdot h))^* (\eta^\univ \circ \rhobar_n(\sigma)^{-1})} \\
                                           & = (\sigma \cdot h)^* \paren{(\tilde{\sigma}'_Y)^* A^\univ, (\tilde{\sigma}'_Y)^* \lambda^\univ, (\tilde{\sigma}'_Y)^*(\iota^\univ \circ \rho_D(\sigma)^{-1}), (\tilde{\sigma}'_Y)^* (\eta^\univ \circ \rhobar_n(\sigma)^{-1})} \\
                                           & = (\sigma \cdot h)^* \tilde{\sigma}_Y^* \paren{h_\sigma^* A^\univ, h_\sigma^* \lambda^\univ, h_\sigma^* (\iota^\univ \circ \rho_D(\sigma)^{-1}), h_\sigma^* (\eta^\univ \circ \rhobar_n(\sigma)^{-1})}. \\
  \end{align*}

  By construction, $h_\sigma$ sends $(A^\univ, \lambda^\univ, \iota^\univ, \eta^\univ)$ to $(A^\univ, \lambda^\univ, \iota^\univ \circ \rho_D(\sigma), \eta^\univ \circ \rhobar_n(\sigma))$. 
  By the diagram 
  % https://q.uiver.app/#q=WzAsNCxbMCwwLCJoXiooQV5cXHVuaXYsIFxcbGFtYmRhXlxcdW5pdiwgXFxpb3RhXlxcdW5pdiwgXFxldGFeXFx1bml2KSJdLFsyLDAsIihBXlxcdW5pdiwgXFxsYW1iZGFeXFx1bml2LCBcXGlvdGFeXFx1bml2LCBcXGV0YV5cXHVuaXYpIl0sWzAsMiwiWSJdLFsyLDIsIlkiXSxbMCwxXSxbMCwyLCJoXipcXHBpIiwyXSxbMiwzLCJoIiwyXSxbMSwzLCJcXHBpIl1d
  \[\begin{tikzcd}
    {h^*(A^\univ, \lambda^\univ, \iota^\univ, \eta^\univ)} && {(A^\univ, \lambda^\univ, \iota^\univ, \eta^\univ)} \\
    \\
    Y && Y
    \arrow[from=1-1, to=1-3]
    \arrow["{h^*\pi}"', from=1-1, to=3-1]
    \arrow["\pi", from=1-3, to=3-3]
    \arrow["h"', from=3-1, to=3-3]
  \end{tikzcd}\]
  we deduce that 
  $\paren{h_\sigma^* A^\univ, h_\sigma^* \lambda^\univ, h_\sigma^* (\iota^\univ \circ \rho_D(\sigma)^{-1}), h_\sigma^* (\eta^\univ \circ \rhobar_n(\sigma)^{-1})} \cong \paren{A^\univ, \lambda^\univ, \iota^\univ, \eta^\univ}$.
  Because $(A^\univ, \lambda^\univ, \iota^\univ, \eta^\univ)$ is the base change to $Y_{L'}$ of 
  the universal abelian scheme on $Y$,
  $\tilde{\sigma}_Y^* (A^\univ, \lambda^\univ, \iota^\univ, \eta^\univ) \cong (A^\univ, \lambda^\univ, \iota^\univ, \eta^\univ)$. 

  Lastly, we consider the third equality of~\cref{eq:moduli-descent}.
  Suppose that for some quadruple $(A, \lambda, \iota, \eta)$ over $S_{L'}$,
  and all $\sigma \in \Gal(L'/F')$, we have isomorphisms 
  \[\paren{\tilde{\sigma}_S^* A, \tilde{\sigma}_S^* \lambda,\
    \tilde{\sigma}_S^* (\iota \circ \rho_D(\sigma)^{-1}),\
    \tilde{\sigma}_S^* (\eta \circ \rhobar_n(\sigma)^{-1})} \cong (A, \lambda, \iota, \eta).
  \]

  In particular, over $\Spec L$, there are isomorphisms
  $f_\sigma \colon ^\sigma \! A \cong A$ for all $\sigma \in G$.
  A priori, the existence of the $\{f_\sigma\}$ does not 
  immediately make them a descent datum on $A/L'$ 
  because these isomorphisms need not satisfy the cocycle condition 
  $f_{\sigma \tau} = f_\sigma \circ \prescript{\sigma}{}{\! f_\tau}$ --
  we only know that $f_{\sigma \tau} (f_\sigma \circ \prescript{\sigma}{}{\! f_\tau})^{-1}$
  is an automorphism of $(A, \lambda, \iota, \eta)$.
  However, because $n \geq 3$,
  $(A, \lambda, \iota, \eta)$ has no nontrivial automorphisms,
  so the cocycle condition is indeed satisfied and $A/L'$ descends to $\Spec F'$.
  Descending $S_{L'}$ to $S$ using the descent datum $\{\tilde{\sigma}_S\}$, 
  Galois descent for morphisms implies that $A/S_{L'}$ descends to $S$.
  Further applications of Galois descent for morphisms then show that $\lambda$
  descends, and that $\iota$ and $\eta$ descend to maps satisfying the conditions
  of $\cM_{F'}$ (where the action of Galois is given by $\rho_D$ and $\rhobar_n$).
  Therefore, the third equality is proved.
\end{proof}

We now state and prove~\cref{lem:sigma-lie}, used in the proof of~\cref{thm:twisted-moduli}.
\begin{lemma}
  \label{lem:sigma-lie}
  Let $D$ be a division ring with center $E/\Q$ that is either totally real or CM.
  Let $V$ be a weight-$1$ Hodge structure over $\Q$ of dimension $2g$ with endomorphisms by $D$,
  and let $f \colon D \ra \C[x]$ be the map sending $d \in D$ to the characteristic 
  polynomial of the action of $d$ on $V^{1,0}$. 
  If $\phi \in \Aut_\Q(D)$ is such that $\phi \in \Aut_E(D)$, or if $E$ is totally real,
  then $f = f \circ \phi$.
\end{lemma}

\begin{proof}
  By the Skolem--Noether theorem, we can express $\phi$ as $\tau \circ \phi'$,
  where $\tau \in \Aut_\Q(E)$ and $\phi'$ is an inner automorphism of $D$ fixing $E$.
  Inner automorphisms do not affect the characteristic polynomials, so we are already done
  if $\phi \in \Aut_E(D)$.
  Otherwise, assume that $E$ is totally real. 
  We want to compare the characteristic polynomials of $d$ and $\tau(d)$ as they act on $V^{1,0}$.
  %The condition that $\phi|_E$ is trivial in $\Gal(E/E^+)$ is exactly the condition that 
  %$\tau \in \Aut_\Q(E)$ factor through the quotient $\Aut_\Q(E^+)$. 

  Because $D \hra \End_{\Q\mbox{-}\mathrm{HS}}(V)$, $D$ acts on $V^{1,0}$.
  The action of $D$, and in particular the action of $E$, on $V$ is defined over $\Q$.
  Because $E$ is commutative, its action on a vector space over $\C$ is by a direct sum of eigencharacters.
  Because $V \otimes \C \cong V^{1,0} \oplus \overline{V^{1,0}}$, 
  the eigencharacters appearing in the action of $E$ on $V^{1,0}$ are 
  the complex conjugates of those on $\overline{V^{1,0}}$.
  If $E$ is totally real, it follows that the characteristic polynomial of the action 
  of $e \in E$ on $V$ is the square of the characteristic polynomial of the 
  action of $e$ on $V^{1,0}$, and as both are monic and the former is defined over $\Q$,
  the latter is as well.
  As long as $\tau$ does not act by complex conjugation on $E$, 
  replacing $e$ with $\tau(e)$ therefore does not affect the characteristic polynomial
  of the action of $E$ on $V^{1,0}$ -- it merely permutes the eigenspaces.
  If $W$ is a complex vector space on which $E$ acts by a
  fixed embedding $\jmath \circ \iota \colon E \hra \C$,
  then the characteristic polynomial of the action of $d \in D$ on $W$ is 
  $\jmath \circ \iota$ applied to a power of the reduced characteristic polynomial
  (a polynomial with coefficients in $E$) of $d$. 
  Again, we see that replacing $d$ by $\tau(d)$ merely permutes the eigenspaces,
  and hence does not change the characteristic polynomial of the action.
\end{proof}

\begin{remark}
  The assumption that $D$ is not definite is used in order to ensure that at
  all primes $p$ not dividing $2n\deg(\psi)\disc(\O)$, there is a unique isomorphism class
  of (perfect) symplectic $(\O \otimes \Zp)$-modules of a given $\Qp$-dimension. 
  In the proof of~\cref{thm:twisted-moduli}, this is used to ensure that twisting
  the endomorphism action everywhere does not break the existence of an isomorphism
  $\hat{\alpha}_p \colon \Lambda \otimes \Zp \xra \varprojlim_i A[p^i]$. 
  At primes $p | (\deg \psi)(\deg \O)$, there may be multiple isomorphism classes
  of symplectic $(\O \otimes \Zp)$-modules of a given $\Qp$-dimension
  -- therefore, we give ourselves maps $\hat{u}_p(\sigma)$ for every 
  prime $p | 2(\deg \psi)(\disc \O)$ and every $\sigma \in \Gal(L/K)$, so that we may translate 
  the $(\O \otimes \Zp)$-module isomorphism
  $\hat{\alpha}_p$ of the original quadruple $(A, \lambda, \iota, \eta)$ into an 
  $(\O \otimes \Zp)$-module isomorphism associated to
  $(A, \lambda, \iota \circ \rho_D(\sigma), \eta \circ \rhobar_n(\sigma))$.
  If $D$ is definite, even when $p \nmid (\deg \psi)(\deg \O)$,
  there are multiple isomorphism classes
  of perfect symplectic $(\O \otimes \Zp)$-modules of a given (nonzero) $\Qp$-dimension.
  However, we can still recover~\cref{thm:twisted-moduli} if we 
  have isomorphisms $\hat{u}_p$ for every $p$, and not just for $p | 2(\deg \psi)(\deg \O)$. 
  The smoothness argument still goes through at $p | n$ for orthogonal groups.
\end{remark}

\begin{remark}
  The proof of~\cref{lem:sigma-lie} also shows that when $E$ is totally real, 
  the characteristic polynomials of the $D$-action on $V^{1,0}$ are in fact
  defined over $\Q$. It follows that if $D$ is Albert type I, II, or III, then the reflex
  field -- which we define (following~\cite[Definition 1.2.5.4]{lan-pel}) 
  as the subfield of $\C$ over which these characteristic polynomials
  are defined -- of the associated PEL Shimura variety is $\Q$. 
  This is not necessarily the same as the reflex field as 
  defined in~\cite[Chapter 12]{milne-shimura}, which is the field of definition
  of a canonical model for the PEL Shimura variety.
  This distinction arises in the type III case -- the endomorphism algebra is
  determined by the connected component of the identity of the relevant orthogonal group,
  but the actual field over which the variety is defined can depend on the entire group.
\end{remark}

We will ultimately want to apply the Moret--Bailly theorem to a connected component of
a twisted PEL Shimura variety produced by~\cref{thm:twisted-moduli}.
In order to apply~\cref{thm:gsp4-mod-lift}, we need totally real points on the connected components,
so we certainly require the connected components to be defined over a totally real field.
However, in the case of (untwisted) PEL Shimura varieties, the field of definition of
the connected components need not be totally real even if the field of definition of the disconnected variety is.

\begin{example}
The connected components of the modular curve $Y(n)$ can only be defined
over $\Q(\zeta_n)$.
To understand this, consider the square~\cref{eq:O-eq-symp-iso} with 
$G'_n := (\Lambda / n \Lambda)_S$ and $(\Z/n\Z)_S$ instead of $(\Z/n\Z)_S(1)$
-- this is the usual definition of an $\O$-equivariant symplectic isomorphism
from~\cite[Definition 1.3.6.1]{lan-pel}.
Then, applying Galois conjugation by $\sigma \in \Gal(\Q(\zeta_n)/\Q)$ changes
$\nu_n$. Because $\nu_n$ takes one of $(\Z/n\Z)^\times$ discrete values,
conjugation by $\sigma$ moves points between components. 
This reflects the fact that $\nu_n$ is a map from a group scheme with trivial
Galois action to one with cyclotomic Galois action.
By replacing $(\Z/n\Z)_S$ by $(\Z/n\Z)_S(1)$, we remove this issue, and 
conjugation by $\sigma$ no longer changes $\nu_n$. Therefore, we are able
to descend each individual component of the twisted modular curve 
-- with $\rhobar_n$ of cyclotomic 
determinant -- to the reflex field $\Q$. 
\end{example}

As in the example, we might hope that the connected components are defined over $\Q(\zeta_n)$,
and that our choice of cyclotomic determinant in $\rhobar_n$ is sufficient to force
the geometrically connected components of $Y'$ to be defined over $\Q$ 
(or at least a totally real field).
Unfortunately, this need not be the case.

When $D$ is a totally real field or an indefinite quaternion algebra over a totally real field,
the group $G$ defining the PEL Shimura variety is a form of the rational similitudes
of a symplectic group.
In particular, $G^\der$ is simply connected, and $T := G/G^\der \cong \GG_{m,\Q}$. 

For these $D$, the reflex field of $\Sh_U(G,X)$ (defined as in~\cite[1.2.5]{lan-pel}),
which is also the field of definition of the (not necessarily geometrically connected)
variety $\Sh_U(G,X)$ is $\Q$~\cite[3.1]{zink83} (see also~\cite[Proposition 8.14]{milne-shimura}).
When the level structure $U$ is neat,
the geometrically connected components of 
$\Sh_U(G,X)$ are in bijection
with 
\[\cC := T(\Q) \backslash \paren{(T(\R) / \nu'(Z_G(\R)) \times (T(\AA_{\Q,\t{fin}}) / \nu'(U)}) = \Q^\times \backslash \paren{ \{ \pm 1 \} \times (\AA_{\Q,\t{fin}}^\times / \nu'(U)) } \dra \Cl^+_{\nu'(U)},\]
where $\Cl^+_{\nu'(U)}$ denotes the narrow ray class group associated to $\nu'(U)$.
As discussed at the end of~\cite[Chapter 13]{milne-shimura}, the Galois action on the 
connected components sends $[y,a]_U \in \cC$ to 
$[\art^{-1}(\sigma)_\infty y, \art^{-1}(\sigma)_\fin a]$,
where $\art \colon \Q^\times \backslash \AA_\Q^\times \ra \Gal(\Q^\ab/\Q)$ is the 
Artin reciprocity map of class field theory. 
In particular, the Galois action factors through the ray class field associated to $\Cl^+_{\nu'(U)}$.
In the example of modular curves with principal level structure, 
$\nu'(U) = \prod_{p^e || N} (1 + p^e \Zp) \prod_{p \nmid N} \Zp^\times$, and
the relevant ray class field is cyclotomic. 
In general, the factor of $\nu'(U) \subseteq \prod_p \Zp^\times$ at $p$ can fail to be $\Zp^\times$
in two ways. First, for $p$ such that $p^e || n$, the image of $\nu'$ will be $1 + p^e\Zp$ because of the 
principal level structure. Second, if the stabilizer $U_p$ of $\Lambda_p$ is smaller than expected
and $\nu'(U_p) \subsetneq \Zp^\times$.
The latter can indeed happen! If $\Lambda_p = \O_p$ and $\O_p \subsetneq M_2(\Zp)$,
and the lattice stabilizer at $p$ will be $\O_p^\times$ -- there exist $\O_p$ for which
$\nu'(\O_p^\times) \subsetneq \Zp^\times$.

Intuitively, our choice of $\rhobar_n$ twists away the Galois action on connected components
coming from the principal level structure at $n$, as in the example of modular curves.
However, it cannot address the remaining Galois action.
In particular, the action of the complex conjugation $c \in \Gal(\Q^\ab/\Q)$
is given by $[y,a]_U \mapsto [-y, a]_U \sim [y, -a]_U$.
Considering $U$ for which $-1 \notin \nu'(U_p)$,
the geometrically connected components of our twisted variety need not even be defined over
a totally real field in general.

In practice, we construct our varieties by starting with a polarized abelian variety 
$A/F'$, where $F'$ is totally real, and we will be able to use $A$ to show that
some geometrically connected component of $Y'$ is defined over a totally real field.

While we constructed our twisted moduli varieties by starting with PEL Shimura varieties
over $L'$ and descending them to $F'$, our descent datum is perfectly well-defined integrally.
Let $w$ and $u$ be places of $L'$ and $F'$ respectively such that $w | u | \ell$ and 
$\ell \nmid 2n\deg(\psi)\disc(\O)$.
The integral version of our moduli problem -- working with $\O_{L'_w}$ schemes 
instead of $L'$-schemes -- is representable (\cite[Corollary 1.4.1.12]{lan-pel}),
and 
the $\{\tilde{\sigma}_Y\}_{\sigma \in \Gal(L'_w/F'_u)}$ can be defined 
-- in essentially the same way, working with $\O_{L'_w}$-schemes instead
of $L'$-schemes -- as descent morphisms
lying over $\Spec \O_{L'_w} \xra{\sigma^*} \Spec \O_{L'_w}$. 
The map 
$\Spec \O_{L'_w} \ra \Spec \O_{F'_u}$ is \'etale and surjective,
and hence fpqc, whenever $L'_w/F'_u$ is 
unramified~\cite[Proposition 3.8.2]{poonen-rat-points}.
Choosing such a $w$,
the descent from $\O_{L'_w}$ to $\O_{F'_u}$ of an affine open subscheme $\cU$ of $\cY/\O_{L'_w}$
stable under the datum
is effective by~\cite[Theorem 4.3.5]{poonen-rat-points},
and we write $\cU'/\O_{F'_u}$ for the resulting (Zariski) open scheme.
By Galois descent for morphisms, the base change of $\cU'$ to $F'_u$ 
is a (Zariski) open subscheme $U'$ of $Y'_{F'_u}$.
Suppose that $F''/F'$ is an extension in which $u$ is totally split,
and that $Y''/F''$ is a geometrically connected
component of $Y'_{F''}$. 
Then, choosing $\cU$ appropriately, we can produce, abusing notation and writing
$u$ as a place of $F''$ extending $u$ on $F'$,
a scheme $\cU''/\O_{F''_{u''}}$ 
whose base change to $F''_{u''}$ is a Zariski open subscheme of $Y''_{F''_u}$.
The following lemma is essentially~\cite[Proposition 1.13]{maulik-poonen}.

\begin{lemma}
  \label{lem:open-gen}
  Let $Y''/F''$ be a geometrically connected component of a variety $Y'/F'$ produced 
  by~\cref{thm:twisted-moduli}
  avoiding the exceptional cases of~\cite[Theorem 5]{shimura-analytic}.
  Let $\ell \nmid 2n\deg(\psi)(\disc \O)$ be a rational prime above which $L'/F'$ is unramified, 
  and let $u | \ell$ be a prime of $F''$ split completely in $F''/F'$.
  Let $L'' := LF''$. 
  %such that $Y''/F'$ has a smooth integral model $\cY''/\O_{F'_u}$. 
  Then, there is a finite extension $K''_u/F''_u$ and a nonempty open subset (in the analytic topology)
  $\Omega' \subseteq Y''(K''_u)$ such that abelian varieties parameterized by points in $\Omega'$
  have geometric endomorphism algebra exactly $D$.
  Furthermore, we may take $K''_u/F''_u$ to be Galois and $\Omega'$ to be $\Gal(K''_u/F''_u)$-stable.
\end{lemma}

\cite[Theorem 5]{shimura-analytic} gives five special cases where the generic endomorphism
algebra of a PEL Shimura variety built using an order $\O$ in a division algebra $D$ need 
not be $D$. 

\begin{proof}
  Because $L'_u/F'_u$ is unramified,  
  it follows from above that there is a Zariski open scheme $\cU''/\O_{F'_u}$ 
  whose base change to $F'_u$ is a 
  Zariski open subscheme $U''/F'_u$ of $Y''_{F'_u}$.
  By our assumption, the geometric endomorphism algebra of a generic abelian variety
  parameterized by $\cU''$ is $D$.
  The family $\cA \ra \cU''$ of abelian schemes parameterized by $U''$ is a smooth proper morphism.
  By~\cite[Proposition 1.13]{maulik-poonen} applied to $\cA \ra \cU''$, the subset 
  $V'' \subset \cU''(\O_{\C_\ell})$ corresponding to abelian varieties with extra endomorphisms
  is nowhere dense. Let $\Omega$ be the complement (in $\cU''(\O_{\C_\ell})$) of the closure of $V''$.
  Because $\cU''$ is algebraic and defined over $\cO_{\Qlbar}$, $\cU''(\overline{\Zl})$ is dense in 
  $\cU''(\O_{\C_\ell})$, and therefore $\Omega \cap \cU''(\overline{\Zl})$ is nonempty. 
  It follows that there exists a finite extension $L'_u/F'_u$ such that 
  $\Omega' := \Omega \cap \cY''(L'_u)$ is nonempty and open (because $\cY''(\O_{L'_u})$ is an open
  subset of $\cY''(L'_u)$).
  Replacing $L'_u$ with its Galois closure over $F'_u$, we may assume that $L'_u/F'_u$ is Galois.
  As in the proof of~\cref{thm:twisted-moduli}, the action of $\sigma \in \Gal(L'_u/F'_u)$
  on $(A, \lambda, \iota, \eta) \in Y''(L'_u)$ 
  sends it to a quadruple involving $^\sigma \! A$.
  Because $^\sigma \! A$ has the same geometric endomorphism algebra as $A$,
  and the descent datum morphisms are continuous, the closure of $V''$ (and hence its complement $\Omega$)
  is stable under the $\Gal(L'_u/F'_u)$-action.
\end{proof}

It is worth noting that~\cref{lem:open-gen} does not hold if we replace $u$ with an archimedean
place. Already on the modular curve $Y(1)$, the CM points (which correspond to the images of quadratic irrationalities
of the upper half-plane under the $j$-invariant map) are dense in the complex analytic topology.
However, because the $j$-invariant of a CM point is an algebraic integer, the CM points of the modular
curve are definitely not $p$-adically dense.

We will use these twisted moduli schemes as an input to the Moret--Bailly theorem
in~\cref{sec:fourfolds} and~\cref{sec:even}.
As discussed in~\cref{subsec:intro-twisted-moduli},
we expect them to be of independent interest.

\section{Applications to abelian fourfolds}
\label{sec:fourfolds}

In this section, we apply~\cref{thm:structure} and~\cref{thm:twisted-moduli}
to prove~\cref{thm:atyp-fourfold}.
We first address the most interesting cases: geometric types I(2) and II(1).
For ease of exposition, we first give the proof in the case of
geometrically type II(1) fourfolds, and afterwards describe the
modifications needed to treat geometrically type I(2) fourfolds.

Before we begin, let us quickly prove the last part of~\cref{thm:atyp-fourfold} 
(automorphy of $A$ from automorphy of $\cR$).
For any $A/F$ appearing in~\cref{thm:atyp-fourfold}, $K/F$ is solvable and
the Artin compatible system $\cA$ coming from~\cref{thm:structure} is $1$- or $2$-dimensional
with cyclic or dihedral projective image (\cref{lem:symp-cn-dn}).
Suppose that $\cR$ is automorphic.
If $\cA$ has cyclic projective image, $\cR \otimes \cA$ is a 
direct sum of finite-order twists of $\cR$ and is hence automorphic.
If $\cA$ is dihedral then $\cR \otimes \cA$ is (as in the proof of~\cref{thm:ab-surf-struc}) the
solvable induction of a finite-order twist of a solvable restriction of $\cR$,
and is hence again automorphic.
Because $K/F$ is solvable, it follows from~\cref{thm:structure} that $\cV(A)$ itself
is automorphic. 

\subsection{Potential automorphy of geometrically type II(1) abelian fourfolds}
\label{subsec:II-1-mod}

Let $A/F$ be a type II(1) abelian fourfold with $D := \End_{\Fbar}^0(A)$,
and let $\cV(A) = (F; \Q, S, \{Q_{\cV,v}(X)\}_v, \{\rho_{A,\ell}\}_\ell)$ be
the compatible system of $8$-dimensional representations associated to $A$.
By~\cref{thm:structure}, $E_0 = E = \Q$ and $\cV(A) \cong \Des_\Q (\cR_A \otimes \cA_A)$,
where $\cR_A = (F ; E', S, \{Q_{\cR,v}(X)\}_v, \{r_\lambda\}_\lambda)$ is a compatible system
of $4$-dimensional symplectic representations and
$\cA_A = (F ; E', S, \{Q_{\cA, v}(X)\}_v, \{a_\lambda\}_\lambda)$ is a compatible system of $2$-dimensional
Artin representations, both
(after possibly enlarging coefficients) Schur unobstructed and with coefficients 
in some $E'/\Q$.
Let $S_0$ be the set of rational primes divisible by primes in $S$.
For each rational prime $\ell$, we pick a prime $\lambda | \ell$ in $E'$ and define
$\xi_\ell:= r_\lambda$ and $\varrho_\ell := a_\lambda$, so that
$\rho_{A,\ell} \otimes \Qlbar \cong \xi_\ell \otimes \varrho_\ell$ for all $\ell \notin S_0$
-- because $\cR_A \otimes \cA_A$ descends to $\Q$, the specific choices do not matter.

Applying~\cref{cor:structure-int} and writing $k$ for the residue field of $E'_\lambda$,
we can then obtain representations $\overline{\xi_\ell}$ and $\overline{\varrho_\ell}$, well
defined at least up to semisimplification. 
As before, we write $M/F$ for the extension through which $\cA_A$ factors.
In this subsection, we prove the following theorem.

\abfourone
By~\cref{thm:structure} and~\cref{cor:xi-aut-vl-aut}, it suffices to prove
that $\cR$ is potentially automorphic.

\begin{definition}[Following {\cite[Definition 9.2.3]{bcgp}}]
  \label{def:good}
    We say that a rational prime $p$ is good for $A/F$ if:
  \begin{itemize}
    \item $p \geq 3$;
    \item $p$ splits completely in the Galois closure of $ME'/\Q$;
    \item $p \nmid [M:F]$; 
    \item $p$ is coprime to the reduced discriminant of $\O := \End_{\Qbar} A$;
    \item $p$ does not divide the conductor of $A$;
    \item $A$ admits a polarization of degree coprime to $p$;
    \item The image of $\overline{\xi_p} \colon G_F \ra \GSp_4(\Fp)$ contains $\Sp_4(\Fp)$;
    \item For all primes $v | p$ of $F$
      $(\xi_p)\big|_{G_{F_v}}$ is $p$-distinguished weight $2$ ordinary,
            as defined in~\cite[Definition 7.3.1]{bcgp}.
  \end{itemize}
\end{definition}

Note that for a good prime $p$ the residual representation $\overline{\xi_p}$ is 
valued in $\GL_4(\Fp)$ by~\cref{cor:structure-int} because $p$ is totally split in $E'/\Q$.
Because $A$ has a polarization of degree coprime to $p$,
there is a nondegenerate pairing on $A[p]$ and hence on $\overline{\xi_p}$,
so $\overline{\xi_p}$ is valued in $\GSp_4(\Fp)$.
Similarly, $\overline{\varrho_p}$ is valued in $\GL_2(\Fp)$.

\begin{lemma}
  \label{lem:enough-good}
  Let $A$ be a geometrically type II(1) abelian fourfold.
  The set of good rational primes for $A/F$ has relative density $1$ in the
  set of rational primes which split completely in $M' := (ME')^\gal/\Q$,
  and in particular, has positive relative density in the set of all rational primes.
\end{lemma}

\begin{proof}
  It suffices to show that a density $1$ subset of the primes (ordered by norm) of $M'$ are good.
  We can restrict to the density one subset of primes of $M'$ above
  rational primes which split completely in $M'/\Q$.
  By~\cref{thm:structure}, $\Res_{M'} \cV \cong \Des_\Q ((\Res_{M'} \cR)^{\oplus 2})$.
  Let $A' := A_{M'}$ and $\cV' := \Res_{M'} \cV$.
  For any finite place $v$ of $M'$ not in the exceptional sets of $\cR$ or $\cA$,
  $Q_{\cV',v}(X) = Q_{\Res_{M'} \cR,v}^2$.
  In particular, because $Q_{\cV',v}(X) \in \Z[X]$ and both
  $Q_{\cV',v}(X)$ and $Q_{\Res_{M'} \cR,v}(X)$ are monic,
  $Q_{\Res_{M'} \cR,v}(X) \in \Z[X]$,
  and we may define $\cR' := \Des_\Q (\Res_{M'} \cR)$.
  Let $\{r'_\ell\}_\ell$ be the $\ell$-adic representations associated 
  to $\cR'$.

  The remainder of the proof is largely the same as the proof of~\cite[Lemma 9.2.5]{bcgp}.
  However, this is the step which we must modify in the case of geometrically
  type I(2) fourfolds later, so we spell out some of the details.
  Because $\rho_{A'}^\vee \cong \rho_{A'} \otimes \vareps^{-1}$, the roots of $Q_{\cR',v}(X)$
  have the form $\{\alpha_v, \beta_v, p\alpha_v^{-1}, p\beta_v^{-1}\}$,
  and we can write
  $Q_{\cR',v}(X) := x^4 - a_1(\Frob_v) x^3 + a_{2}(\Frob_v) x^2 - p a_{1}(\Frob_v) x + p^2$.
  The representation $(r'_p)|_{G_{M'_v}}$ is (weight $2$) ordinary (at $v$) if and only if
  $v_p(a_2) = 0$ (equivalent to $v_p(\alpha_v) = v_p(\beta_v) = 0$).
  An ordinary representation $(r'_p)|_{G_{M'_v}}$ is $p$-distinguished 
  if and only if $v_p(a_1(\Frob_v)^2 - 4a_2(\Frob_v)) = 0$
  (equivalent to $v_p(\alpha_v - \beta_v) = 0$).

  These criteria let us translate $p$-distinguished weight $2$ ordinarity
  -- a condition on the eigenvalues of crystalline Frobenius on $D_\cris(r'_p)$ -- 
  into a condition on $Q_{\cR',v}(X)$, independent of the representation $r'_p$.
  By the Weil bounds, for any embedding $\jmath \colon \Qbar \hra \C$,
  $|\jmath(\alpha_v)| = |\jmath(\beta_v)| = \sqrt{p}$.
  Therefore, $|a_1(\Frob_v)| \leq 4\sqrt{p}$ and
  $|a_2(\Frob_v) - 2p| \leq 4p$.
  In particular, $v$ fails to be ordinary if and only if $a_2(\Frob_v) = cp$ for some $c \in \Z \cap [-6,6]$,
  and fails to be $p$-distinguished 
  if and only if $a_1(\Frob_v)^2 = 4a_2(\Frob_v) + c'p$ for some $c' \in \Z \cap [-40, 40]$.
  Now pick an auxiliary prime $\ell$ split in $D$.
  Let $G_\ell$ be the $\ell$-adic algebraic monodromy group of $A'$ -- the Zariski closure
  (over $\Ql$) of the image of $\rho_{A'}$ in $\GSp_{2g}(\Ql)$.
  The Mumford--Tate group $G$ of a geometrically type II(1) abelian fourfold is a twisted form of
  $\GSp_{4,\Q}$ which splits over $\Ql$ whenever $\ell$ is unramified in $D$~\cite{kr00}.
  % TODO they don't actually show that it splits over these \ell so you should probably explain why
  The Mumford--Tate conjecture is known for abelian fourfolds with 
  geometric quaternionic multiplication~\cite{moonen-zarhin},
  so $G_\ell \cong G \times_\Q \Ql$.
  In particular, we deduce that $r'_\ell \colon G_{M'} \ra G_\ell \cong \GSp_4(\Ql)$ 
  has Zariski dense image.
  Consider $\rho := \rho_\ell := (r'^{\otimes 2} \oplus \wedge^2 r') \otimes \vareps^{-1}$.
  This representation factors through $\rho \colon G_{M'} \ra G_\ell \ra \GL_{22}(\Ql)$.
  For $g \in \GL_{22}(\Ql)$, let $\tr_i(g)$, $i \in \{1,2\}$, be the trace of the $i^{\t{th}}$
  block in $\rho_\ell$.
  Because $a_1^2(\Frob_v) = \tr(r'^{\otimes 2})$ and $a_2(\Frob_v) = \tr(\wedge^2 r')$,
  $v$ fails to be ordinary or fails to be $p$-distinguished if and only if 
  $\rho(\Frob_v)$ lands in the union $Y$ of the hypersurfaces cut out by the equations
  \begin{equation}
    \label{eq:good-1}
    \{\tr_2(g) = c \colon c \in \Z \cap [-6, 6]\} \qquad \t{ and } \qquad \
    \{\tr_1(g) - 4\tr_2(g) = c' \colon c' \in \Z \cap [-40, 40]\}.
  \end{equation}
  Because $Y$ does not contain $\im G_\ell$
  (for each of the equations in~\cref{eq:good-1}, there is a matrix in $\GSp_4(\Ql)$ whose image
  in $\GL_{22}(\Ql)$ does not satisfy it)
  the preimage $Z$ of $Y$ under the aforementioned map $G_\ell \ra \GL_{22}(\Ql)$
  is a subvariety of positive codimension. The Chebotarev density theorem applied to
  $r'_\ell \colon G_{M'} \ra G_\ell$ then implies that $\Frob_v$ avoids $Z$ (and hence that $v$
  is ordinary and $p$-distinguished) for a density $1$ subset of primes of $M'$.
  Lastly, because $\cR'$ satisfies the Mumford--Tate conjecture,
  \cite[Theorem 3.17]{larsen-max} implies that $\overline{r'_p} \otimes k$ 
  has image containing $\Sp_4(k)$ (for some finite extension $k/\Fp$) 
  for a density $1$ subset of primes $p$.
\end{proof}

\begin{corollary}
  \label{cor:good-pair}
  Let $A$ be a geometrically type II(1) abelian fourfold.
  There exist distinct good rational primes $p$ and $q$ such that for all $v | p$,
  $\overline{\xi_{A,q}}(\Frob_v)$ has distinct eigenvalues.
\end{corollary}

\begin{proof}
  This is~\cite[Lemma 9.2.6]{bcgp}.
\end{proof}

\begin{theorem}
  \label{thm:rhobar-q}
  Let $A/F$ be an abelian variety over a totally real field and $p$ and $q$ a pair of 
  good primes for $A$ given by~\cref{cor:good-pair}.
  There exist a totally real field extension $\tilde{F}/F$ and a totally real quadratic extension $F_1/F$ such that
  \begin{itemize}
    \item $p$ and $q$ split completely in $\tilde{F}/\Q$ and in $F_1/\Q$;
    \item $\tilde{F}/F$ and $F_1/F$ are linearly disjoint from each other, from $M/F$,
      and from the fields fixed by the kernels of the actions of $G_F$ on $A[p]$ and $A[q]$
  \end{itemize}
  and a Galois representation
  $\rhobar_q^\inductor \colon G_{\tilde{F}} \ra \GSp_4(\Fq)$ with cyclotomic similitude such that
  \begin{itemize}
    \item For any complex conjugation in $G_{\tilde{F}}$, $\rhobar^\inductor_q(c) \sim \diag(1, 1, -1, -1)$;
    \item $\rhobar_q^\inductor\big|_{G_{\tilde{F}_v}} \cong \overline{\xi_q}\big|_{G_{F_v}}$ for all places $v | p$;
    \item $\rhobar_q^\inductor\big|_{G_{\tilde{F}_w}} \cong \paren{\overline{\xi_q}\big|_{G_{\tilde{F}_w}}}^{\ss}$ for all places $w | q$;
    \item $\rhobar_q^\inductor$ is vast and tidy in the sense of~\cite[Definitions 7.5.6 and 7.5.11]{bcgp}
  \end{itemize}

  In particular, 
  \[\paren{\rhobar_q^\inductor\big|_{G_{\tilde{F}_v}}}^{\oplus 2} \cong A[q]\big|_{G_{\tilde{F}_v}} \qquad \t{ and } \paren{\rhobar_q^\inductor\big|_{G_{\tilde{F}_w}}}^{\oplus 2} \cong \paren{A[q]\big|_{G_{\tilde{F}_w}}}^{\ss}.\]
\end{theorem}

\begin{proof}
  This follows from the proof of~\cite[Lemma 9.2.7]{bcgp}
  with their $\rhobar_{A,q}$
  (for them $A$ is an abelian surface)
  replaced with our $\overline{\xi_q}$ -- because $q$ is good,
  $\overline{\xi_q}$ is valued in $\GSp_4(\Fq)$ and 
  $(\xi_q)|_{G_{F_w}}$ is $q$-distinguished weight $2$ ordinary.
  The last statement follows because $p$ and $q$ split completely in $M/F$ and hence the Artin
  factor in $\rhobar_{A,q} \cong \overline{\xi}_q \otimes \overline{\varrho}_q$ becomes trivial upon restriction to $G_{\tilde{F}_v}$ or $G_{\tilde{F}_w}$.
\end{proof}

\begin{lemma}
  \label{lem:canonical}
  Let $p$ and $q$ be good rational primes.
  Let $w$ be a prime of $F$ above $q$.
  There exists an abelian variety $A^\can / F_w$ such that for all primes
  $w'$ of $L$ above $w$,
  \begin{enumerate}
    \item $\End^0_{\overline{F_w}}(A) \hra \End^0_{\overline{F_w}}(A^\can)$
      as $G_{F_w}$-modules.
    \item $A^\can[p] \cong \paren{A[p]\big|_{G_{F_w}}}$
    \item $A^\can[q] \cong \paren{A[q]\big|_{G_{F_w}}}^{\ss}$.
  \end{enumerate}
\end{lemma}

Note that because $L/F$ is Galois, $L_{w'}/F_w$ is Galois and independent of $w'$.

\begin{proof}[Sketch]
  The second and third properties follow from the construction of the Serre--Tate canonical lift.
  The first property follows from~\cite[Corollary 3.4]{messing} and functoriality 
  of the canonical lift. 
\end{proof}

We are now ready to prove the third part of~\cref{thm:II-1-pot-mod}.
We follow the approach
(and where possible, the notation) of~\cite[Section 9.2]{bcgp}.
Let $p$ and $q$ be a pair of good rational primes for $A/F$ as given by~\cref{cor:good-pair}.
As usual, we have $\rho_{A,p} \cong \xi_{A,p} \otimes \varrho_{A,p}$ (and similarly for $q$).
We want to apply~\cref{thm:gsp4-mod-lift}, 
first to a $q$-adic representation whose residual representation
is $\rhobar_q^{\inductor}$ (which is related to $\overline{\xi_{A,q}}$), and then to $\xi_{A,p}$.

Suppose that the similitude character of $\xi_{A,p}$ is $\vareps_p \nu_p$ 
(and that of $\varrho_p$ is $\nu_p^{-1}$) for some finite-order character $\nu_p$ (similarly, $\nu_q$).
Because $\cR_A$ and $\cA_A$ are compatible systems, the kernel of $\nu_p$ is the same as 
that of the kernel of $\nu_q$.
Because the $\GSp_4$-automorphy lifting theorem (\cref{thm:gsp4-mod-lift}) can only be applied to
representations with cyclotomic similitude character, we replace $F$ with the extension fixed
by $\ker \nu_p = \ker \nu_q$ -- because $A$ is odd type, $\nu_p$ and $\nu_q$ are even,
so this extension is still totally real.
%Because $p$ and $q$ are split in $M/F$, for any primes $v | p$
%and $w | q$ in $F$, the Artin factor in $\cV \cong \cR \otimes \cA$ is trivial.
%Hence, for any prime $\ell$, $(\rho_{A,\ell})|_{G_{F_v}} \cong \paren{(\xi_{v,\ell})}^{\oplus 2}$
%(and similarly for $w | q$),
%$\xi_{v,\ell} \colon G_{F_v} \ra \GSp_4(\Qlbar)$ has
%Hodge--Tate weights $(0,0,1,1)$, and where $\xi|_{G_{F_{\lambda}}}$ is de Rham for any $\lambda | \ell$.

For ease of notation, for the remainder of this proof
we replace $F$ with the extension $\tilde{F}/F$ appearing in~\cref{thm:rhobar-q},
$A$ with its base change to $\tilde{F}$, $L$ with $L\tilde{F}$,
and the extension $F_1/F$ in~\cref{thm:rhobar-q} with $F_1\tilde{F}/\tilde{F}$.
Note that $\Gal(L\tilde{F}/\tilde{F}) = \Gal(L/F)$.

The main difference between this proof and the approach of~\cite[Section 9.2]{bcgp}
is that we replace the moduli of abelian surfaces with
a twisted moduli space of geometrically type II(1) abelian fourfolds
capturing the desired Galois action on their endomorphism algebras.

Let $Y'_A/F$ be the variety given by 
applying~\cref{thm:twisted-moduli} with $(V, \Lambda, \psi)$ the 
polarized $\O$-Hodge structure given by $H^1(A,\Z)$, $F' = F$, $L'$ the compositum of $L$ and the 
splitting fields of $A[p]$, $A[q]$, and $\rhobar_q^\inductor$,
$\rho_D \colon \Gal(L/F) \ra \Aut(\End^0_L(A)) \cong \Aut(D)$
the map given by the Galois action on the geometric endomorphisms of $A$,
$\rhobar_p := A[p]$, and $\rhobar_q := \rhobar_q^\inductor \otimes \overline{\varrho_q}$ 
(with $\rhobar_q^{\inductor}$ as defined in~\cref{thm:rhobar-q}).
By~\cref{cor:varrho-conj}, $\varrho_q$ is a lift of the projective representation 
$\Gal(L/F) \ra D^\times / \Q^\times \hra \PGL_2(\overline{\Q_q})$
realizing the Galois conjugation action on $D \otimes_\Q \overline{\Q_q}$ as 
inner conjugation by a matrix in $\PGL_2(\overline{\Q_q})$.
Applying~\cref{cor:structure-int}, reducing everything mod $pq$ shows that
\cref{eq:rho-d-n-compat} is satisfied. 

Let $Q := (A_{L'}, \lambda_{L'}, \iota, \eta)$ be a quadruple corresponding to a 
point in $(Y'_A)_{L'}$ (which is isomorphic to the usual PEL Shimura variety over $L'$).
Let $Y''_A$ be the geometrically connected component of $Y'_A$
containing $Q$. We claim that $Y''_A$ can be defined over a totally real field.
Fix places $t | t'' | \infty$ of $F$ and $L'$, respectively.
Because 
$\rho_D(c_t)$ by definition is exactly given by the action of complex conjugation on 
$\End(A \times_{F,t} \C)$,
$\rhobar_p(c_t) = A[p](c_t)$ (because $\rhobar_p = A[p]$),
and $\rhobar_q(c_{t}) \cong A[q](c_{t})$ (by the first property of
$\rhobar_q^\inductor$ in~\cref{thm:rhobar-q}),
$Q_{L'_{t'}}$ is fixed by the $\Gal(L'_{t'}/F_t)$-action defined in~\cref{eq:quad-action}
and descends to a quadruple over $F_t$ (= $\R$) defining a point in $Y'_{A} \times_{F,t} \R$.
Because any connected component with a rational point is geometrically connected, 
it follows that the connected component of $Y'_{A} \times_{F,t} \R$ containing 
$Q_{L'_{t'}}$ is geometrically connected. 
Therefore, the connected (and again, hence geometrically connected) of $Y'_{L'}$
containing $Q$ must be defined over a totally real field $F^{\mathrm{con}}$.
Going forward, we redefine $Y'_A$ to be this geometrically connected component, 
and set $F := F^{\mathrm{con}}$ and $L' := L'F^{\mathrm{con}}$.

We want to apply the Moret--Bailly theorem (see e.g.\ \cite[Proposition 3.1.1]{blggt})
to $Y'_A$ to find a totally real field $F''/F$ in which $p$ and $q$ split completely
and such that $Y'_A$ has a point over $F''$ with good distinguished ordinary reduction at $p$ and $q$.
To simplify our argument later, we also want this point to parameterize an abelian variety $B/F''$ 
with geometric endomorphism algebra exactly $D$.
Additionally, we want $F''/F$ to be linearly disjoint from the compositum of
$F_1/F$, $M/F$, and the kernels of the $G_F$-actions on $A[p]$, $A[q]$, and $\rhobar_q^\inductor$.
By~\cref{lem:open-gen}, we can choose a rational prime $\ell$ (good and distinct from $p$ and $q$)
and a place $u | \ell$ such that there exists a finite Galois extension $L_u/F_u$ and a
nonempty $\Gal(L_u/F_u)$-stable open subset $\Omega_{D,u} \subset Y'_A(L_u)$ 
that is disjoint from the union of the extra geometric endomorphism (beyond $D$) 
locus of $Y'_A(L_u)$. The Galois stability of $\Omega_{D,u}$ is not strictly necessary for our 
application, but we include it so as to not run afoul of the conditions of the Moret--Bailly theorem
as stated in~\cite[Proposition 3.1.1]{blggt}.
To impose the local conditions upon $F''/F$, we require $\Omega'_{A,t} := Y'_A(F_{t})$,
$\Omega'_{A,u} := \Omega_{D,u}$,
$\Omega'_{A,v} := Y'_A(F_{v})^\ord$, and $\Omega'_{A,w} := Y'_A(F_{w})^\ord$
to be nonempty for every real place $t | \infty$, every $v | p$, every $w | q$, and 
the aforementioned place $u | \ell$. 
The second of these four is already nonempty as noted previously, and we check the other three in turn.
Because $(V, \Lambda, \psi)$ is built from $A$ in the first place, there exists a quadruple
$Q := (A_{L'}, \lambda_{L'}, \iota_{L'}, \eta_{L'})$ corresponding to a point in $Y'(L')$. Because of the modified
level-$q$ structure, this point does not necessarily descend to a point on $Y'(F)$. 
However, we will see that it descends to a point on $Y'(F_{v'})$ for appropriate places $v' | p\ell \infty$.
Similarly, at any place $w | q$ of $L'$,~\cref{lem:canonical} implies that there is a canonical lift quadruple
$Q^\can := (A^\can, \lambda^\can, \iota^\can, \eta^\can)$ over $L'_w$ lying on the same 
geometrically connected component of $Y'_{L'_w}$ as $Q_{L'_w}$.

As we noted, earlier, $Q_{L_{t'}}$ defines a point in $\Omega'_{A,t}$ for every $t | t' | \infty$.
Similarly, because $A$ is defined over a field where $p$ splits completely,
and $\rhobar_q|_{G_{F_{v}}} \cong A[q]|_{G_{F_{v}}}$ (by the second property
of $\rhobar_q^\inductor$ in~\cref{thm:rhobar-q}), $Q_{L'_v}$ descends to a quadruple over $F_v$
defining a point in $\Omega'_{A,v}$ for every $v | p$.
Similarly, because $A$ is defined over a field where $q$ splits completely,
for any $w | q$ the quadruple $Q^\can$ defines a quadruple in $\Omega'_{A,w}$ for every $w | q$.

Therefore, by the Moret--Bailly theorem, $Y'_A$ has a point over $F''$ for some finite extension $F''/F$
satisfying the aforementioned conditions.
Such a point corresponds, by~\cref{thm:twisted-moduli}, to an abelian fourfold $B/F''$
with ordinary good reduction at $p$ and $q$ 
such that $B$ has geometric endomorphism algebra exactly $D$,
\[B[p] \cong A[p]\big|_{G_{F''}} \qquad \t{ and } \
  \qquad B[q] \cong \paren{\rhobar_q^\inductor \otimes \overline{\varrho_{A,q}}}\big|_{G_{F''}}.\]

As in the proof of~\cite[Theorem 9.2.8]{bcgp}, by applying the proof of~\cite[Proposition 9.1.11]{bcgp},
automorphic induction, and~\cite[Theorem 8.6]{rob01}, we may replace $F''$ with a
totally real extension that is linearly disjoint from the compositum of everything in sight,
(and hence preserving all the above properties), in which $p$ and $q$ split completely,
and such that $\rhobar_q^\inductor$ over this new $F''$ is automorphic
and associated to a $\GSp_4(\AA_{F''})$-automorphic representation satisfying
the hypotheses of~\cref{thm:gsp4-mod-lift}.

Let $\cR_B$ and $\cA_B$ be the compatible systems of Galois representations associated by~\cref{thm:structure} to $B$,
and for each rational prime $\ell$ let
$\{\xi_{B,\ell}\}_\ell$ and $\{\varrho_{B,\ell}\}_\ell$ be the
$\ell$-adic representations given by~\cref{cor:structure}.
Because the $\rho_D$ used in the construction of $Y'$ 
captures the $\Gal(L/K)$-action on $\End^0_{\Fbar}(A)$, 
\cref{cor:varrho-conj} implies that the Artin representation
$\varrho_{B,\ell}$ has the same projectivization as $\varrho_{A,\ell}|_{G_{F''}}$
for all $\ell$
(recall that $F''/F$ was chosen to be linearly disjoint from $M/F$).
Up to replacing $\cR_B$ and $\cA_B$ by twists, we may therefore assume that $\cA_B \cong \Res_{F''} \cA_A$.
Henceforth, for any rational prime $\ell$, we write 
$\varrho'_\ell := \varrho_{A,\ell}\big|_{G_{F''}} \cong \varrho_{B,\ell}$.
By~\cref{lem:xi-self-dual}, the Weil pairing on $V_\ell(A)$ (resp. $V_\ell(B)$)
is a product of the (unique) pairing preserved up to similitude by 
$\xi_{A,\ell}$ (resp. $\xi_{B,\ell}$)
and a pairing preserved up to similitude by $\varrho'_\ell$.
A priori, the pairing on the ground space of $\varrho'_\ell$ chosen in $V_\ell(A)$ need not 
be the same as the one chosen in $V_\ell(B)$.
However, as discussed below the proof of~\cref{lem:xi-self-dual},
we can think of $\varrho'_\ell$ as valued in $D_\ell \otimes \Qlbar$,
and the pairing on $D_\ell$ preserved by $\varrho'_{\ell}$ is determined by $\dagger$.
In particular, the pairing on the ground space of $\varrho'_\ell$ has trivial similitude
in both $A$ and $B$, so the similitude character of $\xi_{B,\ell}$ is cyclotomic.

We have
\begin{equation}
  \label{eq:idk}
  \overline{\xi_{B,q}} \otimes \overline{\varrho'_q} \
  \cong \overline{\rho_{B,q}} \
  \cong \rhobar_q^\inductor\big|_{G_{F''}} \otimes \overline{\varrho'_{q}}.
\end{equation}

Because the $F''/F$, $M/F$, and the fixed field of the kernel of $\rhobar_q^\inductor$
are pairwise linearly disjoint and $F''$ is disjoint from the compositum of the latter two,
$MF''$ is linearly disjoint from the fixed field of the kernel of $\rhobar_q^\inductor$.
Therefore, $\rhobar_q^\inductor\big|_{G_{MF''}}$ is irreducible, so~\cref{eq:idk} implies that
$\overline{\xi_{B,q}}|_{G_{MF''}} \cong \rhobar_q^\inductor|_{G_{MF''}}$.
We want to use Frobenius reciprocity to argue that $\overline{\xi_{B,q}}$ is a twist of 
$\rhobar_q^\inductor|_{G_{F''}}$ and is hence automorphic,
but need to be somewhat careful because we are working in characteristic $q$.
Nonetheless,
\begin{align*}
  \Hom_{\Fqbar[G_{MF''}]}\paren{\overline{\xi_{B,q}}, \rhobar_q^\inductor\big|_{G_{MF''}}} \
         & \cong \Hom_{\Fqbar[G_{F''}]}\paren{\Fqbar[G_{F''}] \otimes_{\Fqbar[G_{MF''}]} \
           \overline{\xi_{B,q}}, \
           \rhobar_q^\inductor\big|_{G_{F''}}} \\
         & \cong \Hom_{\Fqbar[G_{F''}]}\paren{ \Fqbar[\Gal(M/F)] \otimes_{\Fqbar} \overline{\xi_{B,q}} , \rhobar_q^\inductor\big|_{G_{F''}}}.
\end{align*}
Because $q$ is good for $A$, $q \nmid [M:F]$, so $\Fqbar[\Gal(M/F)]$ is a direct sum of irreducible
representations.
Schur's lemma implies that
$\overline{\xi_{B,q}}$ is also irreducible and is isomorphic to a twist of $\rhobar_q^\inductor$
by a character of $\Gal(MF''/F'') \cong \Gal(M/F)$. In particular, $\overline{\xi_{B,q}}$
is automorphic. Because $\varrho_q$ has trivial similitude, $\overline{\xi_{B,q}}$ has 
cyclotomic similitude. 
Additionally, because $q$ is good for $A$ and
$\rhobar_q^\inductor\big|_{G_{F''_w}} \cong \paren{\overline{\xi_{A,q}}\big|_{G_{F''_w}}}^{\ss}$, 
$\xi_{B,q}$ is not only ordinary at $w$ 
(which we already know from $B \in \Omega'_{A,w}$) but $q$-distinguished ordinary.
Because $B$ is an abelian variety and $\varrho_{B,q}$ is Artin,
~\cite[Proposition 2.8.1]{bcgp} implies that $\xi_{B,q}$ is pure. 
With the rest of~\cref{thm:rhobar-q} in hand,~\cref{thm:gsp4-mod-lift}
implies that $\xi_{B,q}\big|_{G_{F''}}$, and hence $\Res_{F''} \cR_B$, are automorphic.
From this, we deduce the automorphy of $\xi_{B,p}\big|_{G_{F''}}$.

Let $\xi'_{A,p} := \xi_{A,p}\big|_{G_{F''}}$.
We have
\[\overline{\xi_{B,p}} \otimes \overline{\varrho_{p}} \cong B[p] \cong A[p] \cong \overline{\xi'_{A,p}} \otimes \overline{\varrho_{p}}.\]

By the same argument as above, $\overline{\xi'_{A,p}}$ is automorphic
and $\xi'_{A,p}$ is pure.
Again applying~\cref{thm:gsp4-mod-lift}, we deduce that $\xi'_{A,p}$ is automorphic,
and hence that $\Res_{F''} \cR_A$ is automorphic, as desired.

\begin{remark}
Gu~\cite{gu-k3} proves the potential automorphy of some $4$-dimensional compatible
systems of symplectic type associated to abelian varieties.
In particular,~\cite[Theorem 6.11]{gu-k3} implies the potential automorphy of
type II(1) abelian fourfolds $A/F$ where $F$ is a totally real field
-- abelian fourfolds for which $\End^0_F(A) = \End^0_{\Fbar}(A)$ is
an indefinite quaternion algebra with center $\Q$.
In general, the minimal field over which the geometric endomorphisms of $A$ are defined
need not be totally real, and in these cases~\cref{thm:II-1-pot-mod}
does not follow from his theorem.
However, his methods, like ours, follow the approach of~\cite[Section 9.2]{bcgp}.
Because he is interested in abelian varieties with quaternionic multiplication
defined over a general totally real field,
he is able to work with real points on the moduli of such abelian varieties directly
without worrying about the issue of Galois actions on the endomorphism algebra.
\end{remark}

\subsection{Potential automorphy of geometrically type I(2) abelian fourfolds}
\label{subsec:I-2-mod}

Let $A$ be a geometrically type I(2) abelian fourfold.
Its geometric endomorphism algebra is a real quadratic field, which we denote by $E/\Q$.
By~\cref{thm:structure}, there exists a compatible system $\cR$ of
$4$-dimensional strongly irreducible symplectic representations
with coefficients in $E$ such that either
\begin{equation}
  \label{eq:I-2}
  \cV(A) \cong \CRes_{E/\Q}(\cR) \qquad \t{ or } \qquad \cV(A) \cong \Des_\Q (\Ind_K^F \cR).
\end{equation}

A key distinction from the geometric type II(1) case is that, by~\cref{lem:self-dual},
$\cR$ has cyclotomic similitude, and is in particular odd.
Suppose that $F$ is totally real.
We call $A/F$ challenging if it is in the second case of~\cref{eq:I-2} and $K/F$ is not totally real.

\begin{theorem}
  \label{thm:I-2-pot-mod}
  Let $F$ be a totally real field and
  $A / F$ be an abelian fourfold with $\End^0_{\Qbar}(A) = E$, where $E$
  is a real quadratic field.
  In the notation of~\cref{thm:structure},
  there exists a compatible system $\cR$ of $4$-dimensional strongly irreducible symplectic
  (odd) representations with coefficients in $E$ such that
  \begin{enumerate}
    \item $\cV(A) \cong \CRes_{E/\Q}(\cR)$ or $\cV(A) \cong \Des_\Q (\Ind_K^F \cR)$;
    \item $A$ is potentially modular unless we are either in the second case above and
      $K/F$ is not totally real, or $E \subset K^\gal$;
    \item $A$ is modular whenever any $r_\lambda$ in $\cR$ is modular.
  \end{enumerate}
\end{theorem}

The proof of~\cref{thm:I-2-pot-mod} is largely the same as the approach used
in~\cref{subsec:II-1-mod} to prove~\cref{thm:II-1-pot-mod},
but with a few deviations, which we sketch below.

\begin{itemize}
  \item If $A$ is challenging, then because $\cR$ is not over a totally
    real field, we cannot apply~\cref{thm:gsp4-mod-lift}.
    When $A$ is not challenging, then by replacing $A$ with $A_K$ we may assume that
    $\cV(A) \cong \CRes_{E/\Q} \cR$ for the purposes of proving a potential automorphy theorem.
    In this case, we have 
    \[\rho_{A,\ell} \otimes \Qlbar \cong \xi_{1,\ell} \oplus \xi_{2,\ell},\]
    where the Frobenius characteristic polynomials of $\xi_{1,\ell}$ and $\xi_{2,\ell}$ in $E[X]$ are
    Galois conjugate to one another.
    The usual compactness argument shows that $\rho_{A,\ell}$ preserves a
    symplectic $\O_E \otimes \Zl$-lattice, so we can really think of $\xi_{1,\ell}$ and $\xi_{2,\ell}$ as coming
    from a single representation $\xi_\ell \colon G_F \ra \GSp_4(\O_E \otimes \Zl)$. 
    If $\ell$ is coprime to the degree of the polarization, this allows 
    us to define $\overline{\xi_\ell} \colon G_F \ra \GSp_4(\O_E \otimes \Fl)$.
    When $\ell$ is inert in $E$, it follows that $\overline{\xi_{1,\ell}}$ and
    $\overline{\xi_{2,\ell}}$ are coefficient-wise Galois conjugate and valued in $\F_{\ell^2}$.
  \item Because there is no Artin compatible system $\cA$,
    $\cR$ is guaranteed to be odd, so we do not need an ``odd type'' 
    condition in~\cref{thm:I-2-pot-mod}.
  \item Because the Frobenius characteristic polynomials of $\cR$ are valued in $E$,
    we need a different argument (\cref{lem:enough-good-I}, below) 
    to prove that there are enough primes $p$ such that $\xi_{1,p}$ and $\xi_{2,p}$ are 
    $p$-distinguished weight-$2$ ordinary. This argument adds the condition that $p$ 
    is inert in $E/\Q$.
    Otherwise, the definition of good primes mirrors that of~\cref{def:good},
    omitting conditions pertaining to the Artin compatible system and $M$.
  \item For $q$ a good prime, and $i \in \{1,2\}$, we apply~\cite[Lemma 9.2.7]{bcgp} to 
    $\overline{\xi_{i,q}} \colon G_F \ra \GSp_4(\F_{q^2})$
    to produce $\rhobar_{i,q}^\inductor$ (also valued in $\GSp_4(\F_{q^2})$)
    so that $\rhobar_{1,q}^\inductor$ and $\rhobar_{2,q}^\inductor$ are 
    coefficient-wise Galois conjugate,
    \[(\rhobar_{1,q}^\inductor \oplus \rhobar_{2,q}^\inductor)\big|_{G_{\tilde{F}_v}} \cong (\overline{\xi_{1,q}} \oplus \overline{\xi_{2,q}})\big|_{G_{\tilde{F}_v}} \cong A[q]\big|_{G_{\tilde{F}_v}},\]
    and
    \[(\rhobar_{1,q}^\inductor \oplus \rhobar_{2,q}^\inductor)\big|_{G_{\tilde{F}_w}} \cong \paren{(\overline{\xi_{1,q}} \oplus \overline{\xi_{2,q}})\big|_{G_{\tilde{F}_w}}}^{\ss} \cong \paren{A[q]\big|_{G_{\tilde{F}_w}}}^{\ss}.\]
  \item We can set up our moduli problem to capture abelian fourfolds $B$ for which $B[p] \cong A[p]$
    and $B[q] \cong \rhobar_{1,q}^\inductor \oplus \rhobar_{2,q}^\inductor$.
    Previously, in order for $A$ to define a totally real point on our moduli space $Y'_A$,
    we needed to prescribe a nontrivial Galois module structure on the geometric endomorphisms
    of abelian varieties parameterized by $Y'_A$.
    Here, because $A$ already has RM by $E$, we do not need to define a twisted Galois
    action on the endomorphism algebra when defining $Y'_A$ (i.e.\ we
    may take $\rho_D = 1$ when applying~\cref{thm:twisted-moduli}).
\end{itemize}

Thus, given the following lemma to ensure that we have enough good primes,
the proof goes through in the same way as the proof of~\cref{thm:II-1-pot-mod}.

\begin{lemma}
  \label{lem:enough-good-I}
  Let $A/F$ be a geometrically type I(2) abelian fourfold for which $E \not \subseteq K^\gal$.
  The set of good rational primes for $A$ has relative density $1$ in the
  set of rational primes which are inert in $E/\Q$ and split completely in $K/\Q$,
  and in particular, has positive relative density in the set of all rational primes.
\end{lemma}

\begin{proof}
  This proof has the same structure as the proof of~\cref{lem:enough-good}.
  By~\cref{thm:structure}, $\cR = (r_\lambda)_\lambda$ is Schur unobstructed and
  has coefficients in $E$.
  Again, taking $p$ split completely in $K/\Q$, we have
  $Q_{\cR,v}(X) := x^4 - a_1(\Frob_v) x^3 + a_{2}(\Frob_v) x^2 - p a_{1}(\Frob_v) x + p^2$,
  and a prime $v | p$ of $K$ fails to be ordinary or $p$-distinguished if and only if
  $v_p(a_2(\Frob_v)) > 0$ or $v_p(a_1(\Frob_v)^2 - 4a_2(\Frob_v)) > 0$.
  Ultimately, we want to express these conditions using polynomials
  with rational coefficients, so taking norms, $v$ fails to be $p$-distinguished ordinary if and only if
  $p^{f_p} \mid \Nm(a_2(\Frob_v))$ or $p^{f_p} \mid \Nm(a_1(\Frob_v)^2 - 4a_2(\Frob_v))$,
  where $f_p$ is the inertia degree of $p$ in $E/\Q$.
  Again by the Weil bounds, for any embedding $\jmath \colon \Qbar \hra \C$,
  $|\jmath(a_1(\Frob_v))| \leq 4\sqrt{p}$ and
  $|\jmath(a_2(\Frob_v) - 2p)| \leq 4p$.
  Taking norms and rearranging, we obtain the bounds
  \begin{equation}
  |\Nm(a_2(\Frob_v))| \leq 36p^2 \qquad \t{ and } \qquad |\Nm(a_1(\Frob_v)^2 - 4a_2(\Frob_v))| \leq 1600p^2
  \end{equation}

  The Mumford--Tate group of a geometrically type I(2) abelian fourfold is
  $G := \{g \in \Res_{E/\Q} \GSp_{4,E} \colon \nu g \in \GG_{m,\Q}\}$.
  Again we have the Mumford--Tate conjecture in this setting by~\cite{moonen-zarhin}.
  Choosing any rational prime $\ell$ inert in $E/\Q$, we define the representation
  $\rho := \rho_\ell := (r^{\otimes 2} \oplus \wedge^2 r) \otimes \vareps^{-1}$,
  which we think of as valued in $(\Res_{E_\lambda/\Ql} \GL_{22})(\Ql)$.
  Given a polynomial $P(g)$ in the entries of
  $\GL_{22}(E_\lambda)$ -- and in particular, the $\tr_1$ and $\tr_2$ from~\cref{eq:good-1} --
  $\Nm P(g)$ defines a polynomial with $\Ql$-coefficients in
  $(\Res_{E_\lambda/\Ql} \GL_{22})(\Ql)$.
  If $p$ is inert in $E/\Q$, a prime $v | p$ of $K$ fails the conditions if and only if
  $\rho(\Frob_v)$ lands in the union $Y$ of the hypersurfaces
  cut out by the equations
  \begin{equation}
    \label{eq:good-3}
    \{\Nm(\tr_2(g)) = c \colon c \in \Z \cap [-36, 36]\} \qquad \t{ and } \qquad \
    \{\Nm(\tr_1(g) - 4\tr_2(g)) = c' \colon c' \in \Z \cap [-1600, 1600]\}.
  \end{equation}
  The image of the monodromy group is not contained in $Y$, so
  as before, $\rho(\Frob_v)$ avoids $Y$ for a density $1$ subset of the primes of $K$.
  It is important that $E \cap K^\gal = \Q$, as otherwise it would not be possible for a prime $p$
  to split completely in $K$ and to be inert in $E/\Q$.
  The remainder of the argument is exactly the same, as we again know the Mumford--Tate
  conjecture for such fourfolds~\cite{moonen-zarhin}.
\end{proof}

\begin{remark}
  The strategy of~\cref{lem:enough-good-I} relies crucially on the existence of
  infinitely many rational primes which are totally inert in $E/\Q$ -- by restricting to
  these primes, we can describe our ordinarity and distinguished ordinarity
  conditions in~\cref{eq:good-3} using only finitely many equations.
  This is related to the problem of proving that there are infinitely many
  ordinary primes for a weight $2$ modular form with coefficients in an extension
  field $E/\Q$, which is also open for general $E$.
\end{remark}

\begin{remark}
  In~\cite{bcgp}, a challenging abelian surface is defined to be any surface $A$ which is either
  geometrically type I(1) (typical, $\cV(A) = \cR$) or
  geometrically type I(2) with
  $\cV(A) \cong \Ind_K^F \cR$ for a $2$-dimensional compatible system of $G_K$-representations $\cR$.
  The former are challenging because $\cR$ is irregular, and
  the latter are challenging because $K$ need not be totally real.
  Our notion of a challenging type I(2) abelian fourfold is a generalization of the latter.
  \cite{bcgp} deal with challenging type I(2) abelian surfaces by treating them alongside the
  case of typical abelian surfaces -- they use Moret--Bailly to find a point $B$ on an appropriately
  twisted Siegel threefold with $p$-torsion related to $A$ and automorphic $q$-torsion.
  We cannot do the same in our case because $B$ would generically be a typical abelian fourfold,
  and we do not have an automorphy lifting theorem for $8$-dimensional symplectic representations.
\end{remark}

\subsection{Abelian fourfolds of geometric types I(4), II(2), and IV(1,4)}
Recall that we call an abelian fourfold $A$ of geometric types I(4) or II(2) challenging if 
$\cV(A) \cong \CRes_{E_0/\Q} ( \Des_{E_0} (\Ind_K^F (\cR \otimes \cA)))$ for $K$ a field that is neither totally
real nor CM. In these cases, note that $\dim \cR = 2$ and $\dim \cA = r$.

\begin{lemma}
  \label{lem:atyp-fourfold-easy}
  If $A/F$ is an abelian fourfold such that
  \begin{enumerate}
    \item $A$ is of geometric type I(4) and not challenging;
    \item $A$ is of geometric type II(2) and not challenging;
    \item $A$ is of geometric type IV(1,4),
  \end{enumerate}
  then $A$ is potentially automorphic.
\end{lemma}

\begin{proof}
  If $A/F$ is geometric type I(4), then by~\cref{thm:structure},
  $\cV(A) \cong \CRes_{E_0/\Q} (\Des_{E_0}(\Ind_K^F \cR))$, where $\cR$ is $2$-dimensional
  and $[E_0:\Q][K:F] = [E:\Q] = 4$. In this case, $L = K$ because $r = 1$.
  By assumption, $K$ is totally real or CM, and $K/F$ is solvable because it is abelian,
  so the result follows from~\cref{cor:one-two-pot-aut}.

  If $A/F$ is geometric type II(2), then 
  $\cV(A) \cong \CRes_{E_0/\Q} (\Des_{E_0} (\Ind_K^F (\cR \otimes \cA)))$, where $\cR$ and $\cA$
  are both $2$-dimensional and $[E_0:\Q][K:F] = [E:\Q] = 2$.
  By self-duality of $\cR$, its associated Hodge--Tate weights are $(0,1)$ 
  at every place of $K$, and $L/F$ is solvable because $K/F$ has degree at most $2$ 
  and $\varrho$ has cyclic or dihedral projective image by~\cref{lem:symp-cn-dn},
  so potential automorphy follows from~\cref{thm:pot-aut}.

  If $A/F$ is geometric type IV(1,4), then $\cR$ is $1$-dimensional and its automorphy
  follows from class field theory. Every order $8$ group is solvable, so
  we are again done by~\cref{cor:one-two-pot-aut}.
\end{proof}

Recall from the proof of~\cref{thm:structure} that
$K/F$ is Galois because Galois conjugation preserves the center of $\End^0_{\Qbar}(A)$
and $G_K$ is the kernel of the induced morphism $G_F \ra \Aut_{E_0}(E)$. 
Therefore, if $F = \Q$, then $A$ is not challenging 
for geometrically I(4) or geometrically II(2) varieties; this is 
because $K/F$ is Galois quartic or quadratic and hence abelian,
and any abelian extension of $\Q$
is automatically either totally real or CM.
Therefore, we deduce the following corollary.

\begin{corollary}
  \label{cor:atyp-fourfold-easy}
  If an abelian fourfold $A/\Q$ is of geometric type I(4) or II(2),
  then $A$ is potentially automorphic.
\end{corollary}

One might expect the proof of~\cref{lem:atyp-fourfold-easy} to also give a proof of 
potential automorphy for abelian fourfolds of geometric type IV(1,2). 
To understand the problem, let $A/F$ be an abelian variety with
$E := \End^0(A) = \End^0_{\Fbar}(A)$ a CM field. 
Let $c$ denote complex conjugation in $E$ and let $E^+$ be the totally real subfield of $E$.
Then, we have
\[\rho_{A,\ell} \otimes \Qlbar \cong \bigoplus_{\iota \in \Sigma_{E^+}} \xi_{\tildiota} \oplus \xi_{\tildiota'},\]
where $\tildiota$ and $\tildiota' := \tildiota \circ c$ 
are the two embeddings of $E$ extending $\iota \in \Sigma_{E^+}$.
By~\cref{lem:self-dual} and the Weil pairing on $\rho_{A,\ell}$,
$\xi_{\tildiota} \oplus \xi_{\tildiota'}$
is self-dual with cyclotomic similitude for all $\iota$,
and we have $\xi_{\tildiota}^\vee \cong \xi_{\tildiota'} \otimes \vareps^{-1}$.
Again by self-duality and cyclotomic similitude, 
the Hodge--Tate weights of $\xi_{\tildiota} \oplus \xi_{\tildiota'}$ are 
$0^{(\f{2g}{e})}, 1^{(\f{2g}{e})}$.
A key feature in the unitary setting is that $\xi_{\tildiota}|_{G_{F_v}}$
and $\xi_{\tildiota'}|_{G_{F_v}}$ can have \textit{different} Hodge--Tate weights.
In particular, if the Hodge--Tate weights of $\xi_{\tildiota}|_{G_{F_v}}$ are $(0^{(a)}, 1^{(b)})$
for $a + b = \f{2g}{e}$, we need not have $a = b$.
This phenomenon appears already in the setting of CM elliptic curves -- if $A/F$ is an elliptic curve
which has CM by $E$, then
$\rho_{A,\ell}$ has Hodge--Tate weights $(0,1)$ and after tensoring by $\Qlbar$ 
is a direct sum of characters $\xi_{\tildiota}$ and $\xi_{\tildiota'}$ of $G_F$.
Therefore, (WLOG) $\xi_{\tildiota}$
has Hodge--Tate weight $1$ and $\xi_{\tildiota'}$ has Hodge--Tate weight $0$.
Returning to this general case, and picking an embedding $F \hra \C$,
this discrepancy is related to the $E$-action on $\Lie(A_{\C})$. 
Assume now that $\ell$ is totally split in $E$.
We can view $\Lie(A_{\C})$ as a module over
$E \otimes_\Q \C \cong \bigoplus_{\tildiota \in \Sigma_E} E \otimes_{E, \jmath \circ \tildiota} \C.$
Let $n_{\tildiota}$ be the dimension of the subspace of $\Lie(A_{\C})$ where 
$E$ acts through the embedding $\jmath \circ \tildiota$.
Because the action of $E$ on $H^1(A(\C),\Q)$ is defined over $\Q$,
the dimension of the $\tildiota$-eigenspace of the $E$-action on $H^1(A(\C),\Qbar)$
is $\f{2g}{e}$. 
The $E$-action commutes with the almost complex structure $J$.
Because the $E$-action is defined over $\Q$, the eigenvalues of the $E$-action on 
$\Lie(A(\C)) = H^{1,0}(A(\C))^\vee$ are complex conjugates
(this is well defined because $E$ is CM) of the eigenvalues of the $E$-action on
$H^{0,1}(A(\C))^\vee$. Therefore, $n_{\tildiota} + n_{\tildiota'} = \f{2g}{e}$ for all $\tildiota$.
And again, we need not have $n_{\tildiota}= n_{\tildiota'}$, as is apparent already
when $g = 1$, $e = 2$, and $A$ is a CM elliptic curve.

By work of Tate and Raynaud (see e.g.~\cite[\S 3.1, Th\'eor\`eme 2]{fontaine1982}), 
without loss of generality $\{n_{\tildiota}, n_{\tildiota'}\} = \{a,b\}$,
where $a$ and $b$ are the multiplicities of the Hodge--Tate weights $0$ and $1$ in $\xi_{\tildiota}$.
\cref{thm:pot-aut} only gives us potential automorphy of $2$-dimensional representations
$\xi$ with Hodge--Tate weights $(0,1)$ for every $w | \ell$. 

For an abelian fourfold of geometric type IV(1,2), $E/\Q$ is a CM quartic field.
As noted in~\cite[7.5]{moonen-zarhin}, 
writing $\Sigma_E = \{\tildiota_1, \tildiota'_1, \tildiota_2, \tildiota'_2\}$,
$\{n_{\tildiota_1}, n_{\tildiota'_1}\} = \{2,0\}$ and $\{n_{\tildiota_2}, n_{\tildiota'_2}\} = \{1,1\}$. 
In particular, $\xi_{\tildiota_1}$ does not satisfy the hypotheses of~\cref{thm:pot-aut},
and therefore we cannot deduce its automorphy.

\subsection{Potential automorphy of abelian fourfolds beyond \texorpdfstring{\cref{thm:atyp-fourfold}}{Main Theorem 1}}

If $A$ is of geometric type III, $\End^0_{\Fbar}(A)$ is a quaternion algebra with
center $\Q$~\cite{moonen-zarhin}. By~\cref{thm:structure},
$\cV \cong \Des_\Q(\cR \otimes \cA)$, where $\cR$ is of orthogonal type.
Potential automorphy of $4$-dimensional geometric orthogonal representations with Hodge--Tate
weights $(0,0,1,1)$ is open, so we cannot
immediately deduce potential automorphy of geometrically type III abelian fourfolds.
This will be addressed in forthcoming work. 
If $A$ is of geometric type IV(1,1) or IV(1,2), progress requires further understanding of
automorphy lifting theorems for compatible systems of unitary type.

%By~\cref{lem:sl22}, for a sufficiently small subgroup $H \subseteq G_F$,
%$\Res_{H} \xi \cong \rho \otimes \rho'$ for two-dimensional representations $\rho$ and
%$\rho'$. Without loss of generality, this means that
%the Hodge--Tate weights of $\rho$ need to be $(a,b)$ and those of $\rho'$ need to be $(-a, -a)$.
%It turns out that the determinants of $\rho$ and $\rho'$ need to be the same (for
%small enough $H$), so $-2a = a + b$, and it follows that $(a,b) = (-\f{1}{4}, \f{3}{4})$.
%In particular, $\rho$ and $\rho'$ are not Hodge--Tate.

\section{Even symplectic Galois representations with big image appearing in geometry}
\label{sec:even}

To the best of this author's knowledge, all known modularity theorems for symplectic
(resp. orthogonal) Galois representations
assume that the representations in question are odd (resp. even).
However, not every symplectic (resp. orthogonal) compatible system appearing in geometry is odd (resp. even).
It is not hard -- for example by tensoring an elliptic curve by an odd Artin representation -- to produce
% concretely, I guess we can take E \otimes \Ql[G] where G has an odd Artin subrepresentation.
% The resulting abelian variety has a sub-compatible system which is even symplectic.
even symplectic compatible systems ``appearing in'' geometry.
However, the methods of this paper suggest a more refined question --
is the strongly irreducible system $\cR$ appearing
in~\cref{thm:structure} odd if and only if it is symplectic
(resp. even if and only if it is orthogonal)?
For $g = 1$ and $g = 2$, $\cR$ is always symplectic or unitary, and in the symplectic cases it follows from~\cref{lem:odd}
and~\cref{thm:structure} that $\cR$ is odd.
When $g = 4$ and $A$ is geometrically type III
(i.e.\ $A$ has geometric endomorphisms by a definite quaternion algebra over $\Q$),
one can deduce (as we learned from Frank Calegari) that the geometric endomorphisms of $A$
cannot be defined over the reals.
Equivalently, writing $\cV \cong \Des_\Q(\cR \otimes \cA)$ as in~\cref{thm:structure},
the $2$-dimensional symplectic Artin compatible system
$\cA$ is odd, and hence the $4$-dimensional (orthogonal, by~\cref{lem:def-orth})
compatible system $\cR$ is even. Despite all of this, we will show that there exist abelian fourfolds 
such that $\cR$ is symplectic and even!
To prove a modularity result for such fourfolds (the ``not odd type'' case of~\cref{tab:results}),
we need some way to attach a Siegel Maass form to
such representations, which seems far out of reach at present.

That something like the following lemma should be provable was suggested to 
the author by Frank Calegari. 

\begin{lemma}
  \label{lem:even-gsp4}
  Let $D/\Q$ be an indefinite quaternion division algebra equipped with
  a positive involution $\dagger$.
  There exists a $g$-dimensional abelian variety $A$ over the real numbers
  such that
  \begin{itemize}
    \item $D \hra \End^0_{\C}(A)$ where the image is Galois stable and the
      Rosati involution on $\End^0_{\C}(A)$ preserves $D$ and restricts to $\dagger$;
    \item The image of $D$ in $\End^0_{\C}(A)$ is not contained in $\End^0(A)$;
    \item The image of $E' \hra D$ under the above map 
      is valued in $\End^0(A)$, where $E'$ is the 
      distinguished quadratic subfield of $(D, \dagger)$ 
      as defined in~\cref{lem:indef-cm},
  \end{itemize}
  if and only if $g \equiv 0 \mod 4$.
\end{lemma}

\begin{remark}
  Even without the assumption that the center $E$ of $D$ is $\Q$, the CM field $E'$ 
  in~\cref{lem:even-gsp4} must be the distinguished quadratic subfield of $(D, \dagger)$.
  If $\End^0(A) = E'$ for some $E'/E$, and $E'/E$ is CM, then $\dagger$ must
  restrict to complex conjugation on $E'/E$ by the Albert classification.
  Because $D$ is indefinite, the subspace of $D$ on which $\dagger$ acts
  with eigenvalue $-1$ is $1$-dimensional over $E$, so $E'$ must be the distinguished
  quadratic subfield of $(D, \dagger)$.
\end{remark}

Before proving~\cref{lem:even-gsp4}, we prove a preparatory lemma.

\begin{lemma}
  \label{lem:antilin}
  Let $J$ be a linear operator on a real vector space $U$ such that
  $J^2 = -I$. Fix a real number $\lambda < 0$.
  There exists a matrix $M$ such that $M^2 = \lambda I$ and $MJ = -JM$ if and only if
  $\dim U \equiv 0 \mod 4$.
\end{lemma}

\begin{proof}
  First, $n := \dim U$ cannot be odd because the $+i$ and $-i$ eigenvalues of $J$ come in 
  conjugate pairs. In what follows, we write $I_m$ for the $m$-dimensional identity matrix.
  Fix a basis in which $J$ is the block matrix $\begin{pmatrix} & I_{\tf{n}{2}} \\ -I_{\tf{n}{2}} & \end{pmatrix}$.
  If $M = \begin{pmatrix} W & X \\ Y & Z \end{pmatrix}$, then the conditions
  \[MJ = -JM \qquad \t{ and } \qquad M^2 = \lambda I_{n}\]
  translate into the conditions
  $W = -Z$, $X = Y$, $WX = XW$, and $W^2 + X^2 = \lambda I_{\tf{n}{2}}$.
  Suppose that $\dim U \equiv 2 \mod 4$.
  Because $W$ is a matrix on an odd-dimensional real vector space, 
  it has a real eigenvalue $\mu$ with a generalized eigenspace of odd dimension.
  Because $X$ commutes with $W$, $X$ preserves the $\mu$-generalized eigenspace of $W$.
  Therefore, $X$ has a real eigenvector $w$ within this eigenspace as before,
  with eigenvalue $\mu'$.
  But then, 
  $(W^2 + X^2)w = \lambda w$, so $w$ is an eigenvector of $W^2$. 
  The only possible eigenvalue of $W^2$ in the $\mu$-generalized eigenspace of $W$ is $\mu^2$,
  so we must have $\mu^2 + \mu'^2 = \lambda$, and hence $\lambda \geq 0$.
  Conversely, if $\dim U \equiv 0 \mod 4$, we may take $W = \sqrt{-\lambda} \begin{pmatrix} & I_{\tf{n}{4}} \\ -I_{\tf{n}{4}} & \end{pmatrix}$
  and $X = 0$.
\end{proof}

\begin{corollary}
  \label{cor:antilin}
  The square of a $\C$-antilinear operator on an odd-dimensional complex vector space
  cannot be a negative scalar.
\end{corollary}

\begin{proof}[Proof of~\cref{lem:even-gsp4}]
  Choose a $\Z_E$-integral element $i \in D$
  such that $E' = \Q(i) \subset D$, and let $a := -i^2 > 0$.
  Choose $j \in D$ such that $ij = -ji$ and $b := j^2 > 0$ --
  such a $j$ exists because $D$ is indefinite. 
    
  Suppose that $A/\R$ has an endomorphism algebra satisfying the properties in the lemma statement.
  Because $H^1(A(\C), \Q)$ is a free $D$-module, $4$ must divide $2g$, so 
  $g$ must be even (this does not use the fact that $A$ is defined over $\R$).
  The Lie algebra $\Lie(A)$ is a $g$-dimensional real vector space, and
  $\Lie(A_\C) = \Lie(A) \otimes_\R \C$.
  Let $\gamma$ denote the map on $\Lie(A_\C)$ induced by the
  complex conjugation morphism on $A(\C)$.
  It is a $\C$-antilinear involution on $\Lie(A_\C)$.
  Let $\iota \colon D \hra \End^0(A_\C)$ be the embedding of $D$ into the geometric endomorphism algebra of $A$.
  Because $\iota(i)$ is defined over $\R$, $\iota(j)$ is not defined over $\R$, and 
  $\iota(j)^2 = \iota(b)$ is defined over $\R$, we deduce the relations
  \begin{equation}
    \label{eq:even-1}
    \iota(i)^2 = -a, \iota(j)^2 = b, \gamma^2 = 1, \iota(i)\iota(j) = -\iota(j)\iota(i), \iota(i)\gamma = \gamma \iota(i), \t{ and } \gamma \iota(j) = -\iota(j)\gamma.
  \end{equation}
  The endomorphism $\iota(i)$ acts $\R$-linearly on $\Lie(A)$, and 
  gives a decomposition of $\Lie(A_\C)$ into {$\pm \sqrt{-a}$-eigenspaces}.
  Let $W \subset \Lie(A_\C)$ be the $\sqrt{-a}$-eigenspace of $\iota(i)$.
  By~\cref{eq:even-1}, the product $\iota(j) \gamma$
  is a $\C$-antilinear operator acting on the $\f{g}{2}$-dimensional complex vector space $W$.
  By~\cref{eq:even-1}, $(\iota(j) \gamma)^2 = -b$, so 
  by~\cref{cor:antilin}, we must have $g \equiv 0 \pmod 4$.

  Now suppose that $g \equiv 0 \mod 4$. For simplicity, we give the proof when $g = 4$,
  but the same construction works in general.
  Because $\Q(i)$ is the distinguished quadratic subfield, $i^\dagger = -i$
  and $j^\dagger = j$. Choose an order $\O$ of $D$ containing $i$ that is 
  stable under the standard involution and normalized by $i$ (which means that it is
  also stable under the Rosati involution) -- we can produce such an $\O$ by 
  letting $\O'$ be a maximal order containing the integral element $i$ and setting 
  $\O := \O' \cap i\O'i^{-1}$.
  Define the left $D$-module $V := D \oplus D$ and the left $\O$-lattice 
  $\Lambda := \O \oplus \O \subset V$. 
  We then have $\End_\O(\Lambda) \cong M_2(\O^{\mathrm{opp}})$, and 
  an injection $\End_\O(\Lambda) \otimes_\Z \O \hra \End_\Z(\Lambda)$. 
  Define $\Omega' := \begin{pmatrix} & 1 \\ -1 & \end{pmatrix}$ and
  $\Omega := \Omega' \otimes 1 \in \End_\O(\Lambda) \otimes_\Z \O$.
  Given a matrix or vector with entries in $D$, we denote by the superscript $*$
  transpose followed by entrywise application of $\dagger$.
  Then, $\Omega$ defines a symplectic pairing on $\lambda_1, \lambda_2 \in \Lambda$ via the map
  $\angs{\lambda_1,\lambda_2} = \mathrm{trd}(\lambda_1^* \Omega' \lambda_2)$.
  (As a sanity check, $\Omega$ is alternating because $\Omega'$ is).
  Define the almost complex structure $J = \Omega$.
  Because $J^* \Omega = -\Omega J$, $J$ lets us 
  make $\Lambda$ into a polarized weight $1$ $\O$-Hodge structure. 

  A descent datum on $A/\C$ corresponds to an involution
  $\delta \colon H^1(A(\C),\Z) \ra H^1(A(\C),\Z)$ such that
  $\delta^2 = 1$ and $\delta J = -J \delta$.
  Our goal will be to choose an integral element 
  $\delta \in (\End_{\Q(i)}(V) \setminus \End_D(V)) \cap \End_\Z(\Lambda)$
  satisfying the above conditions -- the point is that we want the 
  rational endomorphisms in $\Q(i)$ to commute with $\delta$ (and hence to be defined over $\R$)
  but not the rest of them.
  For this, we define 
  $\delta' := \begin{pmatrix} & -a^{-1} i \\ -a^{-1} i & \end{pmatrix} \in \End_D(V)$ and 
  $\delta = \delta' \otimes i \in \End_D(V) \otimes D$.
  The map $\delta$ maps $(x,y) \in \Lambda$ to $(-a^{-1} iyi, -a^{-1} ixi) = (iyi^{-1}, ixi^{-1}) \in \Lambda$,
  so $\delta \in \End_\Z(\Lambda)$. 
  %(As an aside, this demonstrates that $\O \otimes_\Z \End_\O(\Lambda) \hra \End_\Z(\Lambda)$
  %need not be a surjection in general.
  Because $\delta^2 = 1$ and $\delta J = -J \delta$, $\delta$ is a descent datum.
  Because $\delta'^* \Omega = \Omega \delta'$,
  \[\delta^* \Omega = (\delta' \otimes i)^* (\Omega' \otimes 1) = (\delta'^* \Omega') \otimes (-i) = - \Omega \delta,\]
  so the polarization also descends to the real variety.
\end{proof}

%  Here's a quick argument which shows that if there's a real point with extra geometric endomorphisms (beyond $D$),
%  then there's a real point with geometric endomorphisms exactly $D$.
%  First, we want to show that $Y'$ has a real point corresponding to an abelian variety
%  with geometric endomorphism algebra exactly $D$ (and hence endomorphism algebra exactly $E'$).
%  Because $Y'$ is defined over $\Q$ (in particular, over $\R$),
%  the implicit function theorem implies that the space of real points
%  is a $(\dim Y')$-dimensional smooth manifold.
%  Any Shimura subvariety $Y'' \subset Y'$ is of strictly smaller dimension than $Y'$,
%  and the dimension of its real points is either $0$ or $\dim Y'' < \dim Y'$.
%  Because there are countably many subvarieties, the union of all the subvarieties is still measure $0$.
%  Therefore, if $Y'(\R)$ has a point, then it has a point with endomorphism algebra
%  exactly $D$.

\begin{corollary}
  \label{cor:even-gsp4}
  With the notation of~\cref{lem:even-gsp4}, assume that:
  \begin{itemize}
    \item $3$ is coprime to the reduced discriminant of $\O$ and the degree of the chosen polarization on $\Lambda$;
    \item $E \subset D$ is generated by an integral element $i$ that is in the normalizer of a 
      maximal order containing $i$,
    \item $g \equiv 0 \mod 4$.
  \end{itemize}
  Then, there exists a totally real field $F$
  and a $g$-dimensional abelian variety $A/F$
  such that $\End^0_F(A) = \End^0_{\R}(A) = E'$ (for any embedding of $F$ into $\R$)
  and $\End^0_{\Fbar}(A) = D$.
\end{corollary}

The second condition is satisfied, for example, whenever $E' = \Q(\sqrt{-1})$ and $\O$ is a 
maximal order containing $\sqrt{-1}$. 

\begin{proof}
  Because $D$ is indefinite with center $\Q$, the PEL Shimura variety $Y$ parameterizing
  $g$-dimensional abelian varieties with endomorphisms
  by $D$ (and any neat level structure) has reflex field $\Q$. 
  We want to apply~\cref{thm:twisted-moduli} to construct a moduli scheme on which 
  the abelian variety of~\cref{lem:even-gsp4} is a real point.

  Define $L := \Q(\zeta_3)$.
  Define $\rho_D \colon \Gal(L/\Q) \ra \Aut_\Q(D)$
  to be the map sending the complex conjugation $c \in \Gal(L/\Q)$ 
  to the automorphism $(d \mapsto idi^{-1})$.
  Let $\O$ and $\Lambda$ be as in the proof of~\cref{lem:even-gsp4}.
  Let $\delta \in \End_\Z(\Lambda)$ be the descent datum chosen in the proof of~\cref{lem:even-gsp4},
  and write $\overline{\delta}$ for its reduction mod $3$. 
  We define $\rhobar_3 \colon \Gal(L/\Q) \cong \Z/2\Z \ra \GL(\Lambda / 3 \Lambda)$
  by sending the nontrivial element $c \in \Gal(L/\Q)$ to $\overline{\delta}$.
  Because $\rhobar_3(c) = \overline{\delta}$,
  $\delta d \delta^{-1} = i d i^{-1}$, and $\delta^2 = 1$,
  \cref{eq:rho-d-n-compat} is satisfied.
  Because $\overline{\delta}$ is the mod-$3$ reduction of an honest integral element respecting
  the polarization on $\Lambda$, $\rhobar_3$ is symplectic-liftable.
  Applying~\cref{thm:twisted-moduli}, we obtain a moduli scheme $Y'/\Q$,
  and by construction, the abelian variety $A/\R$ produced by~\cref{lem:even-gsp4}
  corresponds to a real point on $Y'/\Q$.

  By our assumption on $\O$ and~\cref{thm:twisted-moduli}, the lattice stabilizers are 
  maximal at all primes not dividing $n$. Therefore, the geometrically connected components of
  $Y'$ are indexed by $(\Z/n\Z)^\times$ and are defined over $\Q$.
  As such, we may replace $Y'$ with the geometrically connected component containing the real point.

  It remains to upgrade our real point to a point defined over a totally real field.
  Because $Y'(\R)$ is nonempty, the Moret--Bailly theorem implies that $Y'$ has a totally real point.
  However, this does not force the totally real point to have geometric endomorphism algebra exactly $D$.
  We might naively hope that the subset of $Y'(\R)$ without extra endomorphisms is open, but we should not expect
  this to be the case --
  already on the modular curve, the CM points (which correspond to the images of quadratic irrationalities
  of the upper half-plane under the $j$-invariant map) are dense in the complex analytic topology.
  However, we can choose an auxiliary prime $p$, and apply~\cref{lem:open-gen} to produce
  a finite Galois extension $K_p/\Qp$ and a Galois-stable nonempty open subset $\Omega_p \subset Y'(K_p)$.
  Applying the Moret--Bailly theorem with $\Omega_\R = Y'(\R)$ and $\Omega_p \subset Y'(K_p)$ as just constructed,
  we deduce that $Y'$ has a totally real point with no extra geometric endomorphisms beyond $D$.
\end{proof}
  
\evengsp

\begin{proof}
  Let $A/F$ be an abelian fourfold produced by applying \cref{cor:even-gsp4} with $g = 4$.
  By~\cref{cor:structure}, we can write $\rho_A \cong \xi \otimes \varrho$, where $\varrho$ has cyclic projective
  image. Up to replacing $\xi$ and $\varrho$ by twists, we can assume that $\varrho \cong 1 \oplus \eta$ for a character $\eta$.
  By~\cref{eq:symp-odd-2} and~\cref{lem:im-real}, because $\End^0_F(A)$ is a CM field,
  the similitude character of $\varrho$ is $\eta$.
  Because the geometric endomorphisms of $A$ are not defined over $\R$, $\ker \eta$ is $G_L$
  for some totally imaginary field $L/F$.
  In particular, $\eta(c) = -1$ for every complex conjugation $c$, and $\varrho$ is odd.
  Therefore, $\xi$ must be even. Because $A$ is geometrically type II(1),
  $\xi$ has big image in $\GSp_4$, and the result follows.
\end{proof}

\bibliographystyle{alpha}
\bibliography{avs}

\end{document}